\documentclass[11pt]{amsart}
\usepackage[english]{babel}
\usepackage{amsmath,amssymb,amsthm}
\usepackage{enumitem}
\usepackage[left=2.1cm,right=2.1cm,top=2.71cm,bottom=2.71cm]{geometry}
\usepackage[hidelinks,
linktocpage,pdfpagelabels,bookmarksnumbered,bookmarksopen]{hyperref}
\newtheorem{theorem}{Theorem}[section]
\newtheorem{lemma}[theorem]{Lemma}
\numberwithin{equation}{section}
\newcommand{\EE}{\mathcal E}
\newcommand{\FF}{\mathcal F}
\newcommand{\WW}{\mathcal W}
\DeclareMathOperator{\diam}{diam}
\title[Nash inequalities on unbounded finitely ramified spaces]
{Nash inequalities on unbounded finitely ramified spaces:\\
attainment and stability}
\date{}
\author[C. Ji]{Chao Ji}

\address[C. Ji]{\newline\indent
	School of Mathematics
	\newline\indent
	East China University of Science and Technology
	\newline\indent
	Shanghai 200237, PR China }
\email{\href{mailto:jichao@ecust.edu.cn}{jichao@ecust.edu.cn}}

\author[K. Sheng]{Kai Sheng}

\address[K. Sheng]{\newline\indent
	School of Mathematics
	\newline\indent
	East China University of Science and Technology
	\newline\indent
	Shanghai 200237, PR China}

\email{\href{mailto:shengkai2001@outlook.com}{shengkai2001@outlook.com}}

\begin{document}
\emergencystretch=4em
\begin{abstract}
In this paper, we study the following Nash inequality on a class of
unbounded finitely ramified spaces $X$:
\[
 \|u\|_2^{\,2+4/d_s}\le C^*(X)D(u,u)\,\|u\|_1^{\,4/d_s},
 \qquad \forall\,u\in\mathcal{F}\cap L^1(X,\mu),
\]
where $C^*(X)$ denotes the best constant, $(D,\mathcal{F})$ is a
Dirichlet form on $L^2(X,\mu)$, and the dimension parameter $d_s$ is
determined by the directed graph and the energy scaling factors on its
edges. We first prove that $C^*(X)$ is positive, finite and attained,
and that every real extremal function has compact support and constant
sign. Then, we establish qualitative stability simultaneously in $L^1$,
in $L^2$ and with respect to $D$ on every single blow-up in this class,
including the two-sided infinite Sierpi\'nski gasket and the unbounded
Vicsek set. Finally, by joining two copies of a weighted metric tree at a
vertex, we show that qualitative stability may fail even when the best
constant remains unchanged and is still attained.
\end{abstract}
\maketitle

\section{Introduction}

In this paper, we study the following Nash inequality on a class of
unbounded finitely ramified~spaces~$X$:
\begin{equation}\label{eq:nash}
 \|u\|_2^{\,2+4/d_s}\le C_X D(u,u)\,\|u\|_1^{\,4/d_s},
 \qquad \forall\,u\in\FF\cap L^1(X,\mu),
\end{equation}
where $\|\cdot\|_p$ denotes the norm in $L^p(X,\mu)$, $(D,\FF)$ is
a Dirichlet form on $L^2(X,\mu)$ and $d_s=2S/(1+S)$ with $S>0$
determined by the \hyperref[ass:forms]{directed graph and the
energy scaling factors assigned to its edges}
(see Subsection~\ref{subsec:spaces}).
Here $C_X>0$ may depend on $X$, $\mu$, $(D,\FF)$ and $d_s$, but is
independent of $u$. We denote by $C^*(X)$ the infimum of all such
$C_X$ for which \eqref{eq:nash} holds, with $\inf\varnothing=+\infty$.
When $C^*(X)<\infty$, we call a nonzero real function
$u\in\FF\cap L^1(X,\mu)$ an extremal function if equality holds in
\eqref{eq:nash} with $C_X=C^*(X)$. Throughout the paper, all functions
are real-valued unless otherwise stated.

Inequality \eqref{eq:nash} arises from the study of heat kernels.
Indeed, for the fundamental solution $u(x,t)$ of a uniformly parabolic
equation of the form $u_t=\operatorname{div}(A(x,t)\nabla u)$ with $A$ symmetric and uniformly elliptic, Nash \cite[(5)--(8)]{nash58} used the classical Nash inequality
on $\mathbb R^N$ to prove that
\[
 \|u(\cdot,t)\|_{L^2(\mathbb R^N)}^2\le C_1t^{-N/2},
 \qquad \forall\,t>0.
\]
Then, using the composition formula of the fundamental solution at time $t/2$ and applying the
Cauchy--Schwarz inequality to the forward and adjoint fundamental
solutions, he obtained
\[
 u(x,t)\le C_2t^{-N/2},
 \qquad \forall\,x\in\mathbb R^N,\quad \forall\,t>0,
\]
where $C_1$ and $C_2$ depend only on $N$ and the ellipticity bounds.

In addition, Nash inequalities have been used to estimate the transition
densities of Brownian motion on fractals. On the two-sided infinite
Sierpi\'nski gasket, Barlow and Perkins \cite[Section~7]{bp} observed that
a generalized Nash inequality yields an upper bound for the transition
density of Brownian motion. More generally, on unbounded affine nested
fractals with measure weights $\rho_i^{-S}$, where the energy~scaling~factors
$\rho_i$ of the $1$-complexes satisfy $\sum_i\rho_i^{-S}=1$, Fitzsimmons,
Hambly and Kumagai \mbox{\cite[Section~2 and Theorems~4.1 and~4.5]{fhk}} established \eqref{eq:nash}.
Using \eqref{eq:nash} with a finite constant, they proved that the
transition density $p_t(x,y)$ satisfies
\[
 p_t(x,y)\le C_3t^{-d_s/2},
 \qquad \forall\,x,y\in X,\quad \forall\,t>0,
\]
where $C_3>0$ depends only on the affine nested fractal with its given measure and Dirichlet form.
For further results on Nash inequalities and heat
kernel estimates, we refer to \cite{barlow,cks,ckkw,coulhon,hkfield,huk,kig04}
and the references therein.

Once \eqref{eq:nash} holds, it is natural to ask whether its best
constant $C^*(X)$ is attained. This question can be interpreted
in terms of the decay of the $L^2$ norm along the heat flow. Indeed, let
$(P_t)_{t\ge0}$ denote the heat semigroup associated with $(D,\FF)$.
If $0<C^*(X)<\infty$ and $f\in\FF$ is a probability density on $X$, then
\[
 \|P_tf\|_2^2=\langle P_{2t}f,f\rangle,\qquad
 \lim_{h\rightarrow0^+}\frac{\langle f-P_h f,f\rangle}{h}=D(f,f).
\]
It follows that
\[
 -\left.\frac{d}{dt}\|P_tf\|_2^2\right|_{t=0^+}
 =2D(f,f)\ge\frac{2}{C^*(X)}\|f\|_2^{\,2+4/d_s}.
\]
Equivalently,
\[
 \left.\frac{d}{dt}\|P_tf\|_2^{-4/d_s}\right|_{t=0^+}
 =\frac{4D(f,f)}{d_s\|f\|_2^{\,2+4/d_s}}
 \ge\frac{4}{d_s C^*(X)},
\]
with equality if and only if $f$ is an extremal function for \eqref{eq:nash}.
Since $D(|u|,|u|)\le D(u,u)$, every extremal function $u$ for
\eqref{eq:nash} gives rise to an extremal probability density
$|u|/\|u\|_1$. Thus, the study of the Nash inequality \eqref{eq:nash} and
its best constant is naturally connected to both heat kernel estimates
and the $L^2$ decay of solutions to the heat equation on $X$.

\subsection{Literature review}

On $\mathbb R^N$, Carlen and Loss \cite[Theorem]{closs}
determined the best constant $C_N$ and characterized all cases of
equality in the classical Nash inequality
\[
 \|u\|_{L^2(\mathbb R^N)}^{\,2+4/N}
 \le C_N\|\nabla u\|_{L^2(\mathbb R^N)}^2\|u\|_{L^1(\mathbb R^N)}^{\,4/N},
 \qquad \forall\,u\in H^1(\mathbb R^N)\cap L^1(\mathbb R^N).
\]
By using symmetric decreasing rearrangement and the Poincar\'e inequality
for radial functions on a ball, they showed that all the extremal
functions can be obtained from a single compactly supported radial
function by translation, scaling and multiplication by a nonzero
constant. Subsequently, Liu and Wang \cite[Theorem~6.3]{lwgn}
recovered $C_N$ by studying a free boundary problem, while Carlen and
Lieb \cite[Sections~2 and~4]{clieb} gave a new proof of the sharp Nash
inequality by a duality argument. To explain why the extremal functions
have compact support, Bouin, Dolbeault and Schmeiser
\cite[Theorem~1.2 and Section~2]{bds} derived the sharp Nash inequality as a limiting
case of a family of Gagliardo--Nirenberg inequalities. For further
results on the existence and properties of extremal functions for
Gagliardo--Nirenberg inequalities, we refer to \cite{bian,lw17} and
the references therein.

Once the extremal functions are characterized, a natural question is
whether every maximizing sequence $(u_j)$ for $C_N$ with $\|u_j\|_2=1$
approaches the set of extremal functions in $L^2(\mathbb R^N)$.
For $N\ge3$, Ruffini's result on Gagliardo--Nirenberg--Sobolev
inequalities \cite[Section~1.2 and Theorem~2.1]{ruff} with $p=q=2$
and $s=1$ implies that for every such sequence there exist extremal
functions $v_j$ satisfying
\[
 \|v_j\|_2=1,\qquad \|u_j-v_j\|_2\rightarrow0\quad\text{as }j\rightarrow\infty.
\]
For functions of unit $L^2$ norm, Ruffini \cite[Main Theorem]{ruff}
also proved by symmetrization that if a stability inequality involving
a power of the $L^2$ distance to the set of extremal functions holds for
radially nonincreasing functions, then it holds for general functions,
possibly with a different power. 
In the present paper, we study qualitative stability with respect
to the Dirichlet form and show how it is related to approximation
in $L^1$ and $L^2$.

The extension of functional inequalities from $\mathbb R^N$ to fractals
is closely related to heat kernel estimates. For instance, on the
unbounded Vicsek set, Baudoin and Chen
\cite[Section~3.4]{bc} used heat kernel gradient estimates to establish
a Poincar\'e-type inequality for heat kernel measures and to derive
Sobolev inequalities. On a class of
Dirichlet spaces including unbounded nested fractals, Alonso Ruiz and
Baudoin \cite[Theorem~4.1 and Section~4.3]{arb} obtained
Gagliardo--Nirenberg inequalities in which the interpolation exponents
depend explicitly on the power of $t$ in the heat kernel upper bound.
The factor $t^{-N/2}$ in the heat kernel upper
bound on $\mathbb R^N$ is replaced by $t^{-d_s/2}$ on unbounded affine
nested fractals. Since the classical Nash inequality is a special case
of the Gagliardo--Nirenberg inequalities, this suggests replacing $N$
by the spectral dimension $d_s$ in the exponents $2+4/N$ and $4/N$.
It is therefore natural to ask whether \eqref{eq:nash} holds on a
given unbounded fractal $X$ and, if so, whether its best constant
$C^*(X)$ is attained.

On the two-sided infinite Sierpi\'nski gasket and the unbounded
Vicsek set, Nash inequalities have been obtained as special cases
of more general interpolation inequalities. On the two-sided
infinite Sierpi\'nski gasket, Liu and Qian \cite[Theorem~3.6]{lq}
established a family of Sobolev inequalities in which the $L^p$ and
$L^q$ norms are taken with respect to two possibly different measures.
For the natural Hausdorff measure in both norms, they determined
the optimal exponents in \cite[Corollary~3.9(a)]{lq} and pointed out
the case $p=1$, $q=2$ in \cite[Remark~3.10]{lq}. On the unbounded Vicsek
set, Baudoin and Chen \cite[Theorem~3.15]{bc} obtained a family of
Nash inequalities involving the $L^p$ norm of the weak gradient for
$1<p<\infty$. With the measures and Dirichlet forms used in the respective
papers, the case $p=1$, $q=2$ on the gasket and the case
$p=2$ on the Vicsek set both give
\[
 \|u\|_2\le A D(u,u)^{\theta/2}\|u\|_1^{1-\theta},
 \qquad \theta=\frac{d_s}{d_s+2},
\]
where $A>0$ depends only on the respective fractal, measure and Dirichlet form. Since $2/\theta=2+4/d_s$ and $2(1-\theta)/\theta=4/d_s$,
raising both sides to the power $2/\theta$ gives \eqref{eq:nash} with $C_X=A^{2/\theta}$. We specify the measures and
Dirichlet forms used in this paper in Section~\ref{sec:examples}.

The similitudes defining the compact Sierpi\'nski gasket and the compact
Vicsek set have contraction ratios $1/2$ and $1/3$, respectively.
The use of a single contraction ratio is one of the assumptions
in the definition of nested fractals introduced by Lindstr{\o}m
\cite{lind}. For unbounded nested fractals satisfying an additional
geometric assumption, Kumagai \cite[Assumption~2.2]{kum93}
obtained estimates for the transition densities of Brownian motion.
By allowing the contraction ratios to vary from one similitude to
another while retaining a reflection symmetry condition, Fitzsimmons,
Hambly and Kumagai \cite[Definition~2.1]{fhk} introduced a more general
class of fractals, called affine nested fractals. On unbounded affine
nested fractals, they combined a resolvent estimate with the scaling
properties of the Dirichlet form and the measure with weights
$\mu_i=\rho_i^{-S}$ to establish \eqref{eq:nash} under their regularity
assumption \cite[Assumption~2.4 and Theorem~4.1]{fhk}.

On the other hand, the unbounded Vicsek set, equipped with the geodesic
distance, is a real tree. This raises the question of whether the Nash
inequalities obtained by Baudoin and Chen remain valid on more general
real trees without the assumption of self-similarity. In this direction,
Baudoin, Chen and Yang \cite[Theorem~5.5]{bcy} extended these
inequalities to complete, locally compact and unbounded real trees
equipped with a $d_h$-Ahlfors regular measure, where $d_h\ge1$.
In particular, for $p=2$, their result gives \eqref{eq:nash} with
$d_s=2d_h/(1+d_h)$.

The assumption that $X$ is a real tree excludes the Sierpi\'nski
gasket, which contains simple closed curves. For $p=2$, however, the
volume growth condition has a natural interpretation in terms of the
resistance metric, which coincides with the geodesic distance on a real
tree equipped with its canonical resistance form
(see \cite[Section~5]{kum04}). In the more general setting of local
resistance forms, Kumagai \cite[Proposition~4.1]{kum04} obtained a heat
kernel upper bound under a uniform volume growth condition with volume
doubling for the connected components of resistance balls containing
their centers. In the setting of Kigami \cite[Theorem~10.4]{kig12},
where every resistance ball has compact closure, a lower bound on the
volume of resistance balls suffices. More precisely, let $R$ denote the
resistance metric and suppose that for some $b,S>0$,
\[
 \mu(B_R(x,r))\ge br^S\qquad\forall\,x\in X,\quad\forall\,r>0.
\]
Taking $U=X$ and $A=B_R(x,r)$ in \cite[(10.4)]{kig12} gives
\[
 p_t(x,x)\le\frac{2r}t+\frac{\sqrt2}{br^S}
 \qquad\forall\,x\in X,\quad\forall\,r,t>0 .
\]
Since $p_t(x,y)^2\le p_t(x,x)p_t(y,y)$ by the symmetry and the
semigroup property of $p_t$, taking $r=(t/b)^{1/(1+S)}$ gives
$p_t(x,y)\le C_0t^{-S/(1+S)}$ for all $x,y\in X$ and $t>0$, where
$C_0=(2+\sqrt2)b^{-1/(1+S)}$. The spectral theorem and the argument
in \cite[Theorem~2.1]{cks} then give
\[
 \|f\|_2^2=\langle (I-P_t)f,f\rangle+\langle P_tf,f\rangle
 \le tD(f,f)+C_0t^{-d_s/2}\|f\|_1^2,
 \qquad d_s=\frac{2S}{1+S},
\]
for all $t>0$ and $f\in\FF\cap L^1(X,\mu)$. For $f\ne0$, taking
$t=(2C_0\|f\|_1^2/\|f\|_2^2)^{2/d_s}$ gives \eqref{eq:nash} with $C_X=2(2C_0)^{2/d_s}$.

Although the validity of \eqref{eq:nash} has been established under
various geometric and analytic assumptions, much less is known about
the attainment of its best constant. For the two-sided infinite Sierpi\'nski gasket and the unbounded
Vicsek set, we ask whether equality in \eqref{eq:nash}
with $C_X=C^*(X)$ holds for some nonzero $u\in\FF\cap L^1(X,\mu)$.
As in $\mathbb R^N$, one source of the lack of compactness is the
invariance of the Nash quotient under scaling, here given by
$u(x)\mapsto u(2^kx)$ on the gasket and $u(x)\mapsto u(3^kx)$
on the Vicsek set for $k\in\mathbb Z$.

The changes of scale on these two spaces arise from iterating a fixed
similitude. In the study of affine nested fractals, Fitzsimmons, Hambly
and Kumagai \cite[Section~2]{fhk} considered unbounded fractals obtained
by repeated application of the inverse of a fixed similitude.
More generally, the construction of blow-ups
given by Strichartz \cite[Section~3]{str} allows the choice of the
similitude to vary from one step to another. Even for a fixed
self-similar set, different choices may give rise to nonisometric
blow-ups. For a class of post-critically finite (p.c.f.)
self-similar sets, estimates for the resolvent kernel of the Laplacian
on such blow-ups were obtained by Rogers \cite[Section~7]{rog}.

An important feature of the class of p.c.f.\ self-similar sets
introduced by Kigami \cite{kig93} is that it retains the finite
ramification of nested fractals without requiring their spatial
symmetries. In this setting, Hambly and Kumagai
\cite[Sections~2--5]{hk} studied transition density estimates for
diffusion processes in terms of the effective resistance metric.
Allowing cells of different types, Hambly and Nyberg
\cite[Sections~3--5]{hn} investigated the spectral asymptotics of the
Laplacian on graph-directed fractals. For diffusion processes on
spaces consisting of several fractals, we refer to Hambly and Kumagai
\cite[Sections~2--4]{hkfield} and the references therein.

Motivated by \cite{fhk,ruff}, in this paper we study the Nash inequality
\eqref{eq:nash} on a class of unbounded finitely ramified spaces
including the two-sided infinite Sierpi\'nski gasket and the unbounded
Vicsek set. We first ask whether $C^*(X)$ is finite and attained and,
when $X$ is obtained by joining finitely many blow-ups at marked vertices as in \eqref{ass:joining},
how $C^*(X)$ depends on the best constants on these blow-ups.
Once $C^*(X)$ is attained, we ask whether every maximizing sequence
approaches the set of extremal functions on a single blow-up and
whether this property is preserved when two copies are joined at a vertex.

\subsection{Main results}

Let $K_G$ be the Sierpi\'nski gasket with one vertex at the origin and
let $K_V$ be the compact Vicsek set centered at the origin. The two-sided
infinite Sierpi\'nski gasket $X_G$ and the unbounded Vicsek set $X_V$
are given by
\[
 X_G=\bigcup_{n\ge0}2^n(K_G\cup(-K_G)),\qquad
 X_V=\bigcup_{n\ge0}3^n K_V .
\]
On $X_G$ and $X_V$ we use the standard Dirichlet forms described
in Section~\ref{sec:examples}. We take the Hausdorff measure of the
corresponding dimension on each space, with $\mu(K_G\cup(-K_G))=1$
on $X_G$ and $\mu(K_V)=1$ on $X_V$. The spectral dimensions of $X_G$ and $X_V$ are
$2\log3/\log5$ and $2\log5/\log15$, respectively.

Each of these two spaces is an increasing union of scaled copies of a
fixed compact set. More generally, we consider blow-ups of finitely
ramified graph-directed sets, in which successive cells may be of
different types. We denote by $\WW$ the class consisting of single
blow-ups satisfying \eqref{ass:cells}--\eqref{ass:periods} and the
spaces obtained by joining finitely many such blow-ups
$Y_1,\ldots,Y_m$ at vertices as in \eqref{ass:joining}
(see Subsection~\ref{subsec:spaces}). In the latter case, all $Y_i$
have the same dimension parameter $d_s$, and $Z_i$ denotes the set of marked vertices in $Y_i$. We denote by $C^*(Y_i)$ the
best constant in \eqref{eq:nash} on $Y_i$ before multiplying the
measure by $c_i>0$ and the Dirichlet form by $k_i>0$.

Our first result establishes the Nash inequality on every $X\in\WW$.

\begin{theorem}\label{thm:nash}
The best constant in the Nash inequality on $X$ satisfies
$0<C^*(X)<\infty$ for every $X\in\WW$.
\end{theorem}

We next study the attainment of $C^*(X)$ and, for $X$ as in
\eqref{ass:joining}, express it in terms of the best constants
on the individual blow-ups.

\begin{theorem}\label{thm:attain}
For every $X\in\WW$, the best constant in \eqref{eq:nash} is attained
by a nonnegative function of integral one. Every real extremal
function has compact support and constant sign. Moreover, if $X$ is
obtained by joining $Y_1,\ldots,Y_m$ as in \eqref{ass:joining}, then
\begin{equation}\label{eq:joined-best}
 C^*(X)=\max_{1\le i\le m}\frac{c_i^{\,1-2/d_s}}{k_i}C^*(Y_i).
\end{equation}
In this case, a nonzero function $u\in\FF\cap L^1(X,\mu)$ is an extremal
function on $X$ if and only if there exists an index $j$ attaining the
maximum in \eqref{eq:joined-best} such that $u|_{Y_j}$ is an extremal
function on $Y_j$, $u|_{Z_j}=0$ and $u|_{Y_i}\equiv0$ for all $i\ne j$.
\end{theorem}

In view of Theorem~\ref{thm:attain}, it is natural to ask whether
the Nash inequality \eqref{eq:nash} is stable. For $X\in\WW$, let
$\mathcal U_X=(\FF\cap L^1(X,\mu))\setminus\{0\}$ and denote by
$\mathcal M_X$ the set of all real extremal functions in \eqref{eq:nash}.
For $u\in\mathcal U_X$, set
\begin{align*}
 \delta_X(u)&=1-\frac{\|u\|_2^{\,2+4/d_s}}
 {C^*(X)D(u,u)\,\|u\|_1^{\,4/d_s}},\\
 d_X(u)&=\inf_{v\in\mathcal M_X}
 \left(\frac{D(u-v,u-v)}{D(u,u)}\right)^{1/2}.
\end{align*}
For any fixed $v\in\mathcal M_X$, since $D(u,u)>0$ by Theorem~\ref{thm:nash}
and $tv\in\mathcal M_X$ for every $t>0$, we have
\[
 0\le d_X(u)^2\le\lim_{t\rightarrow0^+}\frac{D(u-tv,u-tv)}{D(u,u)}=1.
\]

A sequence $(u_j)$ in $\mathcal U_X$ is maximizing if
$\delta_X(u_j)\to0$ as $j\to\infty$. We say that \eqref{eq:nash} is
qualitatively stable on $X$ if $d_X(u_j)\to0$ as $j\to\infty$ for every
maximizing sequence $(u_j)$. The following theorem establishes qualitative
stability on every single blow-up in $\WW$.

\begin{theorem}\label{thm:stability}
Let $X$ be a single blow-up satisfying \eqref{ass:cells}--\eqref{ass:periods}.
Then, for every maximizing sequence $(u_j)$ in $\mathcal U_X$, there
exist $v_j\in\mathcal M_X$ with $\|v_j\|_1=\|u_j\|_1$ such that
\begin{equation}\label{eq:simultaneous}
 \frac{\|u_j-v_j\|_1}{\|u_j\|_1}
 +\frac{\|u_j-v_j\|_2}{\|u_j\|_2}
 +\left(\frac{D(u_j-v_j,u_j-v_j)}{D(u_j,u_j)}\right)^{1/2}
 \longrightarrow0\qquad\text{as }j\rightarrow\infty .
\end{equation}
\end{theorem}

However, our last result shows that joining two copies of the same
blow-up at a vertex may destroy qualitative stability even when $d_s=1$.

\begin{theorem}\label{thm:instability}
There exist a space $X\in\WW$ with $d_s=1$ and a sequence of nonnegative
functions $u_j\in(\FF\cap L^1(X,\mu))\setminus\{0\}$ such that
\[
 \delta_X(u_j)\rightarrow0\quad\text{as }j\rightarrow\infty,\qquad
 d_X(u_j)=1\quad\forall\,j\ge1 .
\]
Here $X$ is obtained by joining two copies of a weighted metric tree $Y$
at a vertex, where $Y\in\WW$ is a single blow-up with $d_s=1$ and
$C^*(X)=C^*(Y)$. Moreover, for $p=1,2$,
\begin{equation}\label{eq:lp-separation}
 \inf_{\substack{v\in\mathcal M_X\\ \|v\|_p=\|u_j\|_p}}
 \frac{\|u_j-v\|_p}{\|u_j\|_p}=2^{1/p}\qquad\forall\,j\ge1 .
\end{equation}
Consequently, no function
$\omega:[0,1]\to[0,\infty)$ with $\omega(1)>0$ satisfies
\[
 \delta_X(u)\ge\omega(d_X(u))
 \qquad\forall\,u\in(\FF\cap L^1(X,\mu))\setminus\{0\}.
\]
In particular, no choice of $c>0$ and $\alpha>0$ gives
$\delta_X(u)\ge c\,d_X(u)^\alpha$ for all such $u$.
\end{theorem}

As mentioned above, Nash inequalities of the form \eqref{eq:nash} on $X_G$
and $X_V$ follow from the results of Liu and Qian \cite{lq} and
Baudoin and Chen \cite{bc}, respectively. To the best of our knowledge,
neither the attainment of the best constant nor the stability of
\eqref{eq:nash} has been studied on either of these two fractals.
Theorem~\ref{thm:nash} can be regarded as an analogue of
\cite[Theorem~4.1]{fhk} for the class $\WW$. It is worth pointing
out that we do not require the reflection symmetry assumed by
Fitzsimmons, Hambly and Kumagai \cite[Definition~2.1]{fhk} for
affine nested fractals. Moreover, Theorem~\ref{thm:attain} shows
that, as in the Euclidean case considered by Carlen and Loss
\cite{closs}, the best constant is attained and every real extremal
function has compact support and constant sign.

Theorems~\ref{thm:attain}--\ref{thm:instability} show how attainment
and stability can behave differently under the same operation.
Joining two copies of a single blow-up $Y$ at a vertex as in
\eqref{ass:joining}, with $c_1=c_2=k_1=k_2=1$, preserves both the
best constant and its attainment. Yet on the space $X$ of
Theorem~\ref{thm:instability}, a maximizing sequence can remain at
the largest possible relative energy distance from $\mathcal M_X$,
namely $d_X(u_j)=1$ for every $j$.

With regard to stability, Theorem~\ref{thm:stability} applies to every
single blow-up in $\WW$, in particular to $X_G$ and $X_V$.
The proof of Theorem~\ref{thm:stability} requires neither an explicit description of the extremal
functions nor their uniqueness up to symmetries. To compare
\eqref{eq:simultaneous} with Ruffini's result \cite{ruff}, suppose
that $(u_j)$ is a maximizing sequence on such a blow-up with
$\|u_j\|_2=1$ for all $j$. Then $w_j=v_j/\|v_j\|_2\in\mathcal M_X$,
with $v_j$ as in \eqref{eq:simultaneous}, satisfies $\|w_j\|_2=1$ and
\[
 \|u_j-w_j\|_2\le\|u_j-v_j\|_2+\big|\,\|v_j\|_2-1\,\big|
 \le2\|u_j-v_j\|_2\longrightarrow0\qquad\text{as }j\rightarrow\infty .
\]
On the joined space of Theorem~\ref{thm:instability}, the maximizing
sequence $(u_j)$ constructed in Section~\ref{sec:instability}
satisfies $u_jv=0$ for every $j\ge1$ and $v\in\mathcal M_X$. Hence \eqref{eq:lp-separation} holds for $p=1,2$.
Indeed, $\|u_j-v\|_p^p=\|u_j\|_p^p+\|v\|_p^p$, and the constraint
$\|v\|_p=\|u_j\|_p$ can always be met by multiplying an extremal
function by a positive constant. Taking $p=2$ and normalizing $u_j$
in $L^2$, we see that the analogue of Ruffini's $L^2$-stability
result \cite{ruff} on $\mathbb R^N$, $N\ge3$, fails on $X$.

Theorems~\ref{thm:stability} and~\ref{thm:instability} also have an
interpretation in terms of the heat equation. Indeed, for every
probability density $f\in\FF$, the definition of $\delta_X(f)$ and
the identity for $P_t$ given above yield
\[
 \left.\frac{d}{dt}\|P_t f\|_2^{-4/d_s}\right|_{t=0^+}
 =\frac{4}{d_s C^*(X)(1-\delta_X(f))}.
\]
On a single blow-up, if the initial rates of change of
$\|P_t f_j\|_2^{-4/d_s}$ for a sequence of probability densities
$f_j\in\FF$ tend to the minimum $4/(d_s C^*(X))$, then $d_X(f_j)\to0$.
In the example of Theorem~\ref{thm:instability}, joining the two copies
of the tree leaves this minimum unchanged. However, the densities
$f_j=u_j/\|u_j\|_1$ satisfy $\delta_X(f_j)=\delta_X(u_j)\to0$ and
$d_X(f_j)=d_X(u_j)=1$ for every $j$.
\subsection{Difficulties and ideas of the proof}

Our study of \eqref{eq:nash} focuses on the following three problems.
\begin{enumerate}[label=(\Alph*),leftmargin=2.4em,itemsep=2pt]
\item Does the Nash inequality \eqref{eq:nash} hold on every $X\in\WW$?
\item Is $C^*(X)$ attained, and how does it depend on $C^*(Y_1),\ldots,C^*(Y_m)$
when $X$ is obtained as in \eqref{ass:joining}?
\item Is \eqref{eq:nash} qualitatively stable on a single blow-up, and is this
property preserved when two copies are joined at a vertex?
\end{enumerate}

With regard to (A), a natural approach to proving the Nash inequality
is to establish a super-Poincar\'e inequality (see, for example, Gentil
and Maheux \cite[Proposition~2.2 and Section~4.1]{gm}). Following the
arguments of Barlow \cite[proof of Theorem~8.3]{barlow} and Grigor'yan,
Hu and Lau \cite[proof of Theorem~2.2]{ghl}, we
cover a single blow-up $Y$ by cells with comparable energy scaling factors and apply a
Poincar\'e inequality on each cell. Summing over the cells, we obtain
\[
 \|u\|_2^2\leq sD(u,u)+K_Y s^{-d_s/2}\|u\|_1^2,
 \qquad \forall\,s>0,\quad\forall\,u\in\FF\cap L^1(Y,\mu),
\]
where $K_Y>0$ depends only on the finite system in \eqref{ass:cells} and \eqref{ass:forms}. Choosing a suitable $s>0$ gives
\eqref{eq:nash} on $Y$. For $X$ as in \eqref{ass:joining}, applying
\eqref{eq:nash} to $u|_{Y_i}$ for $1\le i\le m$ and using H\"older's
inequality, we obtain
\[
 C^*(X)\le\max_{1\le i\le m}\frac{c_i^{\,1-2/d_s}}{k_i}C^*(Y_i).
\]

Concerning (B), the main difficulty in proving attainment is the
lack of compactness.
On $\mathbb R^N$, $N\geq2$, one can combine
radial decreasing rearrangement with the Strauss inequality
(see, for example, Liu and Wang
\cite[Lemmas~2.1--2.2 and Proposition~2.1]{lw17}). Indeed, by the
P\'olya--Szeg\H{o} inequality, replacing the superlevel sets of
$|u|$ by concentric balls of the same measure does not increase
$\int_{\mathbb R^N}|\nabla u|^2\,dx$.

However, even on a single blow-up, such a rearrangement may
increase $D(u,u)$. For example, on the weighted metric tree
$Y_{s,c}$ in Lemma~\ref{lem:tree-space}, let $p_0$ be the free
endpoint of $P_0$ and $d$ the point where $P_0$ meets the half-line.
For $0<\varepsilon<d=cs$, set
\[
 u(x)=\left(1-\frac{\operatorname{dist}(x,p_0)}{\varepsilon}\right)_+,
 \qquad
 u^*(x)=\left(1-\frac{3\operatorname{dist}(x,d)}{\varepsilon}\right)_+ .
\]
Since $\varepsilon<1/2$ and $\varepsilon/3<d(1-s^4)$, the only point where
three edges meet within distance $\varepsilon/3$ of $d$ is $d$ itself. Thus $\{u^*>t\}$ consists of three segments
of length $\varepsilon(1-t)/3$, while $\{u>t\}$ is a single segment
of length $\varepsilon(1-t)$ for $0<t<1$. Hence $u^*$ is the radial
decreasing rearrangement of $u$ about $d$ and $\|u^*\|_p=\|u\|_p$
for $p=1,2$, whereas by \eqref{eq:tree-weight} and \eqref{eq:tree-form},
\[
 D(u^*,u^*)=\frac{3(4+4+1)}{\varepsilon}
 =\frac{27}{\varepsilon}>\frac{1+s^2}{\varepsilon}=D(u,u).
\]

To overcome this difficulty on a single blow-up $Y$, we first
derive \eqref{eq:ex-min} from \eqref{eq:nash} with $C_Y=C^*(Y)$.
Combining \eqref{eq:ex-min} with an idea from the comparison argument
in \cite[proof of Lemma~3.8]{fhks}, we truncate a maximizing sequence
$(\rho_j)$ of probability densities with arbitrarily small loss of mass.
The supports of the truncated functions may still vary with $j$.
By \eqref{ass:periods}, however, the ratios of the energy~scaling~factors of adjacent
cells at the chosen scale take only finitely many values. This allows
us to transfer a subsequence of the truncated functions to a fixed
finite union of cells and to apply Lemma~\ref{lem:patch-compact}
to obtain a uniformly convergent subsequence.

For $X$ as in \eqref{ass:joining}, it remains to prove that
$C^*(X)\ge c_i^{1-2/d_s}C^*(Y_i)/k_i$ for every $1\le i\le m$.
However, the extension by zero of an extremal function on $Y_i$
need not be continuous at the marked vertices in $Z_i$. To overcome
this difficulty, we use the assumption on $Z_i$ in \eqref{ass:joining}
to move the support of a compactly supported extremal function away
from $Z_i$ without changing its Nash quotient (see Lemma~\ref{lem:att-marks}).
Extending the resulting functions by zero and taking the maximum over
$i$, we obtain \eqref{eq:joined-best} and the attainment of $C^*(X)$.

As for (C), let $(u_j)$ be a maximizing sequence on a single blow-up
$X$ with $\|u_j\|_1=1$. By \eqref{eq:sign} and Lemma~\ref{lem:att-single}, after changing signs and passing to a
subsequence, we obtain extremal functions $v_j$ with $\|v_j\|_1=1$
such that $\|u_j-v_j\|_1\rightarrow0$ as $j\rightarrow\infty$.
Applying this argument to every subsequence and choosing $v_j$ as in
\eqref{eq:choice-l1}, we obtain $\|u_j-v_j\|_1\to0$ for the whole sequence.
The remaining difficulty is that $L^1$ convergence alone does not control
$D(u_j-v_j,u_j-v_j)$. Applying \eqref{eq:nash} to
$u_j-v_j$ and using the near optimality of $u_j$ and the optimality
of $v_j$, we first obtain $\|u_j-v_j\|_2=o(\|u_j\|_2)$.
Then, by \eqref{eq:nash} applied to $(u_j+v_j)/2$ and the
parallelogram identity for $D$, we obtain $D(u_j-v_j,u_j-v_j)=o(D(u_j,u_j))$.

To see why qualitative stability may fail on a joined space, let $X$
be obtained by joining two copies of a single blow-up $Y$ at a marked
vertex $d$ as in \eqref{ass:joining}, with the measures and Dirichlet
forms unchanged. By \eqref{eq:joined-best} and \eqref{eq:one-copy}, we have
\[
 C^*(X)=C^*(Y),\qquad v(d)=0\qquad\forall\,v\in\mathcal M_X.
\]
The difficulty is to control the supports of \emph{all} extremal
functions on $X$ while constructing a maximizing sequence that
vanishes on each of these supports. Motivated by the constructions
of Adami, Serra and Tilli \cite{ast}, we consider a family of
weighted metric trees $Y$. We show that every extremal function on
$Y$ is a nonzero multiple of $U\circ R^m$, where $U$ is a fixed
nonnegative extremal function, $R$ is a contracting similarity of
$Y$ and $m\in\mathbb Z$ (see \eqref{eq:tree-all}).
To determine which of these extremal functions extend by zero to $X$,
we choose the parameters of the tree so that
$(U\circ R^m)(d)=0$ exactly when $m<0$. Thus every extremal function on $X$ is the extension by zero of a
multiple of $U\circ R^m$ with $m<0$, and on each copy the supports of
all such functions lie in a fixed compact subtree $I$ containing $d$.
For $j\ge1$, the scaled functions $f_j=U\circ R^j$ satisfy
\[
 0<f_j(d)\longrightarrow0,\qquad
 f_j(x)\le f_j(d)\quad\forall\,x\in I .
\]
Consequently, $u_j=((f_j-f_j(d))_+,0)$ vanishes on the support of
every extremal function on $X$. By \eqref{eq:tree-scale} and $f_j(d)\to0$, the Nash quotient in
\eqref{eq:nash-q} satisfies
\[
 Q_X(u_j)=Q_Y\big((U-f_j(d))_+\big)
 \longrightarrow Q_Y(U)=C^*(Y)=C^*(X)
 \qquad\text{as }j\to\infty .
\]
Since $u_j'v'=0$ almost everywhere on each edge, we have
\[
 D(u_j,v)=0\qquad\forall\,v\in\mathcal M_X,\qquad
 d_X(u_j)^2=1+\frac{\inf_{v\in\mathcal M_X}D(v,v)}{D(u_j,u_j)}=1
 \qquad\forall\,j\ge1,
\]
which proves Theorem~\ref{thm:instability}.

The rest of the paper is organized as follows. In
Section~\ref{sec:preliminaries}, we introduce the class $\WW$,
prove Theorem~\ref{thm:nash} and establish a compactness result
on finite unions of cells. In Section~\ref{sec:attainment}, we use
this result to prove the attainment of $C^*(X)$ and establish
\eqref{eq:joined-best} by extending extremal functions by zero
(Theorem~\ref{thm:attain}). We then prove qualitative stability on
single blow-ups (Theorem~\ref{thm:stability}).
In Section~\ref{sec:instability}, we join two copies of a weighted
metric tree and construct the maximizing sequence in
Theorem~\ref{thm:instability}. Finally, in Section~\ref{sec:examples},
we verify \eqref{ass:cells}--\eqref{ass:periods} for $X_G$ and $X_V$
and identify the measures and Dirichlet forms on these two fractals.

\section{Preliminaries}\label{sec:preliminaries}

In this section, we first introduce the class $\WW$ and describe
the associated measures and Dirichlet forms. Then, we prove the Nash
inequality \eqref{eq:nash} on every $X\in\WW$ (Theorem~\ref{thm:nash}).

\subsection{The class \texorpdfstring{$\WW$}{W}}\label{subsec:spaces}

We now state the four assumptions defining $\WW$.
Let $G=(\mathcal S,E)$ be a finite directed graph, possibly with loops
and parallel edges.
We call the vertices of $G$ types and assume that every type is reachable
from $0\in\mathcal S$. For each $i\in\mathcal S$, let $K_i$ be a compact
metric space with a finite set $F_i^{(0)}$ of at least two boundary vertices.
Denote by $E_{ij}$ the set of edges from $i$ to $j$ and associate
with each $e\in E_{ij}$ an embedding $\phi_e:K_j\to K_i$.

Let $E_i^n$ be the set of paths of length $n$ starting at $i$.
For a path $\sigma=e_1\cdots e_n:i\to j$ with successive types
$\sigma(0)=i,\ldots,\sigma(n)=j$, set $|\sigma|=n$ and
\[
 \phi_\sigma=\phi_{e_1}\circ\cdots\circ\phi_{e_n},\qquad
 K_\sigma=\phi_\sigma(K_j),\qquad V_{K_\sigma}=\phi_\sigma(F_j^{(0)}).
\]
For the empty path at $i$, $\phi_\sigma$ is the identity on $K_i$.
As in \cite[Section~3]{hn}, we call $K_\sigma$ an $n$-cell of $K_i$ with boundary
vertices $V_{K_\sigma}$ and set $F_i^{(n)}=\bigcup_{\sigma\in E_i^n}V_{K_\sigma}$.
On an affine nested fractal, $K_\sigma$ and $V_{K_\sigma}$ correspond to
an $n$-complex and an $n$-cell, respectively, in \cite[Section~2]{fhk}.

\begin{enumerate}[label=(W\arabic*),ref=W\arabic*,series=conditions]
\item\label{ass:cells} For every $i\in\mathcal S$, we assume that
\[
 K_i=\bigcup_{e\in E_i^1}K_e,\qquad \#E_i^1\ge2,\qquad
 \max_{\sigma\in E_i^n}\diam K_\sigma\longrightarrow0
 \quad\text{as }n\rightarrow\infty .
\]
As in \cite[Assumption~3.4(1)]{hn} and \cite[Definition~2.1, (A1)]{fhk},
any two $1$-cells $A,B$ of $K_i$ can be joined by $1$-cells $C_0,\ldots,C_n$ with
\[
 C_0=A,\qquad C_n=B,\qquad C_{k-1}\cap C_k\ne\varnothing
 \quad\forall\,1\le k\le n .
\]
The nesting condition in \cite[Definition~2.1, (A3)]{fhk} takes the form
\[
 K_e\cap K_f=V_{K_e}\cap V_{K_f}\qquad\forall\,e,f\in E_i^1,\quad e\ne f .
\]
In addition, we assume that $F_i^{(0)}\cap K_e\subseteq V_{K_e}$ for every $e\in E_i^1$.
To describe the cells containing a boundary vertex, consider the directed graph
with vertices $(i,p)$, $p\in F_i^{(0)}$, and arrows
\[
 (i,p)\xrightarrow{e}(j,\phi_e^{-1}p)
 \qquad\forall\,e\in E_{ij},\quad p\in F_i^{(0)}\cap K_e .
\]
If $(i,p)$ lies on a directed cycle, we further require
$\#\{e\in E_i^1:p\in K_e\}=1$.

\item\label{ass:forms} For each $i\in\mathcal S$, let
\[
 \EE_i^{(0)}(z)=\sum_{\{p,q\}\subset F_i^{(0)}}c^i_{pq}(z_p-z_q)^2,
 \qquad c^i_{pq}\ge0,\quad z\in\mathbb R^{F_i^{(0)}},
\]
where the sum is over unordered pairs of distinct vertices. For any distinct
$p,q\in F_i^{(0)}$, we require that there exist $p_0,\ldots,p_\ell\in F_i^{(0)}$ with
\[
 p_0=p,\qquad p_\ell=q,\qquad c^i_{p_{r-1}p_r}>0\quad\forall\,1\le r\le\ell .
\]
Let $\rho_e>1$ be the energy~scaling~factor of $K_e$ for $e\in E$
(see \cite[Section~4]{hn} and, for one type, \cite[Definition~2.5]{hk}).
As in \cite[Definition~4.2]{hn}, we require that
\[
 \EE_i^{(0)}(z)=
 \min_{\substack{v:F_i^{(1)}\to\mathbb R\\v|_{F_i^{(0)}}=z}}
 \sum_{j\in\mathcal S}\sum_{e\in E_{ij}}\rho_e
 \EE_j^{(0)}\big((v\circ\phi_e)|_{F_j^{(0)}}\big)
 \qquad\forall\,z\in\mathbb R^{F_i^{(0)}}.
\]
We further assume that there exist $S>0$ and $m_i>0$, $i\in\mathcal S$, satisfying
\[
 m_0=1,\qquad m_i=\sum_{j\in\mathcal S}\sum_{e\in E_{ij}}\rho_e^{-S}m_j
 \quad\forall\,i\in\mathcal S .
\]
We fix such a family $(m_i)_{i\in\mathcal S}$ and set $d_s=2S/(1+S)$
(see \cite[Section~4 and Remark~5.5]{hn} and \cite[Theorem~2.6]{fhk}).
For $\sigma=e_1\cdots e_n$, set $\rho_\sigma=\prod_{k=1}^n\rho_{e_k}$,
with $\rho_\sigma=1$ for the empty path.

\item\label{ass:periods} Let $z\in K_e\cap K_f$ for distinct $e,f\in E_i^1$.
For every $a\in E_{ij}$ with $z\in K_a$, consider the infinite paths
starting at $(j,\phi_a^{-1}z)$ in the graph of boundary vertices in \eqref{ass:cells}.
Since this graph is finite and each vertex on a cycle has only one outgoing
edge, every such path is eventually periodic. We assume that, for each
$z$, there exists $L_z>1$ common to all these paths such that
\[
 \rho_\sigma^{k_{z,\sigma}}=L_z\qquad
 \text{for some integer } k_{z,\sigma}\ge1,
\]
where $\sigma$ consists of the edge labels in one period of minimal length.
\end{enumerate}

For affine nested fractals, Fitzsimmons, Hambly and Kumagai
\cite[Section~2]{fhk} assign the same energy~scaling~factor to the $1$-complexes
containing essential fixed points, whereas \eqref{ass:periods} allows
different products $\rho_\sigma$ at the same $z$.

Given a backward path $\cdots\xrightarrow{e_2}t_1\xrightarrow{e_1}t_0=0$,
identify $x\in K_{t_{n-1}}$ with $\phi_{e_n}(x)\in K_{t_n}$ for $n\ge1$.
With $J_n:K_{t_n}\to Y$ denoting the inclusions, the single blow-up $Y$ is given by
\[
 Y=\bigcup_{n\ge0}T_n,\qquad T_n=J_nK_{t_n},\qquad
 J_{n-1}=J_n\circ\phi_{e_n},\quad T_{n-1}\subseteq T_n\quad(n\ge1).
\]
A set $O\subseteq Y$ is open if and only if $J_n^{-1}O$ is open in $K_{t_n}$
for every $n\ge0$. For blow-ups of p.c.f.\ self-similar sets, see
\cite[Definition~7.1]{rog}.

\begin{enumerate}[resume*=conditions]
\item\label{ass:joining} Let $Y_1,\ldots,Y_m$ be single blow-ups satisfying
\eqref{ass:cells}--\eqref{ass:periods} with the same $S$.
For $1\le i\le m$, choose a finite set $Z_i$ of marked vertices such that,
in the notation of $Y_i$,
\[
 Z_i\subseteq\bigcup_{k\ge0}J_0F_0^{(k)},\qquad
 Z_i\cap J_{n_i}F_{t_{n_i}}^{(0)}=\varnothing
 \quad\text{for some }n_i\ge1 .
\]
Partition $\bigsqcup_{i=1}^m Z_i$ into pairs of vertices from distinct blow-ups. In $\bigsqcup_{i=1}^m Y_i$, identify the vertices in each pair
and assume that the resulting space $X$ is connected in the quotient topology.
For a related construction on fractal fields, see \cite[Section~2.1]{hkfield}.
\end{enumerate}

Let $\WW$ denote the class of single blow-ups satisfying
\eqref{ass:cells}--\eqref{ass:periods} and the spaces obtained by joining
finitely many such blow-ups as in \eqref{ass:joining}.

\subsection{The Nash inequality on a single blow-up}
In this subsection, we prove the Nash inequality \eqref{eq:nash} on a single
blow-up $Y$ under \eqref{ass:cells} and \eqref{ass:forms} alone.
To this end, we first define the measure $\mu$ and the form $D$ on $Y$.

The directed graph $G$ and the energy scaling factors
in \eqref{ass:forms} determine $S$ uniquely. Indeed, if
$S'>S$ and $m_j'>0$ also satisfy \eqref{ass:forms}, then, taking $i$ with
$m_i'/m_i=\max_j m_j'/m_j$ and using $\rho_e>1$, we have
\[
 m_i'=\sum_{j\in\mathcal S}\sum_{e\in E_{ij}}\rho_e^{-S'}m_j'
 <\frac{m_i'}{m_i}\sum_{j\in\mathcal S}\sum_{e\in E_{ij}}\rho_e^{-S}m_j=m_i',
\]
a contradiction.

Let $E_i^\infty$ be the set of infinite paths starting at $i$ and let
$\omega|_n$ denote the first $n$ edges of $\omega$, with $\omega|_0$ the
empty path. By \eqref{ass:cells}, the map $\pi:E_i^\infty\to K_i$ given by
\[
 \{\pi(\omega)\}=\bigcap_{n\ge1}K_{\omega|_n}
\]
is continuous in the product topology and onto.
By \eqref{ass:forms}, $\sum_{j\in\mathcal S}\sum_{e\in E_{ij}}\rho_e^{-S}m_j/m_i=1$.
Assigning probability $\rho_e^{-S}m_j/m_i$ to each $e\in E_{ij}$, we obtain
a probability measure $\mathbb P_i$ on $E_i^\infty$ satisfying
\[
 \mathbb P_i\{\omega|_n=\sigma\}=\rho_\sigma^{-S}m_j/m_i
 \qquad\forall\,\sigma:i\to j,\quad |\sigma|=n
\]
(see \cite[(4.1)]{hn}). For every Borel set $A\subseteq K_i$, set
\[
 \mu_i(A)=m_i\,\mathbb P_i\{\pi(\omega)\in A\},\qquad \mu_i(K_i)=m_i .
\]

As in \cite[Section~4]{hn}, for $v:F_i^{(n)}\to\mathbb R$, let
\begin{equation}\label{eq:compact-level}
 \EE_i^{(n)}(v)=\sum_{\substack{\sigma:i\to j\\|\sigma|=n}}\rho_\sigma
 \EE_j^{(0)}\big((v\circ\phi_\sigma)|_{F_j^{(0)}}\big).
\end{equation}
Here the sum is over all paths of length $n$ starting at $i$.
For $v\in C(K_i)$, we omit the restriction to $F_i^{(n)}$.
Applying \eqref{ass:forms} on each $n$-cell, we obtain
\[
 \EE_i^{(n+1)}(v)
 =\sum_{\substack{\sigma:i\to j\\|\sigma|=n}}\rho_\sigma
 \EE_j^{(1)}(v\circ\phi_\sigma)\ge\EE_i^{(n)}(v)
 \qquad\forall\,n\ge0 .
\]
Hence, as in \cite[Theorem~2.5]{fhk} for affine nested fractals, we set
\[
 \EE_i(v,v)=\lim_{n\rightarrow\infty}\EE_i^{(n)}(v),\qquad
 \FF_i=\{v\in C(K_i):\EE_i(v,v)<\infty\}.
\]

On $Y=\bigcup_{n\ge0}T_n$, let $q_0=1$ and $q_{n+1}=q_n/\rho_{e_{n+1}}$
for $n\ge0$.
For a Borel set $A\subseteq Y$ and $f\in C(Y)$, restricting the paths
to those starting with $e_{n+1}$ and using $J_{n+1}\circ\phi_{e_{n+1}}=J_n$,
we have
\[
 \begin{aligned}
 q_{n+1}^{-S}\mu_{t_{n+1}}(J_{n+1}^{-1}A)
 &\ge q_n^{-S}\mu_{t_n}(J_n^{-1}A),\\
 q_{n+1}\EE_{t_{n+1}}^{(k+1)}(f\circ J_{n+1})
 &\ge q_n\EE_{t_n}^{(k)}(f\circ J_n)\qquad\forall\,k\ge0 .
 \end{aligned}
\]
Letting $k\rightarrow\infty$, we see that both sequences below are
nondecreasing in $n$. Thus we set
\[
 \mu(A)=\lim_{n\rightarrow\infty}q_n^{-S}\mu_{t_n}(J_n^{-1}A),\qquad
 D(f,f)=\lim_{n\rightarrow\infty}q_n\EE_{t_n}(f\circ J_n,f\circ J_n),
\]
with $\FF=\{f\in C(Y)\cap L^2(Y,\mu):D(f,f)<\infty\}$.
We denote $D(f,f)$ by $D(f)$ and define $D(u,v)$ on $\FF$ and
$\EE_i(u,v)$ on $\FF_i$ by polarization.

To prove \eqref{eq:nash}, we cover $Y$ by cells with comparable energy scaling factors and
estimate $\int_C u^2\,d\mu$ on each cell $C$.
For $w:t_n\to t$ and $C=J_nK_w$, set
\begin{equation}\label{eq:cell-form}
 g_C=J_n\circ\phi_w,\quad V_C=g_C F_t^{(0)},\quad q_C=q_n\rho_w,\quad
 D_C(u)=q_C\EE_t(u\circ g_C,u\circ g_C).
\end{equation}
Replacing $J_nK_w$ by $J_{n+1}K_{e_{n+1}w}$ leaves \eqref{eq:cell-form}
unchanged since
\[
 J_{n+1}\circ\phi_{e_{n+1}w}=J_n\circ\phi_w,\qquad
 q_{n+1}\rho_{e_{n+1}w}=q_n\rho_w .
\]
For $C=g_C K_t$ and $k\ge0$, set $V_{C,k}=g_C F_t^{(k)}$. By
\eqref{eq:compact-level} and the definition of $\EE_t$,
\begin{equation}\label{eq:finite-form}
 D_C(u)=\sup_{k\ge0}D_{C,k}(u),\qquad
 D_{C,k}(u)=q_C\EE_t^{(k)}(u\circ g_C).
\end{equation}
We define $D_C(u,v)$ by polarization for $D_C(u)+D_C(v)<\infty$.
For $C=K_t$, we take $g_C=\operatorname{id}_{K_t}$ and $q_C=1$ in
\eqref{eq:cell-form} and \eqref{eq:finite-form}.

Set
$\rho_-=\min_e\rho_e$, $\rho_+=\max_e\rho_e$,
$m_-=\min_t m_t$ and $m_+=\max_t m_t$. By the finite system in
\eqref{ass:cells} and \eqref{ass:forms} we mean $G$, the sets $K_i,F_i^{(0)}$,
the maps $\phi_e$, the coefficients $c^i_{pq}$ and the parameters $\rho_e,S,m_i$.

Given $h>0$, choose $n,m$ with $q_n<h\le q_n\rho_-^m$. For every $\omega\in E_{t_n}^\infty$,
let $w_r=\omega|_r$ for $r\ge0$. Since $q_n\rho_{w_m}\ge q_n\rho_-^m\ge h$, we may set
\[
 k=\min\{r\ge1:q_n\rho_{w_r}\ge h\}\le m,\qquad C=J_n K_{w_k}.
\]
By $\rho_{w_k}/\rho_{w_{k-1}}\le\rho_+$, we have
\begin{equation}\label{eq:stop-scale}
 q_n\rho_{w_{k-1}}<h\le q_C<\rho_+h.
\end{equation}
Let $\mathcal A_n$ be the family of cells so obtained in $T_n$.
Since $k\le m$, $\mathcal A_n$ is finite. Moreover,
\[
 q_{n+1}<q_n<h,\qquad q_{n+1}\rho_{e_{n+1}w_r}=q_n\rho_{w_r}
 \quad(0\le r\le k),\qquad J_{n+1}K_{e_{n+1}w_k}=J_nK_{w_k}.
\]
Thus $\mathcal A_n\subseteq\mathcal A_{n+1}$. Since $q_n\rightarrow0$,
setting $\mathcal Q_h=\bigcup_{n:\,q_n<h}\mathcal A_n$, we have
\[
 \bigcup_{C\in\mathcal Q_h}C=\bigcup_{n:\,q_n<h}T_n=Y .
\]
For any cell $H$, choose $n$ and a path $w_k$ such that $H=J_nK_{w_k}$ and $q_n<q_H$.
Since $q_n\rho_{w_r}<q_n\rho_{w_k}=q_H$ for $0\le r<k$, we have
$H\in\mathcal Q_{q_H}$.

\begin{lemma}\label{lem:stop-cells}
For every $h>0$, $\mathcal Q_h$ is a locally finite cover of $Y$ by connected
cells, and any two distinct cells in $\mathcal Q_h$ intersect only at common
vertices. Every compact subset of $Y$ lies in the interior of some $T_n$. Let
$N=\max_{i\in\mathcal S}\#E_i^1$ and set $b_0=\sum_t |F_t^{(0)}|$.
Then for every $C\in\mathcal Q_h$,
\begin{equation}\label{eq:neighbors}
 \#\{F\in\mathcal Q_h:F\ne C,\ F\cap C\ne\varnothing\} \le |V_C|(N^{b_0+1}-1).
\end{equation}
Moreover, $\mu(\{x\})=0$ for every $x\in Y$ and $\operatorname{supp}\mu=Y$.
For every cell
$C=g_C K_t$ and every Borel set $G\subset K_t$,
\begin{equation}\label{eq:cell-mass}
 \mu(g_C G)=q_C^{-S}\mu_t(G).
\end{equation}
Moreover, for every $u\in C(Y)$,
\begin{equation}\label{eq:cell-sum}
 D(u)=\sum_{C\in\mathcal Q_h}D_C(u).
\end{equation}
\end{lemma}
\begin{proof}
We first prove that $K_t$ is connected. For $v,b\in E_t^k$, we claim
that there exist $w_0,\ldots,w_m\in E_t^k$ such that
\begin{equation}\label{eq:chain-at-level}
 w_0=v,\qquad w_m=b,\qquad K_{w_{\ell-1}}\cap K_{w_\ell}\ne\varnothing
 \quad\forall\,1\le\ell\le m .
\end{equation}
By \eqref{ass:cells}, \eqref{eq:chain-at-level} holds for $k=1$.
Assume it holds for $k$ and let $ve,bf\in E_t^{k+1}$. Choose
$w_0,\ldots,w_m$ as in \eqref{eq:chain-at-level}, taking $m=0$ if $v=b$.
Since $K_w=\bigcup_{a\in E_{w(k)}^1}K_{wa}$ for $w\in E_t^k$, we may
choose $a_\ell,d_\ell$ such that
\[
 K_{w_{\ell-1}a_\ell}\cap K_{w_\ell d_\ell}\ne\varnothing
 \qquad\forall\,1\le\ell\le m .
\]
Setting $d_0=e$ and $a_{m+1}=f$, we join $K_{w_\ell d_\ell}$ to
$K_{w_\ell a_{\ell+1}}$ inside $K_{w_\ell}$ by \eqref{ass:cells}
for $0\le\ell\le m$. This proves \eqref{eq:chain-at-level} for $k+1$.

If $K_t$ were the union of two disjoint nonempty compact sets $F_1,F_2$,
by \eqref{ass:cells} we could take $k$ with
\[
 \max_{w\in E_t^k}\diam K_w<\operatorname{dist}(F_1,F_2).
\]
Each $k$-cell would lie in one of $F_1,F_2$, contrary to
\eqref{eq:chain-at-level}. Thus $K_t$ is connected and, since
$|F_t^{(0)}|\ge2$, every cell is infinite.

For $v=wev'$ and $b=wfb'$ starting at $t$ with $e\ne f$,
by \eqref{ass:cells},
\[
 K_v\cap K_b\subseteq\phi_w(K_e\cap K_f)
 =\phi_w(V_{K_e}\cap V_{K_f}).
\]
Applying $F_i^{(0)}\cap K_a\subseteq V_{K_a}$ along $v'$ and $b'$ gives
\begin{equation}\label{eq:incomparable-cells}
 K_v\cap K_b=V_{K_v}\cap V_{K_b}.
\end{equation}
Moreover, $K_{we}\subsetneq K_w$, since $K_{wf}$ is infinite and
$K_{we}\cap K_{wf}$ is finite. Together with \eqref{eq:incomparable-cells},
this gives $J_nK_v=J_nK_b\Rightarrow v=b$ for paths starting at $t_n$.
Since $J_nK_v=J_{n+1}K_{e_{n+1}v}$, the definitions in
\eqref{eq:cell-form} are independent of the representation of $C$.

For paths $w,\nu$ starting at $t$ with $|\nu|\ge|w|$, we also have
\begin{equation}\label{eq:vertex-later}
 x\in V_{K_w}\cap K_\nu\quad\Longrightarrow\quad x\in V_{K_\nu}.
\end{equation}
Indeed, if $\nu=w\tau$, we apply \eqref{ass:cells} along $\tau$.
Otherwise, \eqref{eq:vertex-later} follows from \eqref{eq:incomparable-cells}.

We next estimate the number of paths representing $x\in K_t$.
If there is more than one, let $w$ be their longest common initial
segment. For each possible next edge $e:i\to j$, there is an $f\ne e$
such that
\[
 \phi_w^{-1}x\in K_e\cap K_f=V_{K_e}\cap V_{K_f},\qquad
 \phi_e^{-1}\phi_w^{-1}x\in F_j^{(0)} .
\]
The remaining edges give a path from $(j,\phi_e^{-1}\phi_w^{-1}x)$
in the graph of boundary vertices in \eqref{ass:cells}. Among its first
$b_0+1$ vertices two coincide. Since each vertex on a cycle has only
one outgoing edge, the first $b_0$ edges after $e$ determine all the others.
Hence
\begin{equation}\label{eq:addresses}
 \#\{\omega\in E_t^\infty:\pi(\omega)=x\}\le N^{b_0+1}.
\end{equation}

For distinct $C,F\in\mathcal Q_h$, take $n$ with $C,F\in\mathcal A_n$,
say $C=J_nK_v$ and $F=J_nK_b$. For a nonempty path $w$, let $w^-$
denote $w$ with its last edge deleted. If $b=v\tau$ with $|\tau|\ge1$, then
\eqref{eq:stop-scale} gives
\[
 h\le q_n\rho_v\le q_n\rho_{b^-}<h .
\]
Similarly, $v\ne b\tau$ for $|\tau|\ge1$, so
$C\cap F=V_C\cap V_F$ by \eqref{eq:incomparable-cells}.
Every finite family of cells in $\mathcal Q_h$ containing $x$ lies in
some $\mathcal A_n$. Extending their paths to distinct infinite paths
representing $J_n^{-1}x$ and using \eqref{eq:addresses}, we obtain
\[
 \#\{F\in\mathcal Q_h:x\in F\}\le N^{b_0+1}.
\]
Summing over $x\in V_C$ and excluding $C$ at each vertex gives
\eqref{eq:neighbors}.

To prove local finiteness, fix $n$ and take $m\ge n$ with $q_m<h$.
Since $T_n\subseteq T_m=\bigcup_{C\in\mathcal A_m}C$, by \eqref{eq:neighbors},
\[
 \#\{F\in\mathcal Q_h:F\cap T_n\ne\varnothing\}
 \le\sum_{C\in\mathcal A_m}\big[1+|V_C|(N^{b_0+1}-1)\big]<\infty .
\]
For $A$ closed in $K_{t_n}$, we have
\[
 J_\ell^{-1}(J_n A)=
 \begin{cases}
 \phi_{e_\ell\cdots e_{n+1}}(A),&\ell>n,\\
 A,&\ell=n,\\
 \phi_{e_n\cdots e_{\ell+1}}^{-1}(A),&\ell<n .
 \end{cases}
\]
Since each $\phi_e$ is an embedding of a compact space, $J_nA$ is closed
in $Y$. Hence $J_n$ is an embedding and every cell is closed in $Y$.
As each $T_n$ meets only finitely many cells of $\mathcal Q_h$, every
union of these cells is closed by the definition of the topology on $Y$.
Thus, for $x\in Y$, the open set
\[
 O_x=Y\setminus\bigcup_{\substack{F\in\mathcal Q_h\\x\notin F}}F
\]
meets only the finitely many cells containing $x$. In particular,
\[
 x\in O_x\subseteq\bigcup_{\substack{F\in\mathcal Q_h\\x\in F}}F
 \subseteq T_{n(x)}
\]
for some $n(x)$. Since $\operatorname{int}_Y T_n$ increases to $Y$,
every compact subset of $Y$ lies in some $\operatorname{int}_Y T_n$.

To prove \eqref{eq:cell-mass}, we first use \eqref{eq:addresses}
and the definition of $\mu_s$ to obtain
\[
 \mu_s(\{x\})\le
 \sum_{\substack{w\in E_s^k\\ x\in K_w}}\rho_w^{-S}m_{w(k)}
 \le N^{b_0+1}m_+\rho_-^{-kS}\longrightarrow0
 \quad\text{as }k\rightarrow\infty,\qquad x\in K_s .
\]
For $w:s\to t$ of length $k$, by \eqref{eq:incomparable-cells},
\[
 m_s\mathbb P_s\{\pi(\omega)\in K_w,\ \omega|_k\ne w\}
 \le\sum_{v\in E_s^k\setminus\{w\}}\mu_s(K_v\cap K_w)=0 .
\]
Conditioning on $\omega|_k=w$, we obtain, for every Borel set $G\subseteq K_t$,
\[
 \mu_s(\phi_w G)=m_s\mathbb P_s\{\omega|_k=w\}
 \mathbb P_t\{\pi(\omega)\in G\}=\rho_w^{-S}\mu_t(G).
\]
For $C=J_nK_v$ with $v:t_n\to t$, set $w_m=e_m\cdots e_{n+1}v$ for $m>n$.
Since $J_m\circ\phi_{w_m}=g_C$ and $q_m\rho_{w_m}=q_C$, we have
\[
 \mu(g_CG)=\lim_{m\rightarrow\infty}q_m^{-S}\mu_{t_m}(\phi_{w_m}G)
 =q_C^{-S}\mu_t(G).
\]
In particular, $\mu(\{x\})=0$ for every $x\in Y$ and
\[
 \mu(T_n)=q_n^{-S}m_{t_n}\ge m_-\rho_-^{nS}\rightarrow\infty
 \qquad\text{as }n\rightarrow\infty .
\]
Thus $\mu(Y)=\infty$ and $\mu$ is finite on compact sets.
For every nonempty open $G\subseteq K_s$, by \eqref{ass:cells} there
exists $w:s\to t$ with $K_w\subseteq G$. Hence
\[
 \mu_s(G)\ge\rho_w^{-S}m_t>0,\qquad
 \operatorname{supp}\mu_s=K_s .
\]
For every nonempty open $O\subseteq Y$, taking $n$ with $J_n^{-1}O\ne\varnothing$
in \eqref{eq:cell-mass} gives $\mu(O)\ge q_n^{-S}\mu_{t_n}(J_n^{-1}O)>0$.

Finally, fix $n$ with $q_n<h$ and take $k$ with $q_n\rho_-^k\ge h$.
Each $\sigma\in E_{t_n}^k$ has a unique initial segment $w$ with
$q_n\rho_{w^-}<h\le q_n\rho_w$. Grouping the summands in
\eqref{eq:compact-level} according to $w$ and using \eqref{eq:finite-form}, we have
\[
 D_{T_n,k}(u)=
 \sum_{\substack{w\text{ starting at }t_n\\q_n\rho_{w^-}<h\le q_n\rho_w}}
 D_{J_nK_w,k-|w|}(u)
 \longrightarrow\sum_{C\in\mathcal A_n}D_C(u)
 \quad\text{as }k\rightarrow\infty .
\]
Since $\mathcal A_n$ increases to $\mathcal Q_h$ and $D_C(u)\ge0$, we obtain
\[
 D(u)=\lim_{n\rightarrow\infty}D_{T_n}(u)
 =\lim_{n\rightarrow\infty}\sum_{C\in\mathcal A_n}D_C(u)
 =\sum_{C\in\mathcal Q_h}D_C(u).
\]
This completes the proof.
\end{proof}

For a measurable subset $U$ of $Y$, set
\[
 A_U(u)=\int_U|u|\,d\mu,\qquad B_U(u)=\int_U u^2\,d\mu,
\]
omitting the subscript when $U=Y$. We use the same notation on $X\in\WW$.
Since $\mu(C\cap F)=0$ for distinct $C,F\in\mathcal Q_h$ by
Lemma~\ref{lem:stop-cells}, we have
\[
 A(u)=\sum_{C\in\mathcal Q_h}A_C(u),\qquad
 B(u)=\sum_{C\in\mathcal Q_h}B_C(u).
\]
In view of \eqref{eq:cell-sum}, it suffices to estimate $B_C(u)$ in terms
of $A_C(u)$ and $D_C(u)$ on each $C\in\mathcal Q_h$. For this purpose,
we first estimate $(\sup_C u-\inf_C u)^2$.

\begin{lemma}\label{lem:resistance}
For every type $t$,
$(\EE_t,\FF_t)$ is a regular resistance form on $K_t$, and the associated
resistance metric induces the original topology on $K_t$. Moreover, there
exists $R>0$, depending only on the finite system in
\eqref{ass:cells} and \eqref{ass:forms}, such that for every cell $C$ and every
continuous function $u$ on $C$,
\begin{equation}\label{eq:cell-osc}
 (\sup_C u-\inf_C u)^2\le R D_C(u)/q_C.
\end{equation}
\end{lemma}
\begin{proof}
We first verify the compatibility required in \cite[Definition~3.12]{kig12}.
For $C=g_C K_t$, let $F=g_CK_w$ range over the cells with $w\in E_t^k$.
By \eqref{ass:cells}, $V_{C,k}\subseteq V_{C,k+1}$. By \eqref{ass:forms},
\eqref{eq:compact-level} and \eqref{eq:finite-form},
\[
 D_{C,k}(v)=0
 \quad\Longleftrightarrow\quad v|_{V_F}\ \text{is constant for every }F
 \quad\Longleftrightarrow\quad v|_{V_{C,k}}\ \text{is constant},
\]
where the last equivalence follows from \eqref{eq:chain-at-level} and
\eqref{eq:incomparable-cells} for $k\ge1$. Since all coefficients of the
squared differences are nonnegative, $D_{C,k}$ is a resistance form on
$V_{C,k}$ by \cite[Definition~3.7 and Proposition~3.8]{kig12}.

For distinct $F,G$ at level $k$, by \eqref{eq:incomparable-cells},
\[
 V_{F,1}\cap V_{G,1}\subseteq F\cap G=V_F\cap V_G\subseteq V_{C,k}.
\]
Thus $V_{F,1}\cap V_{C,k}=V_F$, and for fixed $z:V_{C,k}\to\mathbb R$
the extensions of $z|_{V_F}$ to $V_{F,1}$ agree at all common vertices.
Minimizing on each $F$ separately and using \eqref{ass:forms}, we obtain
\[
 \min_{v|_{V_{C,k}}=z}D_{C,k+1}(v)
 =\sum_F\min_{v_F|_{V_F}=z|_{V_F}}D_{F,1}(v_F)=D_{C,k}(z).
\]
Hence, by \cite[Theorem~3.13]{kig12}, $D_C(v)=\sup_{\ell\ge0}D_{C,\ell}(v)$
defines a resistance form on $V_{C,*}=\bigcup_{\ell\ge0}V_{C,\ell}$ with
domain $\{v:V_{C,*}\to\mathbb R:D_C(v)<\infty\}$ and trace $D_{C,k}$ on
$V_{C,k}$.

Let $H$ be the harmonic extension of $z$ to $V_{C,*}$
(see \cite[Proposition~3.10]{kig12}). By \eqref{eq:compact-level} and
\eqref{eq:finite-form}, letting $\ell\rightarrow\infty$ in
$D_{C,k+\ell}(H)=\sum_F D_{F,\ell}(H)$ gives
\[
 0=D_C(H)-D_{C,k}(z)
 =\sum_F\big(D_F(H)-D_{F,0}(z|_{V_F})\big).
\]
Since each summand is nonnegative and $D_{F,0}$ is the trace on
$V_F$, we have
\[
 D_F(H)=D_{F,0}(z|_{V_F})=\min_{v|_{V_F}=z|_{V_F}}D_F(v).
\]
Thus $H|_{V_{F,*}}$ is $V_F$-harmonic. By the maximum principle \cite[Proposition~2.18]{kig03}, we have
\begin{equation}\label{eq:harmonic-cell-range}
 \min_{V_F}H\le H(p)\le\max_{V_F}H
 \qquad\forall\,p\in V_{F,*},\quad F=g_CK_w,\quad |w|=k .
\end{equation}

To prove \eqref{eq:cell-osc}, let $r_t$ be the resistance metric
on $V_{K_t,*}$. For $w:t\to s$ and $v:V_{K_t,*}\to\mathbb R$, \eqref{eq:compact-level} gives
\[
 \rho_w\EE_s^{(\ell)}(v\circ\phi_w)\le\EE_t^{(|w|+\ell)}(v)
 \qquad\forall\,\ell\ge0.
\]
Letting $\ell\rightarrow\infty$ and applying \cite[Proposition~3.6]{kig12},
we obtain, for $p,q\in V_{K_s,*}$,
\[
 r_t(\phi_w p,\phi_w q)
 =\sup_{D_{K_t}(v)\le1}|v(\phi_w p)-v(\phi_w q)|^2
 \le \rho_w^{-1}r_s(p,q).
\]
Since there are only finitely many types and each $F_t^{(1)}$ is finite,
we may take $L=\max_t\operatorname{diam}_{r_t}F_t^{(1)}$.
For $p_0\in F_t^{(0)}$ and $p\in F_t^{(k)}$, $k\ge1$, choose
$w=e_1\cdots e_k\in E_t^k$ with $p\in V_{K_w}$. Taking $w_i=e_1\cdots e_i$,
$p_i\in V_{K_{w_i}}$ for $1\le i<k$ and $p_k=p$, we have
\[
 p_i,p_{i+1}\in\phi_{w_i}(F_{w(i)}^{(1)}),\qquad
 r_t(p_i,p_{i+1})\le L\rho_{w_i}^{-1}\le L\rho_-^{-i}
 \quad\forall\,0\le i<k ,
\]
where $w_0$ is the empty path. Since $\rho_->1$, the triangle inequality for $r_t$
\cite[Proposition~3.3]{kig12} gives
\[
 r_t(p,p_0)\le\sum_{i=0}^{k-1}r_t(p_i,p_{i+1})
 \le\frac{L}{1-\rho_-^{-1}},\qquad
 \operatorname{diam}_{r_t}V_{K_t,*}\le R,\qquad R=\frac{2L}{1-\rho_-^{-1}} .
\]
For $C=g_CK_t$ and $u$ continuous on $C$ with $D_C(u)<\infty$,
by \cite[Proposition~3.6]{kig12} we have
\[
 |u(g_Cp)-u(g_Cq)|^2\le r_t(p,q)D_{K_t}(u\circ g_C)
 \le R D_C(u)/q_C \qquad\forall\,p,q\in V_{K_t,*}.
\]
Since $g_CV_{K_t,*}$ is dense in $C$ by \eqref{ass:cells}, we obtain
\eqref{eq:cell-osc}, which also holds when $D_C(u)=\infty$.

It remains to identify the completion of $(V_{K_t,*},r_t)$ with $K_t$.
Let $d_t$ be the original metric on $K_t$. Given $\varepsilon>0$, choose
$k$ with $2R\rho_-^{-k}<\varepsilon$. Since there are only finitely
many $k$-cells, we may take $\eta>0$ such that
\[
 \operatorname{dist}_{d_t}(K_w,K_v)\ge\eta
 \quad\text{if } w,v\in E_t^k,\quad K_w\cap K_v=\varnothing .
\]
For $p,q\in V_{K_t,*}$ with $d_t(p,q)<\eta$, taking the first $k$ edges
of paths representing $p,q$ at a common level $\ell\ge k$ gives
$w,v\in E_t^k$ with
\[
 p\in V_{K_w,*},\qquad q\in V_{K_v,*},\qquad
 \operatorname{dist}_{d_t}(K_w,K_v)\le d_t(p,q)<\eta .
\]
Thus $K_w\cap K_v\ne\varnothing$. Taking $z=p$ if $w=v$ and
$z\in V_{K_w}\cap V_{K_v}$ by \eqref{eq:incomparable-cells} otherwise,
we obtain
\[
 r_t(p,q)\le r_t(p,z)+r_t(z,q)
 \le R(\rho_w^{-1}+\rho_v^{-1})\le2R\rho_-^{-k}<\varepsilon .
\]
Thus the identity on $V_{K_t,*}$ extends to a continuous map
$\iota:K_t\to\widehat V_{K_t,*}$ into the completion in $r_t$.
Since $\iota(K_t)$ is compact and contains $V_{K_t,*}$, $\iota$ is onto.

To prove that $\iota$ is injective, let $x,y\in K_t$ with $x\ne y$.
Choose $w,v\in E_t^k$ with $x\in K_w$, $y\in K_v$ and
\[
 2\max_{b\in E_t^k}\diam K_b<d_t(x,y).
\]
Then $K_w\cap K_v=\varnothing$. For the harmonic extension $H$ of
$\mathbf1_{V_{K_v}}$ from $F_t^{(k)}$, by \eqref{eq:harmonic-cell-range},
\[
 H|_{V_{K_w,*}}=0,\qquad H|_{V_{K_v,*}}=1 .
\]
By \cite[Proposition~3.6]{kig12}, $H$ extends continuously to
$\widehat V_{K_t,*}$. Since $V_{K_w,*}$ and $V_{K_v,*}$ are dense in
$K_w$ and $K_v$, respectively, $H(\iota(x))=0$ and $H(\iota(y))=1$.
Thus $\iota(x)\ne\iota(y)$, and by compactness $\iota$ is a homeomorphism.

By \cite[Theorem~3.13]{kig12}, the resistance form extends to the
completion with trace $D_{K_t,k}$ on $F_t^{(k)}$. Since $V_{K_t,*}$ is
dense in $(K_t,r_t)$, \cite[Theorem~3.14]{kig12} gives the domain and values of the extended form
\[
 \big\{v\in C(K_t):\sup_{k\ge0}D_{K_t,k}(v)<\infty\big\}=\FF_t,\qquad
 \lim_{k\rightarrow\infty}D_{K_t,k}(v)=\EE_t(v,v)\quad(v\in\FF_t),
\]
respectively. By compactness and \cite[Corollary~6.4]{kig12}, $(\EE_t,\FF_t)$ is regular. This completes the proof.
\end{proof}

We now use \eqref{eq:cell-osc} to estimate $B_U(u)$ on a union $U$
of cells in $\mathcal Q_h$. For $u\in C(U)$, set
\[
 D_U(u)=\sum_{\substack{C\in\mathcal Q_h\\C\subseteq U}}D_C(u).
\]
For $h'\ge h$ and $q_n<h$, we have
\[
 \min\{k:q_n\rho_{\omega|_k}\ge h\}
 \le\min\{k:q_n\rho_{\omega|_k}\ge h'\}
 \qquad\forall\,\omega\in E_{t_n}^\infty .
\]
Thus, as in the proof of \eqref{eq:cell-sum},
\[
 D_C(u)=\sum_{\substack{F\in\mathcal Q_{h'}\\F\subseteq C}}D_F(u)
 \qquad\forall\,C\in\mathcal Q_h,\quad C\subseteq U .
\]
Hence $D_U(u)$ is unchanged by subdivision. Subtracting the average
of $u$ on $C$ gives
\[
 B_C(u)=\frac{1}{\mu(C)}\left(\int_C u\,d\mu\right)^2+\int_C\left|u-\frac{1}{\mu(C)}\int_Cu\,d\mu\right|^2\,d\mu.
\]
For $x\in C$, \eqref{eq:cell-osc} gives
\[
 \left|u(x)-\frac1{\mu(C)}\int_Cu\,d\mu\right|^2\le(\sup_Cu-\inf_Cu)^2\le R D_C(u)/q_C.
\]
For $C=g_C K_t\in\mathcal Q_h$, \eqref{eq:stop-scale} and \eqref{eq:cell-mass} give
\[
\mu(C)^{-1}=\frac{q_C^S}{m_t}\le\frac{(\rho_+h)^S}{m_-},\qquad\frac{\mu(C)}{q_C}=\frac{m_t}{q_C^{1+S}}\le m_+h^{-1-S}.
\]
Integrating over $C$, summing and using $\sum_{C\in\mathcal Q_h,\,C\subseteq U}A_C(u)^2\le A_U(u)^2$, we obtain
\begin{equation}\label{eq:cell-variance}
 B_U(u)\le\sum_{\substack{C\in\mathcal Q_h\\ C\subseteq U}}
 \left(\frac{A_C(u)^2}{\mu(C)}+\frac{R\mu(C)}{q_C}D_C(u)\right)
 \le \frac{(\rho_+h)^S}{m_-} A_U(u)^2+Rm_+ h^{-1-S}D_U(u).
\end{equation}
Taking $U=Y$ and $h=(Rm_+/s)^{1/(1+S)}$ in \eqref{eq:cell-variance}
and setting $a=2/d_s=(1+S)/S$, we obtain
\[
 B(u)\le sD(u)+K_Ys^{-1/a}A(u)^2,\qquad
 K_Y=\frac{\rho_+^S}{m_-}(Rm_+)^{1/a}
\]
for every $s>0$ and $u\in\FF\cap L^1(Y,\mu)$.
For $u\ne0$, taking $s=(2K_YA(u)^2/B(u))^a$ gives
\[
 \tfrac12 B(u)\le sD(u),\qquad
 B(u)^{1+a}\le 2^{1+a}K_Y^aD(u)A(u)^{2a}.
\]
Thus \eqref{eq:nash} holds on $Y$ with
$C_Y=2^{1+a}K_Y^a=2^{1+a}Rm_+\rho_+^{1+S}m_-^{-a}$,
which depends only on the finite system in \eqref{ass:cells} and
\eqref{ass:forms} and is independent of the backward path defining $Y$.

\subsection{The Dirichlet form on \texorpdfstring{$X$}{X} and the proof of Theorem~\ref{thm:nash}}

In this subsection, we complete the proof of Theorem~\ref{thm:nash}.
For $X$ as in \eqref{ass:joining}, we shall apply \eqref{eq:nash} on
each $Y_i$ to estimate $C^*(X)$ from above.

To define the measure and the form on $X$, let $\mu^{(i)}$ and $(D^{(i)},\FF^{(i)})$ denote
the original measure and form on $Y_i$, respectively. For $f\in C(X)$,
let $f_i=f|_{Y_i}$. Given $c_i,k_i>0$, set
\[
 \mu=\sum_{i=1}^m c_i\mu^{(i)},\qquad
 D(f,f)=\sum_{i=1}^m k_iD^{(i)}(f_i,f_i),\qquad
 \FF=\{f\in C(X):f_i\in\FF^{(i)}\ \forall\,1\le i\le m\},
\]
where we regard each $\mu^{(i)}$ as a measure on $X$ by inclusion.
By polarization, $D(u,v)=\sum_{i=1}^m k_iD^{(i)}(u_i,v_i)$ for
$u,v\in\FF$. For a single blow-up, we take $m=1$, $Z_1=\varnothing$
and $c_1=k_1=1$.

On each copy $Y_j$, we denote $D^{(j)}(u_j,u_j)$ by $D^{(j)}(u_j)$ and
define $D_C$ using $D^{(j)}$. In Lemmas~\ref{lem:patch-zero}
and~\ref{lem:patch-compact}, we use the original measure and form on $Y_j$.

To prove that $C^*(X)>0$, we first show when a function on a finite
union of cells can be extended by zero to a single blow-up $Y$.

\begin{lemma}\label{lem:patch-zero}
Let $U$ be a nonempty finite union of cells of $\mathcal Q_h$ on $Y$ and set
\[
 Z_U=\bigcup_{\substack{C,F\in\mathcal Q_h\\ C\subseteq U,\ F\not\subseteq U}}(V_C\cap V_F).
\]
Then $\partial_Y U=Z_U$. For $u\in C(U)$ with $D_U(u)<\infty$, let
$\widetilde u$ be its extension by zero to $Y$. Then $\widetilde u\in\FF$
if and only if $u|_{Z_U}=0$. In this case, $D(\widetilde u)=D_U(u)$.
\end{lemma}
\begin{proof}
For $x\in U\setminus Z_U$, by the proof of Lemma~\ref{lem:stop-cells},
\[
 x\in Y\setminus\bigcup_{\substack{F\in\mathcal Q_h\\ x\notin F}}F
 \subseteq U ,
\]
where the union is closed in $Y$.
As $U$ is closed, it follows that $\partial_Y U\subseteq Z_U$.
Conversely, for $x\in Z_U$, choose $F=g_FK_t\in\mathcal Q_h$ with
$x\in F$ and $F\not\subseteq U$. Since $F\cap U$ is finite and
$\operatorname{supp}\mu_t=K_t$, by \eqref{eq:cell-mass} we have,
for every open neighborhood $O$ of $x$,
\[
 \mu(O\setminus U)\ge\mu(O\cap(F\setminus U))
 =\mu(O\cap F)=q_F^{-S}\mu_t(g_F^{-1}(O\cap F))>0 .
\]
Thus $x\in\partial_Y U$ and hence $\partial_Y U=Z_U$.

If $\widetilde u$ has a continuous representative $v$ on $Y$, then
by $\operatorname{supp}(\mu|_H)=H$ for each $H\in\mathcal Q_h$
and $\mu(F\cap U)=0$ for $F\not\subseteq U$, we have
\[
 v|_C=u|_C,\qquad v|_F=0
 \qquad\forall\,C,F\in\mathcal Q_h,\ C\subseteq U,\ F\not\subseteq U .
\]
Consequently $u|_{Z_U}=0$.

Conversely, suppose $u|_{Z_U}=0$. For $C,F\in\mathcal Q_h$ with $C\subseteq U$
and $F\not\subseteq U$, we have $u|_{C\cap F}=0$. The closed cover $\mathcal Q_h$
is locally finite by Lemma~\ref{lem:stop-cells}, so $\widetilde u\in C(Y)$.
Since $U$ is compact, \eqref{eq:cell-mass} and \eqref{eq:cell-sum} give
\[
 \|\widetilde u\|_2^2\le\mu(U)\sup_U|u|^2<\infty,\qquad D(\widetilde u)=\sum_{\substack{C\in\mathcal Q_h\\C\subseteq U}}D_C(u)=D_U(u)<\infty.
\]
Hence $\widetilde u\in\FF$.
This completes the proof.
\end{proof}

To prove that $\FF$ is dense in $L^2(X,\mu)$, we shall use
Lemma~\ref{lem:patch-zero} to approximate the characteristic functions of cells
by functions in $\FF$.

\begin{lemma}\label{lem:closed}
For every $X\in\WW$, $(D,\FF)$ is a densely defined symmetric Dirichlet form on
$L^2(X,\mu)$. For each $x\in X$, the map $u\mapsto u(x)$ is continuous on $\FF$
with respect to the norm $(\|u\|_2^2+D(u))^{1/2}$.
\end{lemma}
\begin{proof}
By Lemmas~\ref{lem:stop-cells} and~\ref{lem:resistance}, $K_t$ is compact
in the resistance metric and $\mu_t$ is a finite Borel measure with
support $K_t$. Thus $\mu_t$ is regular and every resistance ball has
positive finite measure. Since $\FF_t\cap C_0(K_t)=\FF_t$, by
\cite[Definition~9.3 and Theorem~9.4]{kig12}, $(\EE_t,\FF_t)$ is a
regular Dirichlet form on $L^2(K_t,\mu_t)$.

Let $H$ be a cell in copy $j$ and take $R_j$ in \eqref{eq:cell-osc}
for the form $D^{(j)}$ before multiplication by $k_j$.
Since the marked vertices have measure zero and $H\in\mathcal Q_{q_H}$,
by \eqref{eq:cell-sum}, for $v\in\FF$,
\[
 \mu|_H=c_j\mu^{(j)}|_H,\qquad
 k_jD_H(v)\le k_jD^{(j)}(v_j)\le D(v).
\]
By \eqref{eq:cell-osc} and the Cauchy--Schwarz inequality,
\[
 \sup_H|v|\le\frac1{\mu^{(j)}(H)}\int_H|v|\,d\mu^{(j)}+\sup_Hv-\inf_Hv
 \le\frac{\|v\|_2}{\sqrt{c_j\mu^{(j)}(H)}}+\sqrt{\frac{R_jD(v)}{k_jq_H}}.
\]
Hence $v\mapsto v(x)$ is continuous on $\FF$ for every $x\in H$.

To prove that $(D,\FF)$ is closed on $L^2(X,\mu)$, let $(v_\ell)\subset\FF$ satisfy
\[
 \|v_\ell-v_r\|_2^2+D(v_\ell-v_r)\rightarrow0
 \qquad\text{as }\ell,r\rightarrow\infty .
\]
By the completeness of $L^2(X,\mu)$, $v_\ell\rightarrow v$ in $L^2(X,\mu)$ for some $v$.
For every cell $H$ in copy $j$,
\[
 \sup_H|v_\ell-v_r|\le\frac{\|v_\ell-v_r\|_2}{\sqrt{c_j\mu^{(j)}(H)}}
 +\sqrt{\frac{R_jD(v_\ell-v_r)}{k_jq_H}}\rightarrow0
 \qquad\text{as }\ell,r\rightarrow\infty .
\]
By completeness of $C(H)$ and uniqueness of the $L^2(H,\mu)$ limit,
there is $v_H\in C(H)$ such that
\[
 \lim_{\ell\rightarrow\infty}\|v_\ell-v_H\|_{C(H)}=0,\qquad
 v_H=v\quad\mu\text{-a.e.\ on }H .
\]
For any two cells $H,F$, including cells in different copies,
\[
 v_H(x)=\lim_{\ell\rightarrow\infty}v_\ell(x)=v_F(x)
 \qquad\forall\,x\in H\cap F .
\]
Since $\mathcal Q_1$ is a locally finite closed cover of each copy
by Lemma~\ref{lem:stop-cells}, the quotient topology gives a continuous
representative of $v$ on $X$ with $v|_H=v_H$.

Let $T_{j,n}$ denote $T_n$ in $Y_j$. If $g_r,f\in C(X)$ and
$g_r\rightarrow f$ pointwise on $X$ as $r\rightarrow\infty$, then
by \eqref{eq:compact-level} and \eqref{eq:finite-form}, for fixed $n,k\ge0$ and $1\le j\le m$,
\[
 D_{T_{j,n},k}(f_j)
 =\lim_{r\rightarrow\infty}D_{T_{j,n},k}((g_r)_j)
 \le\liminf_{r\rightarrow\infty}D^{(j)}((g_r)_j).
\]
Taking the supremum over $n,k$ and summing over $j$ with weights
$k_j$, we obtain
\begin{equation}\label{eq:pointwise-lsc}
 D(f)\le\sum_{j=1}^m k_j\liminf_{r\rightarrow\infty}D^{(j)}((g_r)_j)
 \le\liminf_{r\rightarrow\infty}D(g_r).
\end{equation}
Applying \eqref{eq:pointwise-lsc} to $v_\ell-v_r$ for fixed $\ell$
and using $D(v_\ell-v_r)\rightarrow0$ as $\ell,r\rightarrow\infty$, we obtain
\[
 D(v_\ell-v)\le\liminf_{r\rightarrow\infty}D(v_\ell-v_r)
 \le\sup_{r\ge\ell}D(v_\ell-v_r)\rightarrow0\qquad\text{as }\ell\rightarrow\infty .
\]
For sufficiently large $\ell$, $D(v)\le2D(v_\ell)+2D(v_\ell-v)<\infty$.
Hence $v\in\FF$ and $(D,\FF)$ is closed.

To prove that $\FF$ is dense in $L^2(X,\mu)$, let $f\in L^2(X,\mu)$ and $\varepsilon>0$.
As $\bigcup_{j=1}^m T_{j,n}\uparrow X$ when $n\to\infty$, we may choose
$n$ such that
\[
 \int_{X\setminus\bigcup_{j=1}^m T_{j,n}}|f|^2\,d\mu<\varepsilon^2 .
\]
For $g_j\in L^2(X,\mu)$ supported in $T_{j,n}$, it follows from
$\mu(T_{i,n}\cap T_{j,n})=0$ for $i\ne j$ that
\[
 \left\|f-\sum_{j=1}^m g_j\right\|_2^2
 =\int_{X\setminus\bigcup_{j=1}^m T_{j,n}}|f|^2\,d\mu
 +\sum_{j=1}^m\int_{T_{j,n}}|f-g_j|^2\,d\mu .
\]
Since $\mu|_T$ is a finite Borel measure on the compact metric space
$T=T_{j,n}$, $C(T)$ is dense in $L^p(T,\mu)$ for $p=1,2$. For $g\in C(T)$,
choose $x_H\in H$ for each $H=J_nK_w$ in that copy with $|w|=k$. By
\eqref{ass:cells}, uniform continuity of $g$ and $\mu(H\cap G)=0$ for distinct
such cells,
\[
 \int_T\left|g-\sum_H g(x_H)\mathbf1_H\right|^p\,d\mu
 \le\mu(T)\max_H\sup_{x\in H}|g(x)-g(x_H)|^p\rightarrow0\quad\text{as }k\rightarrow\infty.
\]
It therefore suffices to approximate each $\mathbf1_H$ in $L^2(X,\mu)$ by functions in $\FF$.

For $H=g_H K_t$ in $Y_j$, set $O=H\setminus(V_H\cup Z_j)$.
Since $\mu|_H$ is inner regular and $\mu(H\setminus O)=0$, we may choose
a compact set $K'\subset O$ and then an open set $U$ in $K_t$ such that
\[
 \mu(H\setminus K')<\varepsilon,\qquad
 g_H^{-1}K'\subseteq U\subseteq\overline U\subseteq g_H^{-1}O .
\]
By \cite[Theorem~6.3\textup{(R4)}]{kig12}, there exists $\varphi\in\FF_t$ with
\[
 0\le\varphi\le1,\qquad \varphi|_{g_H^{-1}K'}=1,\qquad
 \operatorname{supp}\varphi\subseteq\overline U .
\]
Setting $v=\varphi\circ g_H^{-1}$ on $H$, by \eqref{eq:cell-form}
we obtain $\operatorname{supp}v\subseteq g_H(\overline U)\subseteq O$ and
\begin{equation}\label{eq:density}
 \begin{gathered}
 D_H(v)<\infty,\qquad 0\le v\le1,\qquad v|_{K'}=1,\\
 \int_H|\mathbf1_H-v|^p\,d\mu\le\mu(H\setminus K')<\varepsilon
 \qquad\forall\,p\in\{1,2\}.
 \end{gathered}
\end{equation}
Since $H\in\mathcal Q_{q_H}$ and $v=0$ on $V_H\cup(H\cap Z_j)$,
by Lemma~\ref{lem:patch-zero} and \eqref{ass:joining} the extension
$\widetilde v$ of $v$ by zero to $X$ satisfies
\[
 \widetilde v\in\FF,\qquad
 \|\mathbf1_H-\widetilde v\|_2^2=\int_H|1-v|^2\,d\mu<\varepsilon .
\]
Hence $\FF$ is dense in $L^2(X,\mu)$.

Finally, let $u\in\FF$ and $\eta:\mathbb R\to\mathbb R$ satisfy
$\eta(0)=0$ and $|\eta(s)-\eta(t)|\le|s-t|$ for all $s,t\in\mathbb R$.
By \eqref{eq:compact-level} and \eqref{eq:finite-form},
\[
 \|\eta\circ u\|_2\le\|u\|_2,\qquad
 D_{C,k}(\eta\circ u)\le D_{C,k}(u)\qquad\forall\,k\ge0 .
\]
Let $\mathcal Q_h^{(j)}$ denote the cover in copy $j$. Taking the
supremum over $k$ on each cell and using \eqref{eq:cell-sum}, we obtain
\[
 D(\eta\circ u)=\sum_{j=1}^m k_j\sum_{C\in\mathcal Q_h^{(j)}}D_C(\eta\circ u_j)
 \le\sum_{j=1}^m k_j\sum_{C\in\mathcal Q_h^{(j)}}D_C(u_j)=D(u).
\]
Hence $\eta\circ u\in\FF$ and $(D,\FF)$ satisfies the Markov property.
This completes the proof.
\end{proof}

For $u\in\mathcal U_X$ with $D(u)>0$, we define the Nash quotient by
\begin{equation}\label{eq:nash-q}
 Q(u)=\frac{B(u)^{1+a}}{D(u)A(u)^{2a}}.
\end{equation}
When several spaces occur in the same calculation, we use subscripts
on $Q$ and $D$ to specify the space.

To deduce \eqref{eq:nash} on $X$ from \eqref{eq:nash} on $Y_1,\ldots,Y_m$,
let $I$ be a finite index set and suppose that $A_i,B_i,D_i\ge0$ and
$B_i^{1+a}\le K D_i A_i^{2a}$ for all $i\in I$ with the same $K>0$.
By H\"older's inequality with
exponents $1+a$ and $(1+a)/a$, we have
\begin{equation}\label{eq:sum}
 \sum_{i\in I}B_i
 \le K^{1/(1+a)}\sum_{i\in I}D_i^{1/(1+a)}(A_i^2)^{a/(1+a)}
 \le K^{1/(1+a)}\left(\sum_{i\in I}D_i\right)^{1/(1+a)}
 \left(\sum_{i\in I}A_i^2\right)^{a/(1+a)}.
\end{equation}

We are now in a position to prove Theorem~\ref{thm:nash}.\par\nopagebreak
\begin{proof}[Proof of Theorem~\ref{thm:nash}]
It remains to prove that $C^*(X)<\infty$ for the spaces in \eqref{ass:joining}
and that $C^*(X)>0$ for every $X\in\WW$.
Let $X$ be as in \eqref{ass:joining}. For $u\in\FF\cap L^1(X,\mu)$
and $1\le i\le m$, set
\[
 A_i=c_i\int_{Y_i}|u_i|\,d\mu^{(i)},\qquad
 B_i=c_i\int_{Y_i}u_i^2\,d\mu^{(i)},\qquad D_i=k_iD^{(i)}(u_i).
\]
By \eqref{eq:nash} on $Y_i$ with $a=2/d_s$, we have
\begin{equation}\label{eq:copy-nash}
 B_i^{1+a}\le c_i^{1+a}C^*(Y_i)\frac{D_i}{k_i}
 \left(\frac{A_i}{c_i}\right)^{2a}
 =\frac{c_i^{1-a}}{k_i}C^*(Y_i)D_i A_i^{2a}.
\end{equation}
Applying \eqref{eq:sum} to \eqref{eq:copy-nash} and using
$B(u)=\sum_{i=1}^m B_i$ and $D(u)=\sum_{i=1}^m D_i$, we obtain
\begin{equation}\label{eq:joined-upper}
 B(u)^{1+a}\le
 \left(\max_{1\le i\le m}\frac{c_i^{1-a}}{k_i}C^*(Y_i)\right)
 D(u)\left(\sum_{i=1}^m A_i^2\right)^a .
\end{equation}
Since $\sum_{i=1}^m A_i^2\le(\sum_{i=1}^m A_i)^2=A(u)^2$, it follows that
\[
 C^*(X)\le\max_{1\le i\le m}\frac{c_i^{1-a}}{k_i}C^*(Y_i)<\infty .
\]

Finally, let $H$ be a cell in $X\in\WW$ and take $0<\varepsilon<\mu(H)$.
By \eqref{eq:density} and the zero extension in the proof of
Lemma~\ref{lem:closed}, there exists $v\in\FF\cap L^1(X,\mu)$ with
\[
 v\ge0,\qquad\operatorname{supp}v\subseteq H,\qquad
 \|\mathbf1_H-v\|_2^2<\varepsilon<\mu(H)=\|\mathbf1_H\|_2^2 .
\]
Since $B(v)>0$, by \eqref{eq:nash} with a finite constant we have
$D(v)>0$ and hence
\[
 C^*(X)\ge Q(v)=\frac{B(v)^{1+a}}{D(v)A(v)^{2a}}>0 .
\]
This completes the proof.
\end{proof}

Although \eqref{ass:periods} is not needed in the proof of
Theorem~\ref{thm:nash}, we shall use it in
Lemma~\ref{lem:att-single} to transfer functions to a fixed finite
union $U$ of cells. For this purpose, we first prove uniform convergence
on $U$ along a subsequence under a bound on $A_U(u_j)+D_U(u_j)$.

\begin{lemma}\label{lem:patch-compact}
Let $U$ be a nonempty finite union of cells in $\mathcal Q_h$ on $Y$, and let $(u_j)$ be a
sequence in $C(U)$ such that $\sup_j(A_U(u_j)+D_U(u_j))<\infty$. Then there
exist $u\in C(U)$ and a subsequence $(u_{j_k})$ such that
\[
 u_{j_k}\rightarrow u\quad\text{in }C(U)\quad\text{as }k\rightarrow\infty,\qquad
 D_U(u)\le\liminf_{j\rightarrow\infty}D_U(u_j).
\]
\end{lemma}
\begin{proof}
Choose a subsequence $(u_{j_k})$ such that
$D_U(u_{j_k})\rightarrow\liminf_{j\rightarrow\infty}D_U(u_j)$ as $k\rightarrow\infty$. For each $C=g_C
K_t\in\mathcal Q_h$ contained in $U$, \eqref{eq:cell-form},
\eqref{eq:cell-mass} and \eqref{eq:cell-variance} give
\[
 \begin{aligned}
 &\sup_j\bigl(\|u_j\circ g_C\|_{L^2(K_t,\mu_t)}^2+\EE_t(u_j\circ g_C,u_j\circ g_C)\bigr)\\
 &\qquad=\sup_j\bigl(q_C^S B_C(u_j)+q_C^{-1}D_C(u_j)\bigr)
 \le\sup_j\bigl(q_C^S B_U(u_j)+q_C^{-1}D_U(u_j)\bigr)<\infty.
 \end{aligned}
\]
Applying \cite[Lemma~9.7]{kig12} to $(u_{j_k}\circ g_C)$ on $K_t$
for each of the finitely many cells and passing to a further subsequence,
we obtain continuous functions $u_C$ on $C$ such that
\[
 \lim_{k\rightarrow\infty}\sup_{x\in C}|u_{j_k}(x)-u_C(x)|=0,\qquad
 u_C(x)=\lim_{k\rightarrow\infty}u_{j_k}(x)=u_F(x)\quad\forall\,x\in C\cap F .
\]
Thus $u|_C=u_C$ defines $u\in C(U)$ with
\[
 \|u_{j_k}-u\|_{C(U)}=\max_{\substack{C\in\mathcal Q_h\\C\subseteq U}}\sup_{x\in C}|u_{j_k}(x)-u(x)|\rightarrow0\quad\text{as }k\rightarrow\infty.
\]
By \eqref{eq:compact-level} and \eqref{eq:finite-form}, summing over the finitely many cells
$C\in\mathcal Q_h$ contained in $U$, we obtain
\[
 D_U(u)=\sum_C D_C(u)\le\sum_C\liminf_{k\rightarrow\infty}D_C(u_{j_k})
 \le\liminf_{k\rightarrow\infty}D_U(u_{j_k})=\liminf_{j\rightarrow\infty}D_U(u_j).
\]
This completes the proof.
\end{proof}

\section{Attainment of the best constant and qualitative stability}\label{sec:attainment}

In this section, we prove Theorems~\ref{thm:attain} and~\ref{thm:stability}.
For both results, we first consider a maximizing sequence of probability
densities on a single blow-up $Y$. We call $v\in\mathcal M_Y$ an extremal
density if $v\ge0$ and $A(v)=1$.

By Lemma~\ref{lem:patch-compact}, a sequence $(u_j)$ in $C(P)$ on a fixed
finite union $P$ of cells in $\mathcal Q_h$ has a uniformly convergent
subsequence if $\sup_j(A_P(u_j)+D_P(u_j))<\infty$. Since the supports
of the densities need not lie in any such $P$, we truncate the densities
and transfer the truncated functions to a fixed $P$. We then use
Lemma~\ref{lem:att-single} to prove both the attainment of $C^*(Y)$ and
qualitative stability on $Y$. For $X$ as in \eqref{ass:joining}, we
shall use Lemma~\ref{lem:att-marks} to prove \eqref{eq:joined-best}
and the attainment of $C^*(X)$.

\subsection{Functions with prescribed boundary values}
In this subsection, we construct a nonnegative function $b\in\FF_t$ with prescribed values on $F_t^{(0)}$. To truncate a density on neighboring cells, we need $|\EE_t(b,\psi)|\le M\|\psi\|_{L^1(K_t,\mu_t)}$ for every $\psi\in\FF_t$, including those with $\psi|_{F_t^{(0)}}\ne0$.

\begin{lemma}\label{lem:att-barrier}
There exists $M>0$, depending only on the finite system in \eqref{ass:cells} and \eqref{ass:forms}, such that for every type $t$ and every $Z\subseteq F_t^{(0)}$ there are $b\in\FF_t$ and $g\in L^\infty(K_t,\mu_t)$ with $\|g\|_\infty\le M$ satisfying
\begin{equation}\label{eq:att-barrier}
 b\ge0,\quad b|_Z=0,\quad b|_{F_t^{(0)}\setminus Z}=1,\qquad
 \EE_t(b,\psi)=\int_{K_t}g\psi\,d\mu_t\quad\forall\,\psi\in\FF_t.
\end{equation}
\end{lemma}

\begin{proof}
By \eqref{ass:cells}, we may choose $k\ge1$ such that
\[
 \max_{t,\,w:t\to s,\,|w|=k}\diam K_w
 <\min_t\min_{\substack{p,q\in F_t^{(0)}\\p\ne q}}\operatorname{dist}_{K_t}(p,q).
\]
Set $\eta=(2\rho_+^{k(1+S)})^{-1}$. Then
\[
 \#(K_w\cap F_t^{(0)})\le1\quad\forall\,w\in E_t^k,\qquad
 \eta\rho_+^{k(1+S)}=\tfrac12 .
\]
For each type $t$ and $z\in\{\eta,1\}^{F_t^{(0)}}$, we first construct
$b_z\in\FF_t$ with $b_z|_{F_t^{(0)}}=z$ and $\min_{K_t}b_z\ge\eta/2$.

By the proof of Lemma~\ref{lem:closed}, $(\EE_t,\FF_t)$ is a regular
Dirichlet form on $L^2(K_t,\mu_t)$. Let $G_1$ be its resolvent at $1$
and $\|\cdot\|_p$ the norm in $L^p(K_t,\mu_t)$. Then, for every
$f\in C(K_t)$, we have $G_1 f\in\FF_t$ and, by \cite[(1.3.7)]{fot},
\begin{equation}\label{eq:resolvent-at-one}
 \EE_t(G_1 f,v)+\int_{K_t}(G_1 f)v\,d\mu_t=\int_{K_t}fv\,d\mu_t
 \qquad\forall\,v\in\FF_t.
\end{equation}
Let $v\in\FF_t$ satisfy
\[
 \EE_t(G_1 f,v)+\int_{K_t}(G_1 f)v\,d\mu_t=0\qquad\forall\,f\in C(K_t) .
\]
Since $v\in\FF_t\subset C(K_t)$, we may take $f=v$. Then
\[
0=\EE_t(G_1 v,v)+\int_{K_t}(G_1 v)v\,d\mu_t=\|v\|_2^2.
\]
As $\operatorname{supp}\mu_t=K_t$, we have $v=0$ on $K_t$. Thus $G_1(C(K_t))$ is dense in $\FF_t$ with respect to the norm $v\mapsto(\EE_t(v,v)+\|v\|_2^2)^{1/2}$.
For $v\in\FF_t$, \eqref{eq:cell-osc} gives
\[
 \|v\|_\infty\le m_t^{-1}\int_{K_t}|v|\,d\mu_t+\sup_{K_t}v-\inf_{K_t}v
 \le m_t^{-1/2}\|v\|_2+\sqrt{R\EE_t(v,v)}.
\]

Let $h_i$ be the harmonic extension of $\mathbf1_{\{i\}}$ from $F_t^{(0)}$ for $i\in F_t^{(0)}$. Choose $f_{n,i}\in C(K_t)$ such that $u_{n,i}=G_1 f_{n,i}$ satisfies
\[
 \EE_t(u_{n,i}-h_i,u_{n,i}-h_i)+\|u_{n,i}-h_i\|_2^2\rightarrow0
 \quad\text{as }n\rightarrow\infty .
\]
Since $\|u_{n,i}-h_i\|_\infty\rightarrow0$ as $n\rightarrow\infty$ for
every $i$, the matrices $P_n=(u_{n,i}(j))_{j,i\in F_t^{(0)}}$ satisfy
$\|P_n-I\|\rightarrow0$ and $\det P_n\rightarrow1$ as $n\rightarrow\infty$.
Hence $P_n$ is invertible for all sufficiently large $n$ and
$P_n^{-1}\rightarrow I$ as $n\rightarrow\infty$. By the finiteness of
$\{\eta,1\}^{F_t^{(0)}}$, we obtain
\[
 \max_{z\in\{\eta,1\}^{F_t^{(0)}}}
 \left\|\sum_i(P_n^{-1}z)_iu_{n,i}-\sum_i z_i h_i\right\|_\infty
 \rightarrow0\quad\text{as }n\rightarrow\infty .
\]
By \eqref{eq:harmonic-cell-range} with $k=0$ and the continuity of
$\sum_i z_i h_i$ on $K_t$,
$\sum_i z_i h_i\ge\min_i z_i\ge\eta$ on $K_t$. For each $t$ we may therefore fix $n$, independently of $z$, so that
\[
 \sum_i(P_n^{-1}z)_i u_{n,i}\ge\eta/2\quad\text{on }K_t
 \qquad\forall\,z\in\{\eta,1\}^{F_t^{(0)}} .
\]
For $f_z=\sum_i(P_n^{-1}z)_if_{n,i}$ and $b_z=G_1 f_z$, we have
\[
 b_z\ge\eta/2\quad\text{on }K_t,\qquad b_z|_{F_t^{(0)}}=P_nP_n^{-1}z=z .
\]
Taking $f=f_z$ and $v=\psi$ in \eqref{eq:resolvent-at-one}, we obtain
\[
 \EE_t(b_z,\psi)=\int_{K_t}g_z\psi\,d\mu_t
 \qquad\forall\,\psi\in\FF_t,\qquad g_z=f_z-b_z\in C(K_t).
\]
We make these choices for every type $t$ and denote the resulting pair
by $(b_{t,z},g_{t,z})$.

To obtain zero boundary values on $Z$, we first consider families
\[
 (b^{t,Z},g^{t,Z})_{t,Z}\in
 \prod_{t,Z}(\FF_t\times L^\infty(K_t,\mu_t))
\]
for which there exists $\xi\ge0$ such that, for every $t$ and $Z$,
\begin{equation}\label{eq:att-families}
 \begin{gathered}
 b^{t,Z}\ge0,\quad b^{t,Z}|_Z=\xi,\quad b^{t,Z}|_{F_t^{(0)}\setminus Z}=1,\\
 \EE_t(b^{t,Z},\psi)=\int_{K_t}g^{t,Z}\psi\,d\mu_t\qquad\forall\,\psi\in\FF_t.
 \end{gathered}
\end{equation}
For $\xi=1$ we may take $b^{t,Z}=1$ and $g^{t,Z}=0$ for all $t,Z$.
We prove that the families satisfying \eqref{eq:att-families} form a closed subset of
$\prod_{t,Z}(C(K_t)\times L^\infty(K_t,\mu_t))$ with the maximum norm.
Let $(b_n^{t,Z},g_n^{t,Z})_{t,Z}$ be a sequence of such families with
common values $\xi_n$ and suppose that
\[
 \max_{t,Z}\max\{\|b_n^{t,Z}-b^{t,Z}\|_\infty,\|g_n^{t,Z}-g^{t,Z}\|_\infty\}
 \rightarrow0\quad\text{as }n\rightarrow\infty .
\]
Fix $t,Z$ and omit the superscripts. Taking $\psi=b_n-b_m$ in
\eqref{eq:att-families} for $(b_n,g_n)$ and $(b_m,g_m)$ and subtracting, we obtain
\[
 \EE_t(b_n-b_m,b_n-b_m)=\int_{K_t}(g_n-g_m)(b_n-b_m)\,d\mu_t\le m_t\|b_n-b_m\|_\infty\|g_n-g_m\|_\infty .
\]
Thus $\EE_t(b_n-b_m,b_n-b_m)+\|b_n-b_m\|_2^2\rightarrow0$ as $m,n\rightarrow\infty$.
Since $(\EE_t,\FF_t)$ is closed on $L^2(K_t,\mu_t)$ and
$\|b_n-b\|_2\le m_t^{1/2}\|b_n-b\|_\infty\rightarrow0$ as $n\rightarrow\infty$,
$b\in\FF_t$ and $\EE_t(b_n-b,b_n-b)\rightarrow0$ as $n\rightarrow\infty$.
For each $\psi\in\FF_t$, the Cauchy--Schwarz inequality and the convergence of $g_n$
in $L^\infty(K_t,\mu_t)$ give
\[
 \begin{aligned}
 |\EE_t(b_n-b,\psi)|&\le\EE_t(b_n-b,b_n-b)^{1/2}\EE_t(\psi,\psi)^{1/2}
 \rightarrow0 &&\text{as }n\rightarrow\infty,\\
 \left|\int_{K_t}(g_n-g)\psi\,d\mu_t\right|&\le\|g_n-g\|_\infty\|\psi\|_1
 \rightarrow0 &&\text{as }n\rightarrow\infty .
 \end{aligned}
\]
It follows that
\[
 \EE_t(b,\psi)=\lim_{n\rightarrow\infty}\EE_t(b_n,\psi)
 =\lim_{n\rightarrow\infty}\int_{K_t}g_n\psi\,d\mu_t=\int_{K_t}g\psi\,d\mu_t .
\]
Fix $p_0\in F_0^{(0)}$. Since $b_n^{t,Z}\rightarrow b^{t,Z}$ uniformly on $K_t$, $b^{t,Z}\ge0$,
$b^{t,Z}|_{F_t^{(0)}\setminus Z}=1$ and
\[
 b^{t,Z}(p)=\lim_{n\rightarrow\infty}\xi_n
 =b^{0,F_0^{(0)}}(p_0)=:\xi\ge0\qquad\forall\,t,Z,\quad p\in Z.
\]
Hence $(b^{t,Z},g^{t,Z})_{t,Z}$ satisfies \eqref{eq:att-families}.

We now construct a family with common value $\eta\xi$ on $Z$. For $w:t\to s$ with $|w|=k$, set
\[
 Z_w=\phi_w^{-1}(Z\cap K_w)\subseteq F_s^{(0)},\qquad
 z_w(i)=\begin{cases}1,&\text{if }\phi_w(i)\in F_t^{(0)},\\ \eta,&\text{if }\phi_w(i)\notin F_t^{(0)}\end{cases}
 \quad\forall\,i\in F_s^{(0)}.
\]
Here $Z_w\subseteq F_s^{(0)}$ follows by applying \eqref{ass:cells} along $w$.
On $K_s$ define $\widetilde b^{t,Z}\circ\phi_w$ pointwise and
$\widetilde g^{t,Z}\circ\phi_w$ $\mu_s$-a.e. by
\[
 (\widetilde b^{t,Z}\circ\phi_w,\rho_w^{-1-S}\widetilde g^{t,Z}\circ\phi_w)=
 \begin{cases}
 (b_{s,z_w},g_{s,z_w}),&\text{if }Z_w=\varnothing,\\
 \eta(b^{s,Z_w},g^{s,Z_w}),&\text{if }Z_w\ne\varnothing .
 \end{cases}
\]
For $x\in V_{K_w}$, the choice $\#(K_w\cap F_t^{(0)})\le1$ gives
\[
 \widetilde b^{t,Z}(x)=\begin{cases}
 \eta,&\text{if }x\notin F_t^{(0)},\\
 \eta\xi,&\text{if }x\in Z,\\
 1,&\text{if }x\in F_t^{(0)}\setminus Z .
 \end{cases}
\]
Hence $\widetilde b^{t,Z}\in C(K_t)$ and $\widetilde b^{t,Z}\ge0$. Since $\mu_t(K_w\cap K_v)=0$ for distinct $w,v\in E_t^k$,
$\widetilde g^{t,Z}\in L^\infty(K_t,\mu_t)$ is defined a.e.
For $\psi\in C(K_t)$, grouping the summands in \eqref{eq:compact-level}
by their first $k$ edges and passing to the limit gives, in $[0,\infty]$,
\[
 \EE_t(\psi,\psi)=\sum_{\substack{w:t\to s\\ |w|=k}}
 \rho_w\EE_s(\psi\circ\phi_w,\psi\circ\phi_w).
\]
Since $\widetilde b^{t,Z}\circ\phi_w\in\FF_s$
for each $w:t\to s$ of length $k$, it follows that $\widetilde b^{t,Z}\in\FF_t$.
For $\psi\in\FF_t$, polarization, $\rho_w\rho_w^{-1-S}=\rho_w^{-S}$
and \eqref{eq:cell-mass} give
\[
 \begin{aligned}
 \EE_t(\widetilde b^{t,Z},\psi)
 &=\sum_{\substack{w:t\to s\\ |w|=k}}\rho_w
 \EE_s(\widetilde b^{t,Z}\circ\phi_w,\psi\circ\phi_w)\\
 &=\sum_{\substack{w:t\to s\\ |w|=k}}\rho_w^{-S}
 \int_{K_s}(\widetilde g^{t,Z}\circ\phi_w)(\psi\circ\phi_w)\,d\mu_s
 =\int_{K_t}\widetilde g^{t,Z}\psi\,d\mu_t .
 \end{aligned}
\]

For two families satisfying \eqref{eq:att-families}, set
$\Delta b^{t,Z}=b_1^{t,Z}-b_2^{t,Z}$ and
$\Delta g^{t,Z}=g_1^{t,Z}-g_2^{t,Z}$, and use the same convention for
$\widetilde b,\widetilde g$. For $w:t\to s$ with $|w|=k$, we have, pointwise
in the first component and $\mu_s$-a.e.\ in the second,
\[
 (\Delta\widetilde b^{t,Z}\circ\phi_w,\Delta\widetilde g^{t,Z}\circ\phi_w)
 =\begin{cases}
 (0,0),&\text{if }Z_w=\varnothing,\\
 (\eta\Delta b^{s,Z_w},\eta\rho_w^{1+S}\Delta g^{s,Z_w}),&\text{if }Z_w\ne\varnothing .
 \end{cases}
\]
Taking the maximum over all $t,Z$ and all paths of length $k$ and using $\rho_w\le\rho_+^k$, we obtain
\[
 \begin{aligned}
 \max_{t,Z}\|\Delta\widetilde b^{t,Z}\|_\infty
 &\le\eta\max_{t,Z}\|\Delta b^{t,Z}\|_\infty,\\
 \max_{t,Z}\|\Delta\widetilde g^{t,Z}\|_\infty
 &\le\eta\rho_+^{k(1+S)}\max_{t,Z}\|\Delta g^{t,Z}\|_\infty
 =\tfrac12\max_{t,Z}\|\Delta g^{t,Z}\|_\infty .
 \end{aligned}
\]
Thus the map $(b^{t,Z},g^{t,Z})_{t,Z}\mapsto
(\widetilde b^{t,Z},\widetilde g^{t,Z})_{t,Z}$ has Lipschitz constant at
most $1/2$ in the maximum norm. By the contraction mapping theorem,
it has a fixed point with $\xi=\eta\xi$, whence $\xi=0$. Taking $M=1+\max_{t,Z}\|g^{t,Z}\|_\infty$
gives \eqref{eq:att-barrier}. This completes the proof.
\end{proof}

\subsection{Truncation and passage to the limit}
In this subsection, we truncate the densities in a maximizing sequence
on a single blow-up $Y$ and transfer the resulting functions to a fixed finite union of cells in order to apply Lemma~\ref{lem:patch-compact}. To estimate the mass removed by truncation, let
$b=1/a=S/(1+S)\in(0,1)$ and $L=a(C^*(Y))^b/(1+a)^{1+b}$.
For $u\in\mathcal U_Y$ and $s>0$, set
\begin{equation}\label{eq:ex-R}
 t_u=\frac{(1+a)D(u)}{B(u)},\qquad
 R_s(u)=sD(u)-B(u)+Ls^{-b}A(u)^2,
\end{equation}
and set $R_s(0)=0$ for $s>0$. For $u\in\mathcal U_Y$, by
Theorem~\ref{thm:nash} and \eqref{eq:ex-R}, we have $t_u>0$ and
\[
 \frac{d}{ds}\big(s^bR_s(u)\big)
 =s^{b-1}\big((1+b)sD(u)-bB(u)\big)
 =bB(u)s^{b-1}(st_u-1)\qquad\forall\,s>0.
\]
Thus $s^bR_s(u)$ attains its minimum only at $s=1/t_u$. Substituting $D(u)/t_u=B(u)/(1+a)$ and using \eqref{eq:nash-q}, we obtain
\begin{equation}\label{eq:ex-min}
 s^bR_s(u)\ge t_u^{-b}R_{1/t_u}(u)
 =LA(u)^2[1-(1-\delta_Y(u))^b]\ge0 .
\end{equation}

\begin{lemma}\label{lem:ex-cut}
There exists an integer $N_0\ge1$, depending only on $Y$, with the
following property. Let $\rho\in\FF$ be a probability density with
$0\le\delta_Y(\rho)\le\varepsilon\le1/4$ and set $h=t_\rho^{1/(1+S)}$.
There exist a connected union $P$ of at most $N_0$ cells of $\mathcal Q_h$
and a probability density $r\in\FF$ supported in $P$ such that
\begin{equation}\label{eq:ex-cut}
 0\le r\le2\rho,\qquad \|\rho-r\|_1\le4\varepsilon,\qquad
 \delta_Y(r)\le4\varepsilon/b .
\end{equation}
\end{lemma}

\begin{proof}
Taking $s=1/t_\rho=h^{-1-S}$ in \eqref{eq:ex-R} and \eqref{eq:ex-min}
and using $s^{-b}=h^S$ and $1-(1-v)^b\le v$ for $0\le v\le1$, we obtain
\[
 \begin{aligned}
 B(\rho)^a&=\frac{C^*(Y)(1-\delta_Y(\rho))h^{1+S}}{1+a},\\
 D(\rho)&=\frac{h^{1+S}B(\rho)}{1+a}
 \le\frac1{1+a}\left(\frac{C^*(Y)}{1+a}\right)^bh^{1+2S},\\
 R_s(\rho)&=Lh^S[1-(1-\delta_Y(\rho))^b]
 \le L\varepsilon h^S .
 \end{aligned}
\]
With $M$ as in Lemma~\ref{lem:att-barrier}, fix
$\tau=L/[4(1+M\rho_+^{1+S})]$.
Let $\mathcal I=\{E\in\mathcal Q_h:\sup_E\rho>\tau h^S\}$ and set
\[
 \mathcal N=\{F\in\mathcal Q_h\setminus\mathcal I:
          F\cap E\ne\varnothing\ \text{for some }E\in\mathcal I\}.
\]
For $E\in\mathcal I$, \eqref{eq:stop-scale}, \eqref{eq:cell-mass} and \eqref{eq:cell-osc} give
\[
 \begin{aligned}
 \inf_E\rho\ge\tau h^S/2
 &\ \Longrightarrow\ A_E(\rho)\ge\tfrac12\tau h^S\mu(E)\ge\frac{\tau m_-}{2\rho_+^S},\\
 \inf_E\rho<\tau h^S/2
 &\ \Longrightarrow\ D_E(\rho)\ge\frac{q_E}{R}(\sup_E\rho-\inf_E\rho)^2
 \ge\frac{\tau^2h^{1+2S}}{4R}.
 \end{aligned}
\]
Summing over $\mathcal I$ and using \eqref{eq:cell-sum}, $A(\rho)=1$
and $D(\rho)\le (C^*(Y)/(1+a))^bh^{1+2S}/(1+a)$, we obtain
\[
 \begin{aligned}
 \#\mathcal I
 &\le\frac{2\rho_+^S}{\tau m_-}A(\rho)
 +\frac{4R}{\tau^2h^{1+2S}}D(\rho)\\
 &\le\frac{2\rho_+^S}{\tau m_-}
 +\frac{4R}{\tau^2(1+a)}\left(\frac{C^*(Y)}{1+a}\right)^b.
 \end{aligned}
\]
With $N,b_0$ as in Lemma~\ref{lem:stop-cells}, by \eqref{eq:neighbors} we have
\[
 \#\mathcal I+\#\mathcal N
 \le\big[1+(\max_t|F_t^{(0)}|)(N^{b_0+1}-1)\big]\#\mathcal I .
\]
Hence $\#\mathcal I+\#\mathcal N\le N_0$ for some integer $N_0$ depending
only on $C^*(Y)$ and the finite system in \eqref{ass:cells} and \eqref{ass:forms},
independently of $\rho$, $h$ and $\varepsilon$.

For $E=g_E K_t\in\mathcal N$, take $b_E,G_E$ as in Lemma~\ref{lem:att-barrier} with
$Z=g_E^{-1}(V_E\setminus\bigcup_{F\in\mathcal I}F)$ and set
$W_E=\tau h^S b_E\circ g_E^{-1}$. Then $W_E\ge0$ and
\[
 W_E(x)=
 \begin{cases}
 \tau h^S,&\text{if }x\in V_E\cap\bigcup_{F\in\mathcal I}F,\\
 0,&\text{if }x\in V_E\setminus\bigcup_{F\in\mathcal I}F .
 \end{cases}
\]
For $\psi\in C(E)$ with $D_E(\psi)<\infty$, apply \eqref{eq:att-barrier} to $\psi\circ g_E$. By \eqref{eq:cell-form}, \eqref{eq:cell-mass} and \eqref{eq:stop-scale},
\begin{equation}\label{eq:ex-neighbor}
 \begin{aligned}
 s|D_E(W_E,\psi)|
 &=s\tau h^Sq_E^{1+S}\left|\int_E(G_E\circ g_E^{-1})\psi\,d\mu\right|\\
 &\le M\tau h^S\rho_+^{1+S}\int_E|\psi|\,d\mu .
 \end{aligned}
\end{equation}

Set $W_E=0$ for $E\notin\mathcal I\cup\mathcal N$ and define
\[
 \phi|_E=\begin{cases}
 0,&\text{if }E\in\mathcal I,\\
 (\rho-W_E)_+,&\text{if }E\in\mathcal Q_h\setminus\mathcal I .
 \end{cases}
\]
Since $\sup_E\rho\le\tau h^S$ for $E\in\mathcal Q_h\setminus\mathcal I$, we have for distinct $E,F\in\mathcal Q_h$ and $x\in E\cap F$
\[
 (\phi|_E)(x)=(\phi|_F)(x)=
 \begin{cases}
 0,&\text{if }x\in\bigcup_{G\in\mathcal I}G,\\
 \rho(x),&\text{if }x\notin\bigcup_{G\in\mathcal I}G .
 \end{cases}
\]
Thus $\phi\in C(Y)$ by Lemma~\ref{lem:stop-cells}.
Since $0\le\phi\le\rho$, $\phi\in L^1(Y,\mu)\cap L^2(Y,\mu)$. By \eqref{eq:compact-level}, \eqref{eq:finite-form}, \eqref{eq:cell-sum} and $|x_+-y_+|\le|x-y|$,
\[
 D(\phi)\le\sum_{E\notin\mathcal I}D_E(\rho-W_E)
 \le2D(\rho)+2\sum_{E\in\mathcal N}D_E(W_E)<\infty .
\]
Hence $\phi\in\FF$. For $E\in\mathcal Q_h\setminus\mathcal I$, let
$f=\rho|_E-W_E$, so that $\phi|_E=f_+$. Since
\[
 (f(p)-f(q))(\phi(p)-\phi(q))\ge(\phi(p)-\phi(q))^2
 \qquad\forall\,p,q\in E,
\]
by \eqref{eq:compact-level}, \eqref{eq:finite-form} and polarization, we obtain
\[
 D_E(f,\phi)=\lim_{k\rightarrow\infty}D_{E,k}(f,\phi)
 \ge\lim_{k\rightarrow\infty}D_{E,k}(\phi)=D_E(\phi).
\]
Here $4D_{E,k}(f,\phi)=D_{E,k}(f+\phi)-D_{E,k}(f-\phi)$.
By \eqref{eq:cell-sum} and the Cauchy--Schwarz inequality,
\[
 \sum_{E\in\mathcal Q_h}|D_E(\rho,\phi)|
 \le\sqrt{D(\rho)D(\phi)}<\infty .
\]
Polarizing \eqref{eq:cell-sum} and using $\phi|_E=0$ for $E\in\mathcal I$, we have
\[
 D(\rho,\phi)=\sum_{E\in\mathcal Q_h}D_E(\rho,\phi)
 =\sum_{E\in\mathcal Q_h\setminus\mathcal I}D_E(\rho,\phi).
\]
Taking $\psi=\phi|_E\ge0$ in \eqref{eq:ex-neighbor} for $E\in\mathcal N$, we obtain
\begin{equation}\label{eq:cut-cross-term}
 \begin{aligned}
 sD(\rho,\phi)&\ge sD(\phi)+s\sum_{E\in\mathcal N}D_E(W_E,\phi)\\
  &\ge sD(\phi)-M\tau h^S\rho_+^{1+S}\sum_{E\in\mathcal N}\int_E\phi\,d\mu\\
  &\ge sD(\phi)-M\tau h^S\rho_+^{1+S}A(\phi).
 \end{aligned}
\end{equation}

Set $g=\rho-\phi$ and $m=A(\phi)$. Since $0\le\phi\le\rho$ and $\rho\le\tau h^S$ on $\{\phi>0\}$,
\[
 A(g)=1-m,\qquad 0\le m\le1,\qquad
 \int_Y\rho\phi\,d\mu\le\tau h^Sm .
\]
Expanding $R_s(g)$ and using \eqref{eq:cut-cross-term},
$\int_Y\rho\phi\,d\mu\le\tau h^Sm$, $2m-m^2\ge m$ and
$2(1+M\rho_+^{1+S})\tau\le L/2$, we obtain
\begin{equation}\label{eq:cut-mass}
\begin{aligned}
 0\le R_s(g)&=R_s(\rho)+sD(\phi)-2sD(\rho,\phi)
 +2\int_Y\rho\phi\,d\mu-B(\phi)-Lh^S(2m-m^2)\\
 &\le R_s(\rho)-sD(\phi)
 +2(1+M\rho_+^{1+S})\tau h^S m-Lh^S(2m-m^2)\\
 &\le R_s(\rho)-sD(\phi)-Lh^S m/2 .
\end{aligned}
\end{equation}
It follows that
\[
 0\le m\le\frac{2R_s(\rho)}{Lh^S}\le2\varepsilon .
\]
Let $U=\bigcup_{E\in\mathcal I\cup\mathcal N}E$. Since $\phi|_E=\rho|_E$
for $E\notin\mathcal I\cup\mathcal N$ and $U$ is closed, we have
\[
 \operatorname{supp}g\subseteq U,\qquad
 \int_U g\,d\mu=1-m\ge1-2\varepsilon\ge1/2.
\]
Letting $U_1,\ldots,U_n$ be the connected components of $U$,
we obtain by the connectedness of each cell
\[
 U_i=\bigcup_{\substack{E\in\mathcal I\cup\mathcal N\\E\subseteq U_i}}E
 \qquad\forall\,1\le i\le n .
\]
Since $g\in C(Y)$ and $g=0$ on $Y\setminus U$, we have $g|_{\partial_Y U}=0$.
By Lemma~\ref{lem:patch-zero} and the disjointness of the components,
\[
 Z_{U_i}\subseteq Z_U=\partial_Y U\qquad\forall\,1\le i\le n .
\]
Thus $g|_{Z_{U_i}}=0$ and the extension of $g|_{U_i}$ by zero satisfies
$g_i=g\mathbf1_{U_i}\in\FF$.
Relabel the components so that $A(g_1)=\max_{1\le i\le n}A(g_i)$ and
set $P=U_1$ and $a_*=A(g_1)$. Since
\[
 D(g)=\sum_iD(g_i),\qquad B(g)=\sum_iB(g_i),\qquad
 \sum_i A(g_i)^2\le a_*A(g),
\]
by \eqref{eq:ex-R} and \eqref{eq:ex-min} we obtain
\[
 \begin{aligned}
 R_s(g)&=\sum_iR_s(g_i)+Lh^S\left(A(g)^2-\sum_i A(g_i)^2\right)\\
 &\ge R_s(g_1)+Lh^SA(g)(A(g)-a_*).
 \end{aligned}
\]
Using $R_s(g_1)\ge0$, $A(g)\ge1/2$ and \eqref{eq:cut-mass}, we have
\[
 \frac{1-a_*}{2}=\frac m2+\frac{A(g)-a_*}{2}
 \le\frac m2+\frac{R_s(g)}{Lh^S}\le\frac{R_s(\rho)}{Lh^S}\le\varepsilon .
\]
Hence $a_*\ge1-2\varepsilon\ge1/2$. Taking $r=g_1/a_*$, we have
$A(r)=1$, $0\le r\le2\rho$ and
\[
 \|\rho-r\|_1\le\|\rho-g_1\|_1+\|g_1-r\|_1=2(1-a_*)\le4\varepsilon .
\]
Since $1-(1-v)^b\ge bv$ for $0\le v\le1$, \eqref{eq:ex-min} gives
\[
 b\delta_Y(r)\le\frac{R_s(r)}{Lh^S}
 =\frac{R_s(g_1)}{Lh^Sa_*^2}\le\frac{4R_s(g)}{Lh^S}\le4\varepsilon .
\]
This completes the proof.
\end{proof}

For a nonnegative extremal function $u$ on $Y$, applying
Lemma~\ref{lem:ex-cut} with $\rho=u/A(u)$ and $\varepsilon=0$ gives
$\|\rho-r\|_1=0$. Since $\rho,r\in C(Y)$ and $\operatorname{supp}\mu=Y$,
we have $\rho=r$ on $Y$ and hence $\operatorname{supp}u=\operatorname{supp}r
\subseteq P$, which is compact.

For a maximizing sequence $(\rho_j)$ of densities, the sets $P_j$ in Lemma~\ref{lem:ex-cut} may depend on $j$. To apply Lemma~\ref{lem:patch-compact}, we need to transfer the truncated densities to a fixed union of cells. Using \eqref{ass:periods}, we shall show that the ratios $q_E/q_F$ for $E,F\in\mathcal Q_{h_j}$ contained in $P_j$ take only finitely many values.

\begin{lemma}\label{lem:att-single}
Let $\rho_j\in\FF$ be probability densities on $Y$ with
$\delta_Y(\rho_j)\le\varepsilon_j$, where $\varepsilon_j\rightarrow0$ as $j\rightarrow\infty$.
After passage to a subsequence, there exist a fixed connected finite union $P$ of cells, probability densities $w_j\in\FF$ and extremal densities $w,v_j$ on $Y$ such that $\operatorname{supp}w\subset P$ and
\begin{align}
 &\operatorname{supp}w_j\subset P,\qquad
 \delta_Y(w_j)\le 4\varepsilon_j/b,\qquad
 D(w_j-w)\rightarrow0\quad\text{as }j\rightarrow\infty,\label{eq:ex-strong}\\
 &\|\rho_j-v_j\|_1\le 4\varepsilon_j+\|w_j-w\|_1\rightarrow0
 \qquad\text{as }j\rightarrow\infty .\label{eq:ex-tv}
\end{align}
\end{lemma}

\begin{proof}
For all sufficiently large $j$, take $h_j,P_j,r_j$ as in Lemma~\ref{lem:ex-cut}.

We first show that $q_E/q_F$ takes only finitely many values for
$E,F\in\mathcal Q_h$ with $E\ne F$ and $x\in E\cap F$, independently
of $h>0$. As in the proof of Lemma~\ref{lem:stop-cells}, choose $n$
with $q_n<h$ and paths $we\alpha,wf\beta$ such that
\[
 E=J_nK_{we\alpha},\qquad F=J_nK_{wf\beta},\qquad e\ne f .
\]
For $H=J_nK_w=g_HK_t$, we have
$z=g_H^{-1}x\in K_e\cap K_f$. If $e\in E_{ti}$, then
$\phi_e^{-1}z\in F_i^{(0)}$ and $\alpha$ gives a path from
$(i,\phi_e^{-1}z)$ in \eqref{ass:cells}.
Since this graph has $b_0$ vertices, by \eqref{ass:cells} either
$|\alpha|\le b_0$ or
\[
 e\alpha=\nu\sigma^r\tau,\qquad
 |\nu|\le b_0+1,\qquad |\tau|<|\sigma|,
\]
where $\sigma$ is a shortest period of the edge labels
obtained by continuing the path along the cycle and $\tau$
consists of the first $|\tau|$ labels of $\sigma$.
Taking integers $m,d\ge0$ such that $r=mk_{z,\sigma}+d$ and
$d<k_{z,\sigma}$, by \eqref{ass:periods} we obtain
\[
 \frac{q_E}{q_H}=\rho_\nu \rho_\sigma^r\rho_\tau
 =\rho_\nu \rho_\sigma^d\rho_\tau L_z^m .
\]
Since $G$ is finite and $|\sigma|\le b_0$, the products $\rho_\nu \rho_\sigma^d\rho_\tau$
and the products $\rho_{e\alpha}$ for $|\alpha|\le b_0$ form a
finite set $I_z\subset(0,\infty)$. Applying this argument to both paths gives
\[
 q_E/q_H,\ q_F/q_H\in \{a'L_z^m:a'\in I_z,\ m=0,1,\ldots\},\qquad
 q_E/q_F\in[\rho_+^{-1},\rho_+]\cap
 \bigcup_{a',b'\in I_z}(a'/b')L_z^{\mathbb Z}.
\]
For $a',b'\in I_z$ and $m\in\mathbb Z$, it follows from $L_z>1$ that
\[
 \frac{a'}{b'}L_z^m\in[\rho_+^{-1},\rho_+]\quad\Longrightarrow\quad
 \frac{\log(b'/(\rho_+a'))}{\log L_z}\le m\le
 \frac{\log(\rho_+b'/a')}{\log L_z}.
\]
There are finitely many choices of $t$, $z\in F_t^{(1)}$ and $a',b'\in I_z$,
so the ratios $q_E/q_F$ for intersecting cells form a finite set.
By the connectedness of $P_j$, any two distinct cells of $\mathcal Q_{h_j}$
in $P_j$ can be joined by distinct cells $E_0,\ldots,E_r$ in $P_j$ such that
\[
 1\le r\le N_0-1,\qquad E_{\ell-1}\cap E_\ell\ne\varnothing
 \quad\forall\,1\le\ell\le r,\qquad
 \frac{q_{E_0}}{q_{E_r}}=\prod_{\ell=1}^r\frac{q_{E_{\ell-1}}}{q_{E_\ell}} .
\]
Thus $q_E/q_F$ takes only finitely many values for $E,F\in\mathcal Q_{h_j}$
contained in $P_j$, independently of $j$.

Since $P_j$ consists of at most $N_0$ cells and $\mathcal S$ is finite,
we may pass to a subsequence and label the cells so that their number
and types are independent of $j$. Each $F_t^{(0)}$ is finite, so we may
pass to a further subsequence and fix $j_0$ in it such that, for any two
labelled cells $E_j=g_{E_j}K_t$, $F_j=g_{F_j}K_s$ and every
$p\in F_t^{(0)}$, $q\in F_s^{(0)}$, we have
\begin{equation}\label{eq:matched-cells}
 \begin{aligned}
 \frac{q_{E_j}}{q_{F_j}}&=\frac{q_{E_{j_0}}}{q_{F_{j_0}}},\\
  g_{E_j}(p)=g_{F_j}(q)&\iff g_{E_{j_0}}(p)=g_{F_{j_0}}(q),\\
 g_{E_j}(p)\in Z_{P_j}&\iff g_{E_{j_0}}(p)\in Z_{P_{j_0}} .
 \end{aligned}
\end{equation}
Let $P=P_{j_0}$ and, for each $E=E_{j_0}$, define $\Phi_j|_E=g_{E_j}\circ g_E^{-1}$.
For distinct $E=E_{j_0}$ and $F=F_{j_0}$, if $x=g_E(p)=g_F(q)\in E\cap F$,
then Lemma~\ref{lem:stop-cells} gives $p\in F_t^{(0)}$ and $q\in F_s^{(0)}$.
Hence, by \eqref{eq:matched-cells},
\[
 (\Phi_j|_E)(x)=g_{E_j}(p)=g_{F_j}(q)=(\Phi_j|_F)(x).
\]
Conversely, for $x\in E_j\cap F_j$, by \eqref{eq:matched-cells} we have
$g_E(g_{E_j}^{-1}x)=g_F(g_{F_j}^{-1}x)$.
Since $\Phi_j|_E=g_{E_j}\circ g_E^{-1}$ and
$\Phi_j^{-1}|_{E_j}=g_E\circ g_{E_j}^{-1}$ are continuous on each
of the finitely many closed cells $E$ and $E_j$, respectively,
$\Phi_j:P\to P_j$ is a homeomorphism. Moreover, by \eqref{eq:matched-cells},
$\Phi_j(Z_P)=Z_{P_j}$ and, in view of \eqref{eq:stop-scale},
\[
 \lambda_j:=\frac{q_{E_j}}{q_E}=\frac{q_{F_j}}{q_F}
 \ge\frac{h_j}{\rho_+h_{j_0}} .
\]
Set
\[
 w_j(x)=\begin{cases}
 \lambda_j^{-S}r_j(\Phi_j(x)),&\text{if }x\in P,\\
 0,&\text{if }x\notin P .
 \end{cases}
\]
By Lemma~\ref{lem:patch-zero}, $r_j|_{Z_{P_j}}=0$, so $w_j|_{Z_P}=0$. Applying \eqref{eq:cell-form} and \eqref{eq:cell-mass} on each $E$, we obtain
\[
 A_E(w_j)=A_{E_j}(r_j),\quad B_E(w_j)=\lambda_j^{-S}B_{E_j}(r_j),\quad
 D_E(w_j)=\lambda_j^{-1-2S}D_{E_j}(r_j).
\]
Hence $w_j\in\FF$ by Lemma~\ref{lem:patch-zero}. Summing and using $S(1+a)=1+2S$ gives
\begin{equation}\label{eq:att-fixed}
 A(w_j)=1,\qquad B(w_j)=\lambda_j^{-S}B(r_j),\qquad
 D(w_j)=\lambda_j^{-1-2S}D(r_j),\qquad Q(w_j)=Q(r_j).
\end{equation}

By \eqref{eq:nash-q}, \eqref{eq:ex-R} and $A(\rho_j)=1$, we have
\[
 B(\rho_j)^a=\frac{Q(\rho_j)D(\rho_j)}{B(\rho_j)}
 =\frac{Q(\rho_j)h_j^{1+S}}{1+a}\le\frac{C^*(Y)h_j^{1+S}}{1+a}.
\]
Moreover, \eqref{eq:ex-cut} gives $r_j\le2\rho_j$ and
$C^*(Y)(1-4\varepsilon_j/b)\le Q(r_j)\le C^*(Y)$, so that $Q(r_j)\to C^*(Y)$ as $j\to\infty$.
In particular, $Q(r_j)\ge C^*(Y)/2$ for $\varepsilon_j\le b/8$, and hence
\[
 \begin{aligned}
 B(r_j)&\le4B(\rho_j)\le4\left(\frac{C^*(Y)}{1+a}\right)^b h_j^S,\\
 D(r_j)&=\frac{B(r_j)^{1+a}}{Q(r_j)}
 \le\frac{2}{C^*(Y)} B(r_j)^{1+a}.
 \end{aligned}
\]
For this fixed $j_0$, by \eqref{eq:att-fixed}, $b(1+a)=1+b$,
$S(1+a)=1+2S$ and $h_j/\lambda_j\le\rho_+h_{j_0}$, we obtain,
after discarding finitely many terms,
\[
 \begin{aligned}
 A_P(w_j)&=1,\\
 D_P(w_j)&=\lambda_j^{-1-2S}D(r_j)\\
 &\le\frac{2\cdot4^{1+a}}{1+a}\left(\frac{C^*(Y)}{1+a}\right)^b
 \left(\frac{h_j}{\lambda_j}\right)^{1+2S}\\
 &\le\frac{2\cdot4^{1+a}}{1+a}\left(\frac{C^*(Y)}{1+a}\right)^b
 (\rho_+h_{j_0})^{1+2S}<\infty .
 \end{aligned}
\]

Applying Lemma~\ref{lem:patch-compact} and passing to a further subsequence, we obtain
\[
 \|w_j-w\|_{C(P)}\to0\quad\text{as }j\to\infty,\qquad
 D_P(w)\le\liminf_{j\to\infty}D_P(w_j).
\]
Since $w_j\ge0$ and $w_j|_{Z_P}=0$, we have $w\ge0$ and $w|_{Z_P}=0$.
By Lemma~\ref{lem:patch-zero}, the zero extension of $w$ belongs to $\FF$,
and, since $\mu(P)<\infty$, we obtain
\[
 A(w)=\lim_{j\rightarrow\infty}A(w_j)=1,\qquad
 B(w_j)\rightarrow B(w)\quad\text{as }j\rightarrow\infty .
\]
Combining \eqref{eq:nash} for $w$ with \eqref{eq:att-fixed}, we obtain
\[
 \frac{B(w)^{1+a}}{C^*(Y)}\le D(w)\le\liminf_{j\rightarrow\infty}D(w_j)
 =\lim_{j\rightarrow\infty}\frac{B(w_j)^{1+a}}{Q(r_j)}
 =\frac{B(w)^{1+a}}{C^*(Y)} .
\]
Thus $Q(w)=C^*(Y)$ and $D(w_j)\rightarrow D(w)$ as $j\rightarrow\infty$.
Since $(w_j+w)/2\rightarrow w$ pointwise on $Y$ as $j\rightarrow\infty$,
by \eqref{eq:pointwise-lsc} we have
$D(w)\le\liminf_{j\rightarrow\infty}D((w_j+w)/2)$.
By the parallelogram identity for $D$,
\[
 0\le\limsup_{j\rightarrow\infty}D(w_j-w)
 =4D(w)-4\liminf_{j\rightarrow\infty}D((w_j+w)/2)\le0 .
\]
Since $\delta_Y(w_j)=\delta_Y(r_j)\le 4\varepsilon_j/b$ by \eqref{eq:att-fixed} and \eqref{eq:ex-cut}, we obtain \eqref{eq:ex-strong}.

On $P_j$, set $v_j=\lambda_j^S w\circ\Phi_j^{-1}$.
Since $\Phi_j(Z_P)=Z_{P_j}$ and $w|_{Z_P}=0$, we have $v_j|_{Z_{P_j}}=0$.
Applying \eqref{eq:cell-form} and \eqref{eq:cell-mass} on each $E_j$
with $\Phi_j^{-1}|_{E_j}=g_E\circ g_{E_j}^{-1}$ gives
\[
 A_{P_j}(v_j)=1,\qquad B_{P_j}(v_j)=\lambda_j^S B_P(w),\qquad
 D_{P_j}(v_j)=\lambda_j^{1+2S}D_P(w)<\infty .
\]
By Lemma~\ref{lem:patch-zero}, the extension by zero, still denoted by
$v_j$, belongs to $\FF$. Since $S(1+a)=1+2S$, we have
\[
 Q(v_j)=\frac{\lambda_j^{S(1+a)}B(w)^{1+a}}{\lambda_j^{1+2S}D(w)}
 =Q(w)=C^*(Y) .
\]
Changing variables on each cell, we obtain
\[
 \|r_j-v_j\|_1=\int_P|w_j-w|\,d\mu
 \le\mu(P)\|w_j-w\|_{C(P)}\rightarrow0\quad\text{as }j\rightarrow\infty .
\]
Thus \eqref{eq:ex-cut} gives
\[
 \|\rho_j-v_j\|_1\le\|\rho_j-r_j\|_1+\|r_j-v_j\|_1
 \le 4\varepsilon_j+\|w_j-w\|_{L^1(P,\mu)}\rightarrow0
 \quad\text{as }j\rightarrow\infty .
\]
This completes the proof.
\end{proof}

\subsection{The best constant and its attainment on joined spaces}
In this subsection, we prove \eqref{eq:joined-best} and the attainment
of $C^*(X)$ for $X$ as in \eqref{ass:joining}. In view of
\eqref{eq:joined-upper}, it suffices to find, for each $1\le i\le m$,
a nonnegative compactly supported function $v$ on $X$ with
$A(v)=1$ and $Q_X(v)=c_i^{1-a}C^*(Y_i)/k_i$. To extend an extremal
function on $Y_i$ by zero to $X$, we first move its support away from $Z_i$.

On a single blow-up $Y$ with its original measure and form, let $F,H$ be cells of the same
type. For $v=u\circ g_F\circ g_H^{-1}$ on $H$, we have
\begin{equation}\label{eq:transfer}
 A_H(v)=\lambda^{-S}A_F(u),\qquad B_H(v)=\lambda^{-S}B_F(u),
 \qquad D_H(v)=\lambda D_F(u),\qquad\lambda=q_H/q_F,
\end{equation}
by \eqref{eq:cell-form} and \eqref{eq:cell-mass}. Suppose $0\ne u\in C(F)$ and $D_F(u)<\infty$. If $u|_{\partial_Y F}=0$ and $v|_{\partial_Y H}=0$, the zero extensions $\widetilde u,\widetilde v$ belong to $\FF$ by Lemma~\ref{lem:patch-zero}. Since $S(a-1)=1$, \eqref{eq:transfer} gives
\[
 Q(\widetilde v)
 =\frac{\lambda^{-S(1+a)}}{\lambda\,\lambda^{-2aS}}Q(\widetilde u)
 =\lambda^{S(a-1)-1}Q(\widetilde u)=Q(\widetilde u).
\]

\begin{lemma}\label{lem:att-marks}
Let $Y$ be a copy in \eqref{ass:joining} with set of marked vertices $Z$. For every nonzero $u\in\FF$ of compact support there exists a nonzero $v\in\FF$ of compact support such that
\[
 Q(v)=Q(u),\qquad \operatorname{supp}v\cap Z=\varnothing .
\]
If $u\ge0$, then $v$ can be chosen nonnegative.
\end{lemma}

\begin{proof}
Since we may take $v=u$ when $Z=\varnothing$, assume that $Z\ne\varnothing$
and choose $n_0,n_1\ge1$ by \eqref{ass:joining} and
Lemma~\ref{lem:stop-cells} so that
\[
 Z\cap V_{T_{n_0}}=\varnothing,\qquad \operatorname{supp}u\subset T_{n_1}.
\]
Since $Z\subset T_0$, \eqref{ass:cells} gives $Z\cap V_{T_{n+1}}\subseteq Z\cap V_{T_n}$ for $n\ge0$. Hence for $m=\max\{n_0,n_1\}$,
\[
 Z\cap V_{T_m}=\varnothing,\qquad\operatorname{supp}u\subset T_m .
\]
Applying \eqref{ass:cells} to the vertices of $T_{n+1}$ in $T_m$, we obtain
\[
 V_{T_{n+1}}\cap T_m\subseteq V_{T_n}\cap T_m\subseteq V_{T_m}\qquad\forall\,n\ge m.
\]

Suppose first that $p\in\bigcap_{n\ge m}(V_{T_n}\cap T_m)$, so that
$p\notin Z$. For $n\ge m$, set $s_n=(t_n,J_n^{-1}p)$. Since
$J_{n+1}\phi_{e_{n+1}}=J_n$, the path
\[
 s_{n+b_0}\xrightarrow{e_{n+b_0}}\cdots\xrightarrow{e_{n+1}}s_n
\]
in \eqref{ass:cells} satisfies $s_{n+a}=s_{n+b}$ for some $0\le a<b\le b_0$. By \eqref{ass:cells},
$s_{\ell-1}$ is uniquely determined by $s_\ell$ whenever $s_\ell$ lies on a cycle. Hence $s_n$ lies
on a cycle for every $n\ge m$, and the edge from $s_{n+1}$ to $s_n$
belongs to the same cycle. Denoting its period by $k$, we obtain
\[
 s_{n+k}=s_n,\qquad e_{n+k+1}=e_{n+1}\qquad\forall\,n\ge m.
\]

Define $\Phi$ on $Y$ by
\[
 \Phi(J_{n+k}x)=J_n x\qquad\forall\,n\ge m,\ \forall x\in K_{t_n}.
\]
For $n\ge m$ and $x\in K_{t_n}$, we have
\[
 J_{n+k}x=J_{n+k+1}\phi_{e_{n+k+1}}x,\qquad
 J_{n+1}\phi_{e_{n+k+1}}x=J_{n+1}\phi_{e_{n+1}}x=J_n x .
\]
Thus $\Phi\circ J_{n+k}=J_n$ and $\Phi^{-1}\circ J_n=J_{n+k}$ for every $n\ge m$. Since the sets $T_n$, $n\ge m$, cover $Y$, the definition of its
topology gives continuity of $\Phi$ and $\Phi^{-1}$. Set $\lambda=q_m/q_{m+k}$. It follows from $e_{n+k+1}=e_{n+1}$ that
\[
 \frac{q_n}{q_{n+k}}=\prod_{i=1}^k\rho_{e_{n+i}}=\lambda>1\qquad\forall\,n\ge m.
\]
For an integer $\ell\ge1$, set $v=u\circ\Phi^{-\ell}$. Since $\Phi^\ell J_{n+\ell k}=J_n$ and $q_n/q_{n+\ell k}=\lambda^\ell$, we apply \eqref{eq:transfer} with $F=T_{n+\ell k}$ and $H=T_n$. Letting $n\rightarrow\infty$ gives
\[
 A(v)=\lambda^{-\ell S}A(u),\quad B(v)=\lambda^{-\ell S}B(u),\quad
 D(v)=\lambda^\ell D(u).
\]
Thus $v\in\FF$ and $Q(v)=Q(u)$ since $S(a-1)=1$. The equality $s_{m+k}=s_m$ gives $\Phi(p)=p$. Hence
\[
 \operatorname{supp}v=\Phi^\ell(\operatorname{supp}u)\subset\Phi^\ell T_m
 =J_m K_{e_{m+\ell k}\cdots e_{m+1}},\qquad p\in\Phi^\ell T_m .
\]
By \eqref{ass:cells}, $\diam(J_m^{-1}\Phi^\ell T_m)\rightarrow0$ as $\ell\rightarrow\infty$. Since $p\notin Z$ and $\varnothing\ne Z\subset T_m$ is finite,
\[
\operatorname{diam}(J_m^{-1}\Phi^\ell T_m)<\min_{z\in Z}\operatorname{dist}_{K_{t_m}}(J_m^{-1}p,J_m^{-1}z)
\]
for all large $\ell$. As $p\in\Phi^\ell T_m$, we have $\Phi^\ell T_m\cap Z=\varnothing$.

Suppose now that $\bigcap_{n\ge m}(V_{T_n}\cap T_m)=\varnothing$.
Since the sets $V_{T_n}\cap T_m$ decrease in the finite set $V_{T_m}$,
we may choose $n>m$ such that
\[
 V_{T_n}\cap\operatorname{supp}u\subseteq V_{T_n}\cap T_m=\varnothing .
\]
Hence $u|_{V_{T_n}}=0$.

As every type is reachable from $0$, choose paths $\alpha:0\to t_m$
and $\omega:0\to t_n$. Set $\beta=e_m\cdots e_1:t_m\to0$ and
${\Psi}=\phi_\alpha\circ\phi_\beta$. Then $J_m\phi_\beta=J_0$ and ${\Psi}:K_0\to K_0$.
Since $|\alpha\beta|\ge m\ge1$, \eqref{ass:cells} gives
\[
 {\Psi^{\ell+1}}K_0\subseteq {\Psi^\ell} K_0,\qquad
 \diam {\Psi^\ell} K_0\rightarrow0\quad\text{as }\ell\rightarrow\infty .
\]
By compactness, there exists $o\in K_0$ such that
\[
 \bigcap_{\ell\ge1}{\Psi^\ell} K_0=\{o\},\qquad
 {\Psi o}\in\bigcap_{\ell\ge1}{\Psi^{\ell+1}}K_0=\{o\}.
\]
If $J_0o\in Z$, then $o\in V_{K_w}$ for some path $w$ starting at $0$
by \eqref{ass:joining}. Taking $\nu=(\alpha\beta)^\ell$ with
$\ell|\alpha\beta|\ge |w|$ in \eqref{eq:vertex-later} gives
\[
 o={\Psi^\ell} o\in {\Psi^\ell} F_0^{(0)}\quad\Longrightarrow\quad o\in F_0^{(0)},
\]
since ${\Psi^\ell}$ is injective. Applying \eqref{ass:cells} along $\alpha$
and using $o=\phi_\alpha\phi_\beta o$, we obtain
\[
 \phi_\beta o\in F_{t_m}^{(0)},\qquad
 J_0o=J_m\phi_\beta o\in Z\cap V_{T_m}=\varnothing ,
\]
a contradiction. Since $Z$ is finite and
$\bigcap_{\ell\ge1}J_0 {\Psi^\ell} K_0=\{J_0o\}$, we may choose $\ell$ with
$J_0 {\Psi^\ell} K_0\cap Z=\varnothing$. Let $H=J_0 {\Psi^\ell}\phi_\omega K_{t_n}$ and set
\[
 v(x)=\begin{cases}
 u(J_n g_H^{-1}x),&\text{if }x\in H,\\
 0,&\text{if }x\in Y\setminus H .
 \end{cases}
\]
Since $u|_{V_{T_n}}=0$, we have $v|_{V_H}=0$ by construction.
By Lemma~\ref{lem:patch-zero},
\[
 \partial_Y T_n\subseteq V_{T_n},\qquad \partial_Y H\subseteq V_H,\qquad
 u|_{\partial_Y T_n}=0,\qquad v|_{\partial_Y H}=0 .
\]
Since $\operatorname{supp}u\subseteq T_m\subseteq T_n$, applying
Lemma~\ref{lem:patch-zero} on $H\in\mathcal Q_{q_H}$ and
\eqref{eq:transfer} with $F=T_n$, we obtain
\[
 v\in\FF,\qquad Q(v)=Q(u),\qquad
 \operatorname{supp}v\subseteq H\subseteq Y\setminus Z .
\]
In both cases $u\ge0$ implies $v\ge0$.
This completes the proof.
\end{proof}

We are now in a position to prove Theorem~\ref{thm:attain}.\par\nopagebreak
\begin{proof}[Proof of Theorem~\ref{thm:attain}]
For a maximizing sequence $(u_j)$ on a single blow-up $Y$, set
$\rho_j=|u_j|/A(u_j)$. Since $D(|u_j|)\le D(u_j)$, we have
\[
 A(\rho_j)=1,\qquad
 0\le\delta_Y(\rho_j)\le\delta_Y(u_j)\to0\qquad\text{as }j\to\infty .
\]
Thus, by Lemma~\ref{lem:att-single}, there exists a compactly supported
extremal density on $Y$.

Now let $X$ be as in \eqref{ass:joining}. For each $1\le i\le m$,
by Lemmas~\ref{lem:att-single} and~\ref{lem:att-marks}, there exists a
nonnegative compactly supported $v_i\in\mathcal M_{Y_i}$ such that
$\operatorname{supp}v_i\cap Z_i=\varnothing$. Multiplying $v_i$ by
a positive constant, we may assume that $c_i\int_{Y_i}v_i\,d\mu^{(i)}=1$.
Since $v_i|_{Z_i}=0$, its extension $\widetilde v_i$ by zero to $X$
belongs to $\FF$ and satisfies
\[
 A(\widetilde v_i)=1,\qquad
 B(\widetilde v_i)=c_i\int_{Y_i}v_i^2\,d\mu^{(i)},\qquad
 D(\widetilde v_i)=k_iD^{(i)}(v_i).
\]
Hence, by \eqref{eq:nash-q},
\[
 C^*(X)\ge Q_X(\widetilde v_i)
 =\frac{c_i^{1-a}}{k_i}Q_{Y_i}(v_i)
 =\frac{c_i^{1-a}}{k_i}C^*(Y_i)
 \qquad\forall\,1\le i\le m .
\]
Taking the maximum over $i$ and using \eqref{eq:joined-upper}, we obtain
\eqref{eq:joined-best}. Hence $\widetilde v_i$ is a compactly supported
extremal density on $X$ whenever $c_i^{1-a}C^*(Y_i)/k_i=C^*(X)$.

To determine the values of an extremal function at the marked vertices,
let $u\in\mathcal M_X$ and set $A_i=c_i\int_{Y_i}|u_i|\,d\mu^{(i)}$.
By \eqref{eq:joined-best} and \eqref{eq:joined-upper}, we have
\[
 A(u)^{2a}=\frac{B(u)^{1+a}}{C^*(X)D(u)}
 \le\left(\sum_{i=1}^m A_i^2\right)^a\le A(u)^{2a}.
\]
Since $A(u)>0$ and
\[
 2\sum_{1\le i<\ell\le m}A_iA_\ell=A(u)^2-\sum_{i=1}^m A_i^2=0,
\]
there is exactly one $j$ with $A_j>0$. By the continuity of $u_i$ on $Y_i$,
$\operatorname{supp}\mu^{(i)}=Y_i$ and \eqref{ass:joining}, we have
\[
 \begin{aligned}
 i\ne j&\quad\Longrightarrow\quad
  c_i\int_{Y_i}|u_i|\,d\mu^{(i)}=0\quad\Longrightarrow\quad u_i\equiv0,\\
 x\in Z_j&\quad\Longrightarrow\quad
  u_j(x)=u_i(y)=0\quad\text{if }x\text{ is identified with }y\in Z_i .
 \end{aligned}
\]
Moreover, by \eqref{eq:nash-q} and \eqref{eq:joined-best},
\[
 C^*(X)=Q_X(u)=\frac{c_j^{1-a}}{k_j}Q_{Y_j}(u_j)
 \le\frac{c_j^{1-a}}{k_j}C^*(Y_j)\le C^*(X).
\]
Thus there exists $1\le j\le m$ such that
\begin{equation}\label{eq:one-copy}
 u_i\equiv0\quad\forall\,i\ne j,\qquad
 u_j|_{Z_j}=0,\qquad u_j\in\mathcal M_{Y_j}.
\end{equation}
The equalities above also show that $j$ attains the maximum in
\eqref{eq:joined-best}. Conversely, let $j$ attain this maximum and
let $v\in\mathcal M_{Y_j}$ vanish on $Z_j$. Its extension $u$ by zero
to $X$ belongs to $\FF\cap L^1(X,\mu)$ and satisfies
\[
 Q_X(u)=\frac{c_j^{1-a}}{k_j}Q_{Y_j}(v)
       =\frac{c_j^{1-a}}{k_j}C^*(Y_j)=C^*(X).
\]
Hence $u\in\mathcal M_X$.

Finally, to prove that every real extremal function has constant sign,
let $X\in\WW$ and $u\in\mathcal U_X$. By the proof of Lemma~\ref{lem:closed},
$u_\pm=\max\{\pm u,0\}\in\FF\cap L^1(X,\mu)$ and $D(|u|)\le D(u)$.
Since $u=u_+-u_-$ and $|u|=u_++u_-$,
\[
 D(u_+)+D(u_-)=\tfrac12\big(D(u)+D(|u|)\big)\le D(u).
\]
Applying \eqref{eq:sum} with $K=C^*(X)$ to $u_+,u_-$ and using $B(u)=B(u_+)+B(u_-)$, we obtain
\begin{equation}\label{eq:sign}
 1-\delta_X(u)\le
 \left(\frac{A(u_+)^2+A(u_-)^2}{A(u)^2}\right)^a .
\end{equation}
If $u$ is extremal, then $\delta_X(u)=0$ and \eqref{eq:sign} gives
\[
 1\le\left(1-\frac{2A(u_+)A(u_-)}{A(u)^2}\right)^a\le1 .
\]
Hence $A(u_+)A(u_-)=0$, which, together with $u_\pm\in C(X)$ and
$\operatorname{supp}\mu=X$, implies that either $u_+\equiv0$ or $u_-\equiv0$
on $X$.
If $X$ is a single blow-up, Lemma~\ref{lem:ex-cut} applied to
$|u|/A(u)$ with $\varepsilon=0$ shows that $u$ has compact support.
If $X$ is obtained by joining finitely many blow-ups, the same conclusion
follows by applying this argument to $u_j$ in \eqref{eq:one-copy}. This completes the proof.
\end{proof}

\subsection{Qualitative stability on a single blow-up}

We are now in a position to prove Theorem~\ref{thm:stability}.\par\nopagebreak
\begin{proof}[Proof of Theorem~\ref{thm:stability}]
Let $(f_j)$ be a maximizing sequence in $\mathcal U_X$. For each $j\ge1$,
choose $c_j\in\{\pm A(f_j)\}$ so that $u_j=f_j/c_j$ satisfies
$\int_X u_j\,d\mu\ge0$. Then
\[
 A(u_j)=1,\qquad
 A((u_j)_-)=\tfrac12\left(1-\int_X u_j\,d\mu\right)\le\tfrac12,\qquad
 \delta_X(u_j)=\delta_X(f_j)\to0
\]
as $j\to\infty$. By Theorem~\ref{thm:attain}, for each $j\ge1$ we may choose
$v_j\in\mathcal M_X$ with $A(v_j)=1$ such that
\begin{equation}\label{eq:choice-l1}
 A(u_j-v_j)\le
 \inf_{\substack{v\in\mathcal M_X\\ A(v)=1}}A(u_j-v)+\frac1j .
\end{equation}

We claim that $A(u_j-v_j)\to0$ as $j\to\infty$. Otherwise, passing
to a subsequence, we may assume that $A(u_j-v_j)\ge\eta$ for some
$\eta>0$ and every $j\ge1$. By \eqref{eq:sign} and $a>1$,
\[
 1-\delta_X(u_j)
 \le\big[1-2A((u_j)_-)(1-A((u_j)_-))\big]^a
 \le1-A((u_j)_-).
\]
Taking $\eta(t)=|t|$ in the proof of Lemma~\ref{lem:closed}, we have
$D(|u_j|)\le D(u_j)$ and hence $0\le\delta_X(|u_j|)\le\delta_X(u_j)$.
Applying
Lemma~\ref{lem:att-single} to $\rho_j=|u_j|$ with
$\varepsilon_j=\delta_X(u_j)$, we obtain, after passage to a further
subsequence, extremal densities $z_j$ such that, by \eqref{eq:choice-l1}
and \eqref{eq:ex-tv},
\[
 \begin{aligned}
 0<\eta\le A(u_j-v_j)
 &\le A(u_j-z_j)+1/j\\
 &\le 2A((u_j)_-)+A(|u_j|-z_j)+1/j\\
 &\le 2\delta_X(u_j)+A(|u_j|-z_j)+1/j
 \longrightarrow0\qquad\text{as }j\to\infty ,
 \end{aligned}
\]
a contradiction. Hence $A(u_j-v_j)\to0$ for the whole sequence.

Set $J_j=\max\{\|u_j\|_2,\|v_j\|_2\}$. Since $A(u_j)=A(v_j)=1$ and
$Q(v_j)=C^*(X)$, by \eqref{eq:nash} and \eqref{eq:nash-q} we have
\[
 \begin{aligned}
 \left(\frac{\|u_j-v_j\|_2}{J_j}\right)^{2+2a}
 &\le\frac{C^*(X)D(u_j-v_j)}{J_j^{2+2a}}A(u_j-v_j)^{2a}\\
 &\le\frac{2C^*(X)(D(u_j)+D(v_j))}{J_j^{2+2a}}A(u_j-v_j)^{2a}\\
 &\le2\left(\frac1{1-\delta_X(u_j)}+1\right)A(u_j-v_j)^{2a}
 \rightarrow0\qquad\text{as }j\rightarrow\infty .
 \end{aligned}
\]
Hence, by the triangle inequality,
\[
 \frac{\|u_j\|_2}{J_j}\rightarrow1,\qquad
 \frac{\|v_j\|_2}{J_j}\rightarrow1,\qquad
 \frac{\|u_j+v_j\|_2}{2J_j}\rightarrow1
 \qquad\text{as }j\rightarrow\infty .
\]
Applying \eqref{eq:nash} to $(u_j+v_j)/2$ and using $A((u_j+v_j)/2)\le1$
and the parallelogram identity for $D$, we obtain
\[
 \begin{aligned}
 0\le\frac{C^*(X)D(u_j-v_j)}{J_j^{2+2a}}
 &=\frac{C^*(X)}{J_j^{2+2a}}
 \left(2D(u_j)+2D(v_j)-4D\left(\frac{u_j+v_j}2\right)\right)\\
 &\le2\left(\frac1{1-\delta_X(u_j)}+1\right)
 -4\left(\frac{\|u_j+v_j\|_2}{2J_j}\right)^{2+2a}
 \rightarrow0
 \end{aligned}
\]
as $j\rightarrow\infty$. Moreover, by \eqref{eq:nash-q},
\[
 \frac{C^*(X)D(u_j)}{J_j^{2+2a}}
 =\frac1{1-\delta_X(u_j)}\left(\frac{\|u_j\|_2}{J_j}\right)^{2+2a}
 \rightarrow1\qquad\text{as }j\rightarrow\infty .
\]

For $g_j=c_jv_j\in\mathcal M_X$, we have
$\|g_j\|_1=|c_j|\,\|v_j\|_1=\|f_j\|_1$. By $A(u_j-v_j)\to0$ and
$\|u_j\|_2/J_j\to1$, we obtain
\[
 \begin{aligned}
 \frac{\|f_j-g_j\|_p}{\|f_j\|_p}
 &=\frac{\|u_j-v_j\|_p}{\|u_j\|_p}\to0 &&(p=1,2),\\
 \frac{D(f_j-g_j)}{D(f_j)}
 &=\frac{D(u_j-v_j)}{D(u_j)}\to0
 \end{aligned}
\]
as $j\to\infty$, which proves \eqref{eq:simultaneous}.
\end{proof}

\section{Proof of Theorem~\ref{thm:instability}}\label{sec:instability}

In this section, we prove Theorem~\ref{thm:instability} by joining two copies
of a weighted metric tree $Y$ at a vertex $d$ with $c_1=c_2=k_1=k_2=1$.
For the resulting space $X$, \eqref{eq:joined-best} gives
$C^*(X)=C^*(Y)$. Moreover, by \eqref{eq:one-copy}, every
$v\in\mathcal M_X$ is of the form $(f,0)$ or $(0,f)$ with
$f\in\mathcal M_Y$ and $f(d)=0$.

We choose $Y$ and $d$ so that, for a subtree $I$ of $Y$ containing $d$,
\[
 f\in\mathcal M_Y,\quad f(d)=0\quad\Longrightarrow\quad\operatorname{supp}f\subset I .
\]
To construct a maximizing sequence, we seek nonnegative $f_n\in\mathcal M_Y$ with
\[
 0<f_n(d)\rightarrow0\quad\text{as }n\rightarrow\infty,\qquad
 f_n(x)\le f_n(d)\quad\forall\,x\in I.
\]
For $u_n=((f_n-f_n(d))_+,0)$, we shall prove that $D_X(u_n,v)=0$ for every $v\in\mathcal M_X$ and that $Q_X(u_n)\rightarrow C^*(X)$ as $n\rightarrow\infty$.

\subsection{A family of weighted metric trees}

In this subsection, we construct a weighted metric tree $Y=Y_{s,c}$ satisfying \eqref{ass:cells}--\eqref{ass:periods} and verify \eqref{ass:joining} for two copies of $Y$ joined at $d$. Let
\[
 0<s<\frac1{10},\qquad \frac1{20}\le c\le\frac15,\qquad
 r=s^4,\qquad d=cs,\qquad b=\frac12 .
\]
For each $j\in\mathbb Z$, attach a segment $P_j$ of length $r^j$
to the half-line $[0,\infty)$ at $dr^j$. We call the half-line
the spine and equip $Y$ with the path metric. We identify each point of the
spine with its distance from the origin. In particular, $P_0\cap[0,\infty)=\{d\}$.
On $P_j$ we use the coordinate $t$ measured from its free endpoint towards the spine.
Let $p_0$ denote the free endpoint of $P_0$.
We denote by $R$ the similarity of ratio $r$ which fixes the origin
and maps $P_j$ onto $P_{j+1}$. Let $\mathrm dl$ denote length on $Y$ and set
\begin{equation}\label{eq:tree-weight}
w(x)=\begin{cases}
 4&\text{if }x\in[0,\infty),\\
 1+s^2&\text{if }x\in P_j,\ 0\le t<br^j,\\
 1&\text{if }x\in P_j,\ br^j\le t<r^j,
 \end{cases}
 \qquad L=1+\frac1{1-r}.
\end{equation}
The length of $[0,1]\cup\bigcup_{j\ge0}P_j$ is $L=1+\sum_{j\ge0}r^j$.
For small $s>0$, the choice $w=4$ on the spine will exclude a maximum of a nonnegative extremal function there. If the maximum is attained on $P_j$, we shall use the change of $w$ at $t=br^j$ to prove that the value at $dr^j$ is positive.

\begin{lemma}\label{lem:tree-space}
The tree $Y$ is a single blow-up satisfying
\eqref{ass:cells}--\eqref{ass:periods} with $d_s=1$ and
\begin{equation}\label{eq:tree-form}
 d\mu=L^{-1}\mathrm dl,\qquad D(f)=\int_Y w|f'|^2\,\mathrm dl .
\end{equation}
The domain $\FF$ consists of all $f\in C(Y)\cap L^2(Y,\mu)$ satisfying
$\int_Y w|f'|^2\,\mathrm dl<\infty$ and
\begin{equation}\label{eq:tree-domain}
 \begin{aligned}
 f|_{[0,x_0]}&\in H^1(0,x_0)&&\forall\,x_0>0,\\
 f|_{P_j}&\in H^1(0,r^j)&&\forall\,j\in\mathbb Z .
 \end{aligned}
\end{equation}
Two copies of $Y$ joined at $d$ with $c_1=c_2=k_1=k_2=1$ satisfy \eqref{ass:joining}.
\end{lemma}

\begin{proof}
Let $K_0=[0,1]\cup\bigcup_{j\ge0}P_j$ and $F_0^{(0)}=\{1,p_0\}$. Since
\[
 \sup_{j\ge n}\ \sup_{x\in P_j}\operatorname{dist}(0,x)
 =(1+d)r^n\rightarrow0\qquad\text{as }n\rightarrow\infty ,
\]
$K_0$ is compact. For each of the three values of $w$ in
\eqref{eq:tree-weight}, take a unit interval with coefficient $w$ and its two endpoints
as boundary vertices. Since $r<d<1$, the $1$-cells of $K_0$ are
\[
 RK_0,\qquad [r,d],\qquad [d,1],\qquad
 P_0|_{[0,b]},\qquad P_0|_{[b,1]},
\]
where $P_0|_J$ denotes the part of $P_0$ with coordinate in $J$.
In the coordinates of the spine and $P_0$, the embeddings $\phi_e$
of the unit intervals and the corresponding coefficients $w$ are given by
\[
 \begin{array}{c|c|c}
 K_e & \phi_e(x),\quad 0\le x\le1 & w\\ \hline
 {}[r,d] & r+(d-r)x & 4\\
 {}[d,1] & d+(1-d)x & 4\\
 P_0|_{[0,b]} & bx & 1+s^2\\
 P_0|_{[b,1]} & b+(1-b)x & 1
 \end{array}\,.
\]
On each unit interval we take
$\phi_1(x)=x/2$ and $\phi_2(x)=(1+x)/2$.

The five sets cover $K_0$, and their nonempty pairwise intersections are
\[
 \begin{aligned}
 RK_0\cap[r,d]&=\{r\},\qquad
 P_0|_{[0,b]}\cap P_0|_{[b,1]}=P_0|_{\{b\}},\\
 {}[r,d]\cap[d,1]&=[r,d]\cap P_0|_{[b,1]}
 =[d,1]\cap P_0|_{[b,1]}=\{d\}.
 \end{aligned}
\]
Each of the five sets can thus be joined to $[r,d]$ as in
\eqref{ass:cells}. For each interval type,
$[0,1/2]\cap[1/2,1]=\{1/2\}$.
All four types are reachable from $K_0$. For every $m\ge1$,
\[
 \max_{|\nu|=m}\diam K_\nu\le\max_t\diam K_t\,\max\{r,d-r,1-d,1/2\}^m
 \rightarrow0\qquad\text{as }m\rightarrow\infty .
\]
For each embedding of ratio $\lambda_e$, set $\rho_e=\lambda_e^{-1}$.
The only $1$-cells containing $1$ and $p_0$ are $[d,1]$ and
$P_0|_{[0,b]}$, respectively. The inverse maps send $1$ to $1$ and
$p_0$ to $0$ on the corresponding unit intervals. Since $\phi_1^{-1}(0)=0$ and $\phi_2^{-1}(1)=1$ on each unit interval,
\eqref{ass:cells} holds. Moreover, by $\rho_1=\rho_2=2$,
\eqref{ass:periods} holds with $\rho_\sigma=L_z=2$ and $k_{z,\sigma}=1$.

For a unit interval of type $t$ with coefficient $w$, set
$\EE_t^{(0)}(z)=w(z_1-z_0)^2$. On $F_0^{(0)}=\{1,p_0\}$, set
\[
 \EE_0^{(0)}(z)=
 \frac{(z_1-z_{p_0})^2}{(1-d)/4+1-b+b/(1+s^2)} .
\]
Since $\rho_e=\lambda_e^{-1}$, an interval $K_e$ of length
$\lambda_e$ and coefficient $w$ contributes $wh^2/\lambda_e$ to
the sum in \eqref{ass:forms} if the difference of its endpoint values
is $h$. For the three intervals joining $1$ to $p_0$, set
\[
 R_1=(1-d)/4,\qquad R_2=1-b,\qquad R_3=b/(1+s^2).
\]
In minimizing the sum in \eqref{ass:forms}, we may take
$v(x)=v(d)$ for $x\in V_{[r,d]}\cup V_{RK_0}$, since then
\[
 D_{[r,d],0}(v)+D_{RK_0,0}(v)=0 .
\]
Thus, if the two boundary values differ by $h$, the Cauchy--Schwarz inequality gives
\[
 \min_{h_1+h_2+h_3=h}\sum_{i=1}^3\frac{h_i^2}{R_i}
 =\frac{h^2}{\sum_{i=1}^3R_i},\qquad
 h_i=\frac{R_i h}{\sum_{j=1}^3R_j}\quad\forall\,1\le i\le3.
\]
For a unit interval with coefficient $w$, $\min_{h_1+h_2=h}2w(h_1^2+h_2^2)=wh^2$. Taking $m_0=1$ and $m_t=1/L$ for each interval type, we have
\[
 r+\frac{2-r}{L}=1,\qquad 2\cdot\frac1{2L}=\frac1L .
\]

Hence \eqref{ass:forms} holds with $S=1$ and $d_s=1$. To determine
$\mu_0$ on $R^jJ$, where $j\ge0$ and $J$ is any of the four intervals
in the decomposition of $K_0$, identify $R^jJ$ with $[0,\ell]$ by
arc length. By \eqref{eq:cell-mass}, for $n\ge0$,
\[
 \mu_0\left(\left[\frac{k\ell}{2^n},\frac{(k+1)\ell}{2^n}\right]\right)
 =\frac{\ell}{2^nL}\qquad\forall\,0\le k<2^n .
\]
Since $\mu_0(\{x\})=0$ for every $x\in[0,\ell]$, summing over
consecutive intervals gives
\[
 \frac{k\ell}{2^n}\le x\le\frac{(k+1)\ell}{2^n}
 \quad\Longrightarrow\quad
 \frac{k\ell}{2^nL}\le\mu_0([0,x])\le\frac{(k+1)\ell}{2^nL}.
\]
Letting $n\rightarrow\infty$, we obtain $\mu_0([0,x])=x/L$ for all
$x\in[0,\ell]$. Thus $d\mu_0=L^{-1}\mathrm dl$ on $R^jJ$. Moreover,
\[
 K_0=\{0\}\cup\bigcup_{j\ge0}\bigcup_J R^jJ,\qquad
 \mu_0(R^jJ\cap R^iJ')=0\quad\text{if }(j,J)\ne(i,J').
\]
As $\bigcap_{n\ge0}R^nK_0=\{0\}$, we obtain
\[
 \mu_0(\{0\})=\lim_{n\rightarrow\infty}\mu_0(R^nK_0)=\lim_{n\rightarrow\infty}r^n=0 .
\]
Thus $d\mu_0=L^{-1}\mathrm dl$ on $K_0$.

On an interval cell $J$ of constant weight $w$, let $f_m$ interpolate $f\in C(J)$ linearly on the $2^m$ equal subintervals of $J$. For each such subinterval $G$ and $n\ge m$,
\[
 f_m'(x)=\frac1{|G|}\int_G f_n'\,\mathrm dl\quad\forall\,x\in G^\circ,\qquad
 \int_G(f_n'-f_m')f_m'\,\mathrm dl=0 .
\]
Summing over $G$ and using \eqref{eq:compact-level} and \eqref{eq:finite-form}, we obtain
\[
 D_{J,m}(f)=w\int_J|f_m'|^2\,\mathrm dl,\qquad
 w\int_J|f_n'-f_m'|^2\,\mathrm dl=D_{J,n}(f)-D_{J,m}(f).
\]
If $D_J(f)<\infty$, then $(f_m')$ is Cauchy in $L^2(J)$, so there
exists $g\in L^2(J)$ such that $f_m'\rightarrow g$ in $L^2(J)$ as
$m\rightarrow\infty$.
By linear interpolation and the uniform continuity of $f$ on $J$,
\[
 \|f_m-f\|_{C(J)}\le\sup_{\substack{x,y\in J\\ |x-y|\le2^{-m}|J|}}|f(x)-f(y)|
 \rightarrow0\qquad\text{as }m\rightarrow\infty .
\]
Integrating by parts on $J$, we obtain
\[
 \int_J f\psi'\,\mathrm dl=-\lim_{m\rightarrow\infty}\int_J f_m'\psi\,\mathrm dl
 =-\int_Jg\psi\,\mathrm dl\qquad\forall\,\psi\in C_c^\infty(J^\circ).
\]
Thus $f\in H^1(J)$ and $f'=g$, so
\[
 f_m'\rightarrow f'\ \text{in }L^2(J)\quad\text{as }m\rightarrow\infty,\qquad
 D_J(f)=\lim_{m\rightarrow\infty}D_{J,m}(f)=w\int_J|f'|^2\,\mathrm dl .
\]
Conversely, take the continuous representative of $f\in H^1(J)$. For each of the $2^m$ subintervals $G$ of $J$,
$f_m'(x)=|G|^{-1}\int_G f'\,\mathrm dl$ for $x\in G^\circ$.
By the Cauchy--Schwarz inequality,
\[
 D_{J,m}(f)=w\sum_G\frac1{|G|}\left|\int_G f'\,\mathrm dl\right|^2
 \le w\int_J |f'|^2\,\mathrm dl\qquad\forall\,m\ge0 .
\]
Thus $D_J(f)<\infty$.

Let $f\in\FF_0$. For fixed $n\ge1$, let $J$ range over the four interval $1$-cells of $K_0$. By \eqref{eq:compact-level} and \eqref{eq:finite-form}, for $m\ge n$,
\[
 \sum_{j=0}^{n-1}\sum_J D_{R^jJ,m-j-1}(f)\le D_{K_0,m}(f)\le\EE_0(f,f).
\]
For fixed $0\le j<n$, the monotonicity of $D_{R^jJ,\ell}(f)$ in $\ell$ gives
\[
 \sup_{\ell\ge0}D_{R^jJ,\ell}(f)\le\EE_0(f,f)<\infty .
\]
Thus $f|_{R^jJ}\in H^1(R^jJ)$ for each $J$. Since the traces at $t=br^j$
coincide, $f|_{P_j}\in H^1(0,r^j)$. Letting $m\rightarrow\infty$ for fixed $n$ and
substituting $D_{R^jJ}(f)=\int_{R^jJ}w|f'|^2\,\mathrm dl$, we obtain
\[
 \int_{K_0\setminus R^nK_0}w|f'|^2\,\mathrm dl\le\EE_0(f,f)
 \qquad\forall\,n\ge1.
\]

By monotone convergence, $\int_{K_0}w|f'|^2\,\mathrm dl\le\EE_0(f,f)$.
Applying the fundamental theorem of calculus on each subinterval of
$[r^n,x]$ cut out by the cell endpoints and using the continuity of $f$
at the common endpoints, we obtain
\[
 f(x)-f(r^n)=\int_{r^n}^x f'(t)\,dt\qquad\forall\,r^n\le x\le1 .
\]
Since $w\ge1$, the Cauchy--Schwarz inequality gives
\[
 \left|\int_0^{r^n}f'(t)\,dt\right|
 \le r^{n/2}\left(\int_{K_0}w|f'|^2\,\mathrm dl\right)^{1/2}
 \rightarrow0\qquad\text{as }n\rightarrow\infty .
\]
By continuity of $f$ at $0$, $f(r^n)\rightarrow f(0)$ as $n\rightarrow\infty$. It follows that
\[
 f(x)-f(0)=\lim_{n\rightarrow\infty}\int_{r^n}^x f'(t)\,dt=\int_0^x f'(t)\,dt
 \quad\forall\,0<x\le1.
\]
Hence $f|_{[0,1]}\in H^1(0,1)$.

Conversely, let $f\in C(K_0)$ belong to $H^1$ on $[0,1]$ and each $P_j$, $j\ge0$, with $\int_{K_0}w|f'|^2\,\mathrm dl<\infty$. On the path $\Gamma_n$ between the boundary vertices $x_n,y_n$ of $R^n K_0$, we have
\[
 \int_{\Gamma_n}w^{-1}\,\mathrm dl=r^n\left(\frac{1-d}{4}+1-b+\frac{b}{1+s^2}\right).
\]
Hence the Cauchy--Schwarz inequality gives
\[
 D_{R^nK_0,0}(f)
 =\frac{|f(x_n)-f(y_n)|^2}{\int_{\Gamma_n}w^{-1}\,\mathrm dl}
 \le\int_{\Gamma_n}w|f'|^2\,\mathrm dl .
\]
For $|\nu|=n$ and $K_\nu\ne R^nK_0$, we have $D_{K_\nu,0}(f)\le D_{K_\nu}(f)$. Summing gives
\[
 D_{K_0,n}(f)\le\int_{\Gamma_n}w|f'|^2\,\mathrm dl
 +\int_{K_0\setminus R^n K_0}w|f'|^2\,\mathrm dl
 \le\int_{K_0}w|f'|^2\,\mathrm dl .
\]
Taking the supremum over $n$ proves $f\in\FF_0$ and $\EE_0(f,f)=\int_{K_0}w|f'|^2\,\mathrm dl$.

For the backward path consisting of repetitions of $R$, we have
$T_n=R^{-n}K_0$ and $q_n=r^n$. Since $dr^{-n-1}>r^{-n}$, we have
$B(0,r^{-n})\subseteq T_n$. If $O\cap T_n$ is relatively open in $T_n$
for every $n$, then
\[
 O=\bigcup_{n\ge0}\big((O\cap T_n)\cap B(0,r^{-n})\big)
\]
is open in the path metric. Conversely, if $O$ is open in the path
metric, then $J_n^{-1}O=R^n(O\cap T_n)$ is relatively open in $K_0$
for every $n$.

For any Borel set $G\subset K_0$, $\mu(R^{-n}G)=r^{-n}|G|/L$.
Let $f\in C(Y)\cap L^2(Y,\mu)$ satisfy \eqref{eq:tree-domain}.
Since $w\circ R^{-n}=w$ almost everywhere, a change of variables gives
\[
 \int_{K_0}w|(f\circ R^{-n})'|^2\,\mathrm dl=r^{-n}\int_{T_n}w|f'|^2\,\mathrm dl .
\]
If $\int_Y w|f'|^2\,\mathrm dl<\infty$, then $f\circ R^{-n}\in\FF_0$ for every $n$ and
\[
 \sup_{n\ge0} r^n\EE_0(f\circ R^{-n},f\circ R^{-n})
 =\lim_{n\rightarrow\infty}\int_{T_n}w|f'|^2\,\mathrm dl=\int_Y w|f'|^2\,\mathrm dl<\infty .
\]
Conversely, if $f\in\FF$, then $f\circ R^{-n}\in\FF_0$ for every $n\ge0$,
so \eqref{eq:tree-domain} holds and
\[
 \int_Yw|f'|^2\,\mathrm dl
 =\lim_{n\rightarrow\infty}\int_{T_n}w|f'|^2\,\mathrm dl
 =\lim_{n\rightarrow\infty}r^n\EE_0(f\circ R^{-n},f\circ R^{-n})
 =D(f)<\infty .
\]
This proves \eqref{eq:tree-form}.

Finally, since $d\in F_0^{(1)}$ and
$\{d\}\cap R^{-1}F_0^{(0)}=\varnothing$, identifying the two copies
of $d$ gives a connected space satisfying \eqref{ass:joining} with
$Z_1=Z_2=\{d\}$ and $c_1=c_2=k_1=k_2=1$.
This completes the proof.
\end{proof}

\subsection{Location of the maximum}

In this subsection, we locate the maximum of a nonnegative extremal function on $Y$. We compare its restriction to a path from a maximum point to infinity with
\[
 p(t)=(1+\cos\pi t)\mathbf 1_{[0,1]}(t),\qquad \forall\,t\ge0 .
\]
By Lemma~\ref{lem:tree-space} and Theorem~\ref{thm:attain},
$\mathcal M_Y$ contains a nonnegative function and every member
has constant sign. For integrals with respect to length, set
\[
 A_{\rm len}(f)=\int_Y|f|\,\mathrm dl=L A(f),\qquad B_{\rm len}(f)=\int_Y f^2\,\mathrm dl=L B(f),\qquad
 D_0(f)=\int_Y|f'|^2\,\mathrm dl .
\]
For $m\in\mathbb Z$ and $0\ne f\in\FF\cap L^1(Y,\mu)$, a change of variables gives
\[
 A_{\rm len}(f\circ R^m)=r^{-m}A_{\rm len}(f),\quad
 B_{\rm len}(f\circ R^m)=r^{-m}B_{\rm len}(f),\quad D(f\circ R^m)=r^mD(f).
\]
Since $d_s=1$, it follows from \eqref{eq:nash-q} with $a=2$ that
\begin{equation}\label{eq:tree-scale}
 \frac{Q(f)}{L}=\frac{B_{\rm len}(f)^3}{D(f)A_{\rm len}(f)^4},\qquad
 Q(f\circ R^m)=Q(f)\quad\forall\,m\in\mathbb Z.
\end{equation}

Unless otherwise stated, both the constants and the range of $s$ in the
estimates as $s\rightarrow0^+$ are uniform in $c\in[1/20,1/5]$ and in
the extremal functions under consideration. Here $C$ denotes a positive
constant which may vary from line to line and is independent of $s$,
$c$ and these functions.

\begin{lemma}\label{lem:tree-max}
For all sufficiently small $s>0$, uniformly for $c\in[1/20,1/5]$, each nonnegative $f\in\mathcal M_Y$ admits $m\in\mathbb Z$ and $a_0>0$ such that $u=a_0 f\circ R^m$ satisfies
\[
 \max_{P_0}u=\max_Y u,\qquad 2B_{\rm len}(u)=3A_{\rm len}(u).
\]
For every nonnegative $u\in\mathcal M_Y$ with $\max_{P_0}u=\max_Yu$ and $2B_{\rm len}(u)=3A_{\rm len}(u)$,
\begin{equation}\label{eq:tree-limit}
 u|_{P_0}\rightarrow p\ \text{in }H^1(0,1),\qquad
 \sup_{Y\setminus P_0}u\rightarrow0,\qquad
 k=k(u)=\left(\frac{3D(u)}{B_{\rm len}(u)}\right)^{1/2}\rightarrow\pi
 \qquad\text{as }s\rightarrow0^+ .
\end{equation}
\end{lemma}

\begin{proof}
Let $f_0\in\mathcal M_Y$ be nonnegative. By Lemma~\ref{lem:ex-cut} with $\varepsilon=0$ applied to $f_0/A(f_0)$, $f_0$ has compact support. Set $f=2f_0/\max_Y f_0$ and
\[
 \lambda=A_{\rm len}(f),\qquad B_*=\frac{B_{\rm len}(f)}{\lambda},\qquad
 F(z)=\sqrt{z(2-z)}\quad\forall\,0\le z\le2.
\]
Let $\gamma$ be the simple path to infinity parametrized by arc length
with $f(\gamma(0))=2$, and set $g(t)=f(\gamma(\lambda t))$ for $t\ge0$.
Since $\gamma$ consists of at most one part of a segment $P_j$ followed
by a ray in $[0,\infty)$ and $f$ is continuous at $dr^j$ for every $j$,
Lemma~\ref{lem:tree-space} gives $g\in H^1(0,T)$ for every $T>0$.
Applying the chain rule
to $\int_0^{g(t)}F(v)\,dv$ and using $g(0)=2$ and the compact support
of $g$, we obtain
\[
 \begin{aligned}
 -\int_0^\infty g'F(g)\,dt
 &=-\left[\int_0^{g(t)}F(z)\,dz\right]_{t=0}^{t=\infty}
 =\int_0^2F(z)\,dz=\frac\pi2,\\
 \frac1\lambda\int_Y F(f)^2\,\mathrm dl
 &=\frac{2A_{\rm len}(f)-B_{\rm len}(f)}{\lambda}=2-B_* .
 \end{aligned}
\]
The change of variable $x=\lambda t$ on the path gives
\[
 \int_0^\infty g\,dt\le1,\qquad
 \int_0^\infty |g'|^2\,dt\le\lambda D_0(f),\qquad
 \int_0^\infty F(g)^2\,dt\le2-B_* .
\]
By the Cauchy--Schwarz inequality and \eqref{eq:tree-scale},
\begin{equation}\label{eq:tree-ray}
 \frac{\pi^2}4\le\lambda D_0(f)(2-B_*),\qquad
 \frac{Q(f)}L=\frac{B_*^3}{\lambda D(f)}
 \le\frac{4B_*^3(2-B_*)}{\pi^2}\frac{D_0(f)}{D(f)} .
\end{equation}
Since $(4x^3(2-x))'=8x^2(3-2x)$, the maximum of $4x^3(2-x)$ on $[0,2]$ is $27/4$, attained only at $x=3/2$. As $p(1)=0$, its extension by zero from $P_0$ belongs to $\FF$ by Lemma~\ref{lem:tree-space}. For this extension, still denoted by $p$, we have
\[
 A_{\rm len}(p)=1,\qquad B_{\rm len}(p)=\frac32,\qquad
 D(p)=\pi^2\left(\int_0^1\sin^2(\pi t)\,dt+s^2\int_0^b\sin^2(\pi t)\,dt\right)
 =\frac{\pi^2}2\left(1+\frac{s^2}2\right).
\]
Combining $Q(p)\le Q(f)=C^*(Y)$ with \eqref{eq:tree-ray}, we obtain
\[
 \frac{27}{4\pi^2(1+s^2/2)}
 \le\frac{C^*(Y)}L
 \le\frac{4B_*^3(2-B_*)}{\pi^2}\frac{D_0(f)}{D(f)}
 \le\frac{27}{4\pi^2}\frac{D_0(f)}{D(f)}
 \le\frac{27}{4\pi^2}.
\]

Set
\[
 D_{\mathrm{s}}^0(f)=\int_{[0,\infty)}|f'|^2\,\mathrm dl,\qquad
 D_{\mathrm{t}}^0(f)=\sum_{j\in\mathbb Z}\int_0^{br^j}|(f|_{P_j})'(t)|^2\,dt .
\]
Since $D(f)/D_0(f)\le1+s^2/2$, \eqref{eq:tree-weight} gives
\begin{equation}\label{eq:tree-halves}
 3D_{\mathrm{s}}^0(f)+s^2D_{\mathrm{t}}^0(f)
 =D(f)-D_0(f)\le \tfrac12 s^2D_0(f).
\end{equation}
Moreover, since $D_0(f)\le D(f)$, we have
\[
 \frac{27}{4(1+s^2/2)}\le4B_*^3(2-B_*)\le\frac{27}4 ,
\]
and hence $4B_*^3(2-B_*)\rightarrow27/4$ as $s\rightarrow0^+$.
Since $4x^3(2-x)$ has a unique maximum on $[0,2]$ at $x=3/2$, it follows
from \eqref{eq:tree-scale}, $D_0(f)/D(f)\rightarrow1$ and $C^*(Y)/L\rightarrow27/(4\pi^2)$
as $s\rightarrow0^+$ that
\begin{equation}\label{eq:tree-totals}
 B_*\rightarrow\frac32,\qquad
 \lambda D(f)=\frac{LB_*^3}{C^*(Y)}\rightarrow\frac{\pi^2}2,\qquad
 \lambda D_0(f)\rightarrow\frac{\pi^2}2\qquad\text{as }s\rightarrow0^+ .
\end{equation}

Expanding $|g'+\pi F(g)|^2$ and using $2\pi\int_0^\infty g'F(g)\,dt=-\pi^2$ and \eqref{eq:tree-totals}, we obtain
\[
 \int_0^\infty |g'+\pi F(g)|^2\,dt
 \le\lambda D_0(f)+\pi^2(2-B_*)-\pi^2\rightarrow0\qquad\text{as }s\rightarrow0^+ .
\]
By \eqref{eq:tree-totals},
\[
 |g(t)-g(x)|^2\le |t-x|\lambda D_0(f)\le C|t-x|,\qquad 0\le g(t)\le2
 \quad\forall\,t\ge0,\ \forall\,x\ge0.
\]
Along any sequence with $s\rightarrow0^+$, the Arzel\`a--Ascoli theorem and a diagonal argument give a subsequence such that $g\rightarrow g_0$ locally uniformly on $[0,\infty)$ as $s\rightarrow0^+$. For each $t>0$,
\[
 \left|g(t)-2+\pi\int_0^t F(g(x))\,dx\right|
 \le\sqrt t\,\|g'+\pi F(g)\|_{L^2(0,\infty)}\rightarrow0\quad\text{as }s\rightarrow0^+ .
\]
Since $F$ is continuous on $[0,2]$, passage to the limit on $[0,t]$ and Fatou's lemma on $[0,\infty)$ give
\[
 g_0(t)=2-\pi\int_0^t F(g_0(x))\,dx,\qquad
 \int_0^\infty g_0\,dt\le1 .
\]

Let $\tau=\sup\{t\ge0:g_0(t)=2\}$ and
$t_*=\inf\{t>\tau:g_0(t)=0\}$, with $\inf\varnothing=\infty$.
Since $g_0(0)=2$ and $g_0'=-\pi F(g_0)\le0$, we have
\[
 2\tau\le\int_0^\infty g_0\,dt\le1,\qquad
 0<g_0(t)<2\quad\forall\,\tau<t<t_* .
\]
Hence, for $\tau<y<t<t_*$, we obtain
\[
 \arccos(g_0(t)-1)-\arccos(g_0(y)-1)
 =-\int_y^t\frac{g_0'(x)}{F(g_0(x))}\,dx=\pi(t-y).
\]
Letting $y\to\tau^+$, we obtain $\pi(t-\tau)=\arccos(g_0(t)-1)<\pi$
for $\tau<t<t_*$, whence $t_*\le\tau+1$. Since $g_0(t_*)=0$, letting
$t\to t_*^-$ gives $t_*=\tau+1$. Thus, by $g_0'\le0$ and $g_0\ge0$,
we have $g_0=0$ on $[t_*,\infty)$ and hence
\[
 g_0(t)=p(t-\tau)\quad\forall\,t\ge\tau,\qquad
 1\ge\int_0^\infty g_0\,dt=2\tau+1 .
\]
Thus $\tau=0$ and $g_0=p$. For arbitrary $s_i\rightarrow0^+$ as $i\rightarrow\infty$,
the choices of $c_i$, the extremal function and the maximum point may
all depend on $i$. Every subsequence has a further subsequence along
which $g\rightarrow p$ uniformly on $[0,1]$ as $i\rightarrow\infty$.
Hence $\|g-p\|_{C[0,1]}\rightarrow0$ as $s\rightarrow0^+$ uniformly in these choices.
Using $p'=-\pi F(p)$ on $(0,1)$, we obtain
\[
 \|g'-p'\|_{L^2(0,1)}
 \le\|g'+\pi F(g)\|_{L^2(0,1)}+\pi\|F(g)-F(p)\|_{L^2(0,1)}
 \rightarrow0\quad\text{as }s\rightarrow0^+ .
\]
Consequently,
\begin{equation}\label{eq:tree-ray-limit}
 g\rightarrow p\ \text{in }H^1(0,1),\qquad
 \frac1\lambda\int_{Y\setminus\gamma([0,\lambda])} f\,\mathrm dl
 =1-\int_0^1g\,dt\rightarrow0\qquad\text{as }s\rightarrow0^+ .
\end{equation}

For $x,y\in Y$, let $[x,y]$ denote the unique arc joining $x$ and $y$.
Applying the Cauchy--Schwarz inequality on $[x,y]$ and using $w\ge1$, we obtain
\begin{equation}\label{eq:tree-path}
 |v(x)-v(y)|^2\le\operatorname{dist}(x,y)
 \int_{[x,y]}w|v'|^2\,\mathrm dl\qquad\forall\,v\in\FF .
\end{equation}
By \eqref{eq:tree-halves} and \eqref{eq:tree-totals},
\[
 \lambda D_{\mathrm{s}}^0(f)\rightarrow0\quad\text{as }s\rightarrow0^+,\qquad
 \limsup_{s\rightarrow0^+}\lambda D_{\mathrm{t}}^0(f)\le\frac{\pi^2}4 .
\]
If a maximum point lay on the spine along a sequence with $s\rightarrow0^+$, choosing $\gamma$ from this point would give, by \eqref{eq:tree-ray-limit},
\[
 \frac{\pi^2}2=\lim_{s\rightarrow0^+}\int_0^1|g'|^2\,dt
 \le\lim_{s\rightarrow0^+}\lambda D_{\mathrm{s}}^0(f)=0 .
\]
Thus every maximum point lies on some $P_m$. Fix one such point $x_0$ and set
\[
 \xi=\frac{\operatorname{dist}(x_0,[0,\infty))}{\lambda},\qquad
 e=\frac{r^m-\lambda\xi}{\lambda}.
\]
If $\xi\le t$ along a subsequence for some fixed $0<t<1$, then
$\gamma(\lambda x)$ lies on the spine for $t\le x\le1$. By \eqref{eq:tree-ray-limit},
\[
 0<\int_t^1|p'|^2\,dx=\lim_{s\rightarrow0^+}\int_t^1|g'|^2\,dx
 \le\lim_{s\rightarrow0^+}\lambda D_{\mathrm{s}}^0(f)=0 .
\]
Hence $\liminf_{s\rightarrow0^+}\xi\ge1$.
On the arc from the maximum point $x_0$ towards the free endpoint, \eqref{eq:tree-path} with $v=f$ gives
\[
 f(x)\ge2-\sqrt{\operatorname{dist}(x,x_0)D(f)}\ge1
 \quad\text{if }\operatorname{dist}(x,x_0)\le\min\{\lambda e,1/D(f)\}.
\]
This arc intersects $\gamma([0,\lambda])$ only at $x_0$. By \eqref{eq:tree-ray-limit},
\[
 \min\{e,1/(\lambda D(f))\}
 \le\frac1\lambda\int_{Y\setminus\gamma([0,\lambda])} f\,\mathrm dl
 \rightarrow0\qquad\text{as }s\rightarrow0^+ ,
\]
so $e\rightarrow0$ as $s\rightarrow0^+$ by \eqref{eq:tree-totals}.

Suppose that $\xi+e\ge1+\varepsilon$ along a subsequence for some
$\varepsilon>0$ and fix $1/2<t<\min\{1,(1+\varepsilon)/2\}$. Since
$e\rightarrow0$ as $s\rightarrow0^+$, for all sufficiently small $s$
along this subsequence the coordinate of $\gamma(\lambda x)$ on $P_m$
satisfies
\[
 0\le\lambda(e+x)\le\lambda(e+t)<\lambda(\xi+e)/2=br^m
 \qquad\forall\,0\le x\le t .
\]
Hence, by \eqref{eq:tree-ray-limit} and $w=1+s^2$ on this part of $P_m$, we obtain
\[
 \frac{\pi^2}4<\int_0^t|p'|^2\,dx
 =\lim_{s\rightarrow0^+}\int_0^t|g'|^2\,dx
 \le\limsup_{s\rightarrow0^+}\lambda D_{\mathrm{t}}^0(f)\le\frac{\pi^2}4 .
\]
This contradiction proves that $\sigma:=r^m/\lambda=\xi+e\rightarrow1$ as $s\rightarrow0^+$.

Set $v=f\circ R^m$. On $P_0$ we have
$v(t)=g(\sigma t-e)$ for $e/\sigma\le t\le1$.
For fixed $0<t<1$, we have $e/\sigma<t$ and $0<\sigma t-e<1$
for $0<s<s_0(t)$, where $s_0(t)$ is independent of $c$ and $f$. Since $|p'|\le\pi$ on $(0,1)$,
\[
 |v(t)-p(t)|\le\|g-p\|_{C[0,1]}+\pi\big(|\sigma-1|t+e\big)
 \rightarrow0\qquad\text{as }s\rightarrow0^+ .
\]
By \eqref{eq:tree-totals},
\[
 A_{\rm len}(v)=1/\sigma\rightarrow1,\qquad
 B_{\rm len}(v)=B_*/\sigma\rightarrow3/2,\qquad
 D(v)=\sigma\lambda D(f)\rightarrow\pi^2/2\qquad\text{as }s\rightarrow0^+ .
\]
Since $0\le v\le2$, Lebesgue's dominated convergence theorem on $P_0$ gives
\[
 v|_{P_0}\rightarrow p\ \text{in }L^2(0,1),\qquad
 \int_{Y\setminus P_0}v\,\mathrm dl=A_{\rm len}(v)-\int_0^1v(t)\,dt\rightarrow0
 \quad\text{as }s\rightarrow0^+ .
\]
For $\psi\in C_c^\infty(0,1)$,
\[
 \int_0^1v'\psi\,dt=-\int_0^1 v\psi'\,dt\rightarrow\int_0^1p'\psi\,dt
 \qquad\text{as }s\rightarrow0^+ .
\]
Since $\int_0^1|v'|^2\,dt\le D(v)\le C$ and $C_c^\infty(0,1)$ is dense in $L^2(0,1)$, $v'\rightharpoonup p'$ in $L^2(0,1)$ as $s\rightarrow0^+$. Hence
\[
 \frac{\pi^2}2=\int_0^1|p'|^2\,dt
 \le\liminf_{s\rightarrow0^+}\int_{P_0}|v'|^2\,\mathrm dl
 \le\limsup_{s\rightarrow0^+}D(v)=\frac{\pi^2}2 .
\]

It follows that
\[
 \|v'-p'\|_{L^2(0,1)}^2=\int_0^1|v'|^2\,dt-2\int_0^1v'p'\,dt+\int_0^1|p'|^2\,dt
 \rightarrow0\qquad\text{as }s\rightarrow0^+ .
\]
Hence $v|_{P_0}\rightarrow p$ in $H^1(0,1)$ as $s\rightarrow0^+$.

For $x\in Y\setminus P_0$, the path from $x$ to infinity is contained
in $(Y\setminus P_0)\cup\{d\}$. By \eqref{eq:tree-path}, $v(y)\ge v(x)/2$
at every point $y$ on this path with
$\operatorname{dist}(x,y)\le v(x)^2/(4D(v))$. Consequently,
\[
 \int_{Y\setminus P_0}v\,\mathrm dl\ge\frac{v(x)}2\frac{v(x)^2}{4D(v)} .
\]
Taking the supremum over $x\notin P_0$ gives
\[
 \sup_{Y\setminus P_0}v^3\le 8D(v)\int_{Y\setminus P_0}v\,\mathrm dl
 \rightarrow0\qquad\text{as }s\rightarrow0^+ .
\]
Finally, set $u=3A_{\rm len}(v)v/(2B_{\rm len}(v))$. Since $v=2f_0\circ R^m/\max_Y f_0$, we have
\[
 u=a_0 f_0\circ R^m,\qquad a_0=\frac{3A_{\rm len}(v)}{B_{\rm len}(v)\max_Y f_0}.
\]
Thus $2B_{\rm len}(u)=3A_{\rm len}(u)$ and
\[
 \frac{3A_{\rm len}(v)}{2B_{\rm len}(v)}\rightarrow1,\qquad
 k^2=\frac{3D(v)}{B_{\rm len}(v)}\rightarrow\pi^2\quad\text{as }s\rightarrow0^+ .
\]
This proves \eqref{eq:tree-limit}. If $f_0$ already satisfies $\max_{P_0}f_0=\max_Y f_0$ and $2B_{\rm len}(f_0)=3A_{\rm len}(f_0)$, we may take $m=0$, in which case $a_0=1$ and $u=f_0$.
This completes the proof.
\end{proof}

\subsection{The value of an extremal function at the junction}

In this subsection, we prove that $u(d)>0$ and estimate $u(d)$ for a
nonnegative $u\in\mathcal M_Y$ satisfying $\max_{P_0}u=\max_Yu$ and
$2B_{\rm len}(u)=3A_{\rm len}(u)$. For $u_0=u|_{P_0}$, by
\eqref{eq:tree-limit} and the embedding $H^1(0,1)\subset C[0,1]$, we have
\[
 u_0(0)=u(p_0),\qquad u_0(1)=u(d)\rightarrow p(1)=0
 \qquad\text{as }s\rightarrow0^+ ,
\]
whereas $u(0)$ denotes the value at the origin of the spine.

To determine whether $u_0(1)$ can be zero, we first derive the equation
satisfied by $u$ on $\{u>0\}$. We take as vertices the points
$dr^j\in[0,\infty)$ and the points of $P_j$ with $t=0$ or $t=br^j$,
$j\in\mathbb Z$. For each $x\ne0$, choose $\varepsilon_x>0$ so that
$\overline B_Y(x,\varepsilon_x)\setminus\{x\}$ contains no vertex.
Then $\overline B_Y(x,\varepsilon_x)=\bigcup_{e\ni x}e$, where
each $e$ is a segment of length $\varepsilon_x$ starting at $x$
and $e\cap f=\{x\}$ for $e\ne f$. Let $u_e(t)$ denote the value of $u$ at distance $t$ from $x$ along $e$. In particular, at an interior point of an edge the two
restrictions are $u(x-t)$ and $u(x+t)$ in the arc length coordinate.
We set
\[
 w_e=w(y)\quad(y\in e^\circ),\qquad
 \partial_eu(x)=\lim_{t\rightarrow0^+}\frac{u_e(t)-u(x)}{t}
\]
whenever the limit exists.

\begin{lemma}\label{lem:tree-equation}
Let $u\in\mathcal M_Y$ be nonnegative and satisfy $\max_{P_0}u=\max_Yu$ and $2B_{\rm len}(u)=3A_{\rm len}(u)$. The path joining any
two points of $\{u>0\}$ lies in $\{u>0\}$.
On the part of each open edge where $u>0$,
\begin{equation}\label{eq:tree-ode}
 (wu')'=k^2(1-u).
\end{equation}
At every vertex $x\ne0$ with $u(x)>0$,
\[
 \sum_{e\ni x}w_e\partial_e u(x)=0 .
\]
For every $x\ne0$ with $u(x)=0$, we have
\[
 \partial_eu(x)=0\qquad\forall\,e\ni x .
\]
For all sufficiently small $s>0$, $u$ attains its maximum only at the
free endpoint of $P_0$.
\end{lemma}

\begin{proof}
Suppose that $x_1,x_2\in\{u>0\}$ and $u(x)=0$ for some $x\in[x_1,x_2]$.
For the component $G$ of $Y\setminus\{x\}$ containing $x_1$, we have
$x_2\notin G$ and $x\ne0$, since $x$ lies in the interior of the unique
arc joining $x_1$ to $x_2$ and $0$ is an endpoint of $Y$. Taking
$u_1=u\mathbf1_G$ and $u_2=u-u_1$, we obtain from $0\le u_i\le u$ and $u(x)=0$
\[
 \lim_{y\to x}u_i(y)=u_i(x)=0\qquad\forall\,i=1,2 .
\]
For $J=[0,x_0]$ with $x_0>0$ or $J=P_j$ with $j\in\mathbb Z$,
$u_i$ agrees with $u$ or $0$ on each component of $J\setminus\{x\}$.
Since the two traces at $x$ are zero whenever $x$ is an interior point
of $J$, by \eqref{eq:tree-domain} we have
\[
 u_i|_J\in H^1(J)\quad(i=1,2),\qquad
 u_1'=\mathbf1_G u',\qquad u_2'=\mathbf1_{Y\setminus G}u'
 \quad\text{a.e. on }J .
\]
Thus, by Lemma~\ref{lem:tree-space}, $u_i\in\FF\cap L^1(Y,\mu)$ and
\[
 A(u)=A(u_1)+A(u_2),\quad B(u)=B(u_1)+B(u_2),\quad D(u)=D(u_1)+D(u_2).
\]
Since $u_i(x_i)>0$ and $\operatorname{supp}\mu=Y$, we have
$A(u_1)A(u_2)>0$ and hence $A(u_1)^2+A(u_2)^2<A(u)^2$.
Applying \eqref{eq:sum} with $a=2$ and $K=C^*(Y)$, we obtain
\[
 B(u)^3\le C^*(Y)D(u)\big(A(u_1)^2+A(u_2)^2\big)^2
 <C^*(Y)D(u)A(u)^4=B(u)^3 .
\]

Let $\psi\in\FF$ have compact support and suppose $u+t\psi\ge0$ for $0\le t\le t_0$ with $t_0>0$. Then
\[
 \begin{aligned}
 A_{\rm len}(u+t\psi)&=A_{\rm len}(u)+t\int_Y\psi\,\mathrm dl,\\
 B_{\rm len}(u+t\psi)&=B_{\rm len}(u)+2t\int_Yu\psi\,\mathrm dl+t^2 B_{\rm len}(\psi),\\
 D(u+t\psi)&=D(u)+2tD(u,\psi)+t^2D(\psi).
 \end{aligned}
\]
For $0<t\le t_0$ with $2t\|\psi\|_\infty\le\|u\|_\infty$, we have
$\|u+t\psi\|_\infty\ge\|u\|_\infty/2>0$ and hence $Q(u+t\psi)\le Q(u)$.
Since $2B_{\rm len}(u)=3A_{\rm len}(u)$, we have
\[
 \frac{2D(u)}{A_{\rm len}(u)}=\frac{3D(u)}{B_{\rm len}(u)}=k^2.
\]
Differentiating $\log Q(u+t\psi)$ in \eqref{eq:tree-scale} at $t=0$ from the right gives
\begin{equation}\label{eq:tree-vi}
 0\le-\frac{D(u)}2\left.\frac{d}{dt}\log Q(u+t\psi)\right|_{t=0^+}
 =D(u,\psi)+k^2\int_Y(1-u)\psi\,\mathrm dl .
\end{equation}
If $0\ne\psi\in\FF$ has compact support in $\{u>0\}$, then $u\pm t\psi\ge0$ whenever $0\le t\|\psi\|_\infty\le\min_{\operatorname{supp}\psi}u$. Applying \eqref{eq:tree-vi} to $\psi$ and $-\psi$, we obtain
\[
 0\le\pm\left(D(u,\psi)+k^2\int_Y(1-u)\psi\,\mathrm dl\right).
\] For every open interval $G$ in an edge $e$ with $u>0$ on $G$, we have
\[
 \int_G w_eu'\psi'\,\mathrm dl=-k^2\int_G(1-u)\psi\,\mathrm dl\qquad\forall\,\psi\in C_c^\infty(G).
\]
Since $k^2(1-u)/w_e$ is continuous on $G$, $u\in C^2(G)$ and \eqref{eq:tree-ode} holds pointwise.

Fix $x\ne0$. For each $e\ni x$, since $[y,z]\subseteq\{u>0\}$
whenever $u(y),u(z)>0$, the set $\{t\in(0,\varepsilon_x):u_e(t)>0\}$
is an interval or is empty. Thus there exists $0<\varepsilon_e<\varepsilon_x$
such that either $u_e=0$ or $u_e>0$ on $(0,\varepsilon_e)$.
In both cases, by \eqref{eq:tree-ode} when $u_e>0$, we have
\[
 |u_e'(t')-u_e'(t)|\le\frac{k^2}{w_e}(1+\|u\|_\infty)(t'-t)
 \qquad\forall\,0<t<t'<\varepsilon_e.
\]
Hence $\partial_eu(x)=\lim_{t\rightarrow0^+}u_e'(t)$ exists for every $e\ni x$.

For $0<\varepsilon<\min_{e\ni x}\varepsilon_e$, let
$\psi_\varepsilon=(1-\operatorname{dist}(x,\cdot)/\varepsilon)_+$.
By Lemma~\ref{lem:tree-space}, $\psi_\varepsilon\in\FF$ and
\[
 \begin{aligned}
 D(u,\psi_\varepsilon)
 &=-\sum_{e\ni x}\frac{w_e}{\varepsilon}\int_0^\varepsilon u_e'(t)\,dt
 =-\sum_{e\ni x}w_e\frac{u_e(\varepsilon)-u(x)}{\varepsilon}\\
 &\longrightarrow-\sum_{e\ni x}w_e\partial_eu(x)
 \qquad\text{as }\varepsilon\rightarrow0^+ .
 \end{aligned}
\]
Since at most three segments start at $x$, we have
\[
 \left|\int_Y(1-u)\psi_\varepsilon\,\mathrm dl\right|
 \le3(1+\|u\|_\infty)\varepsilon\rightarrow0
 \qquad\text{as }\varepsilon\rightarrow0^+ .
\]
If $u(x)>0$, then $\operatorname{supp}\psi_\varepsilon\subseteq\{u>0\}$
for small $\varepsilon>0$. Applying \eqref{eq:tree-vi} to
$\pm\psi_\varepsilon$ and letting $\varepsilon\rightarrow0^+$, we obtain
\[
 \sum_{e\ni x}w_e\partial_eu(x)=0 .
\]
In particular, $w(x-)u'(x-)=w(x+)u'(x+)$ at the point $t=br^j$ of
$P_j$ if $u(x)>0$ there.
If $u(x)=0$, then $\partial_eu(x)=\lim_{t\rightarrow0^+}u_e(t)/t\ge0$.
Taking $\psi=\psi_\varepsilon$ in \eqref{eq:tree-vi} and letting
$\varepsilon\rightarrow0^+$, we obtain
\[
 0\le-\sum_{e\ni x}w_e\partial_eu(x)\le0 .
\]
Since $w_e>0$, it follows that $\partial_eu(x)=0$ for every $e\ni x$.

Finally, by \eqref{eq:tree-limit} and the embedding of
$H^1(0,1)$ into $C[0,1]$, we have $u_0>1$ on $[0,1/4]$ for small
$s>0$. Since $\deg(p_0)=1$ and $u(p_0)>0$, we have $u_0'(0)=0$. Thus \eqref{eq:tree-ode} gives
\[
 (1+s^2)u_0'(t)=k^2\int_0^t(1-u_0(x))\,dx<0
 \qquad\forall\,0<t\le1/4.
\]
Moreover, $\max_{[1/4,1]}u_0\rightarrow1+\cos(\pi/4)<2$ and
$u_0(0)\rightarrow2$ as $s\rightarrow0^+$. Since $\sup_{Y\setminus P_0}u\rightarrow0$ as
$s\rightarrow0^+$ by \eqref{eq:tree-limit}, only the free endpoint of
$P_0$ can be a maximum point. This completes the proof.
\end{proof}

To exclude $u(d)=0$, we compare the one-sided limits of $(u_0-1)^2+w(u_0')^2/k^2$ at $b$ and use $2B_{\rm len}(u)=3A_{\rm len}(u)$. Set
\[
 I=[0,d]\cup\bigcup_{m\ge1}P_m,\qquad h=u(d),\qquad
 j=-u_0'(1-).
\]
Here $u_0'(1-)$ is taken along $P_0$, whereas $u'(d\pm)$ are taken
on the spine in the direction of increasing distance from the origin.

\begin{lemma}\label{lem:tree-junction}
For all sufficiently small $s>0$, uniformly for $c\in[1/20,1/5]$, every nonnegative $u\in\mathcal M_Y$
with $\max_{P_0}u=\max_Yu$ and $2B_{\rm len}(u)=3A_{\rm len}(u)$ is positive on $P_0$ and satisfies
\begin{equation}\label{eq:tree-size}
 0<h\le Cs^2,\qquad 0<j\le Cs,\qquad |k-\pi|\le Cs .
\end{equation}
On $[0,d]$ the function $u$ is nondecreasing, and
$0\le u\le u(dr^m)$ on $P_m$ for $m\ge1$. There exists $0<\ell<1$
such that
\begin{equation}\label{eq:tree-outer}
 \begin{aligned}
 u(d+x)&=1-\cos\frac{k(\ell-x)}2\quad\forall\,0\le x\le\ell,&
 \ell&=\frac2k\arccos(1-h),\\
 u&=0\quad\text{on }[d+\ell,\infty)\cup\bigcup_{m<0}P_m .
 \end{aligned}
\end{equation}
\end{lemma}

\begin{proof}
Set
\[
 P=u_0(0)-1,\qquad q=\sqrt{1+s^2},\qquad
 \alpha=kb/q,\qquad\beta=k(1-b).
\]
Since $p(t)\ge1$ on $[0,b]$, \eqref{eq:tree-limit} gives $u_0>0$ there for small $s>0$. By Lemma~\ref{lem:tree-equation},
\[
 u_0'(0)=0,\qquad u_0(b-)=u_0(b+),\qquad q^2u_0'(b-)=u_0'(b+).
\]
Solving $q^2u_0''=k^2(1-u_0)$ on $(0,b)$ and $u_0''=k^2(1-u_0)$ beyond $b$ while $u_0>0$, we obtain $u_0=1+P\phi$ up to the first zero or the end of $P_0$, where
\begin{equation}\label{eq:tree-phi}
 \phi(t)=
 \begin{cases}
 \cos(kt/q),&\text{if }0\le t\le b,\\
 \cos\alpha\cos(k(t-b))-q\sin\alpha\sin(k(t-b)),&\text{if }b<t\le1.
 \end{cases}
\end{equation}
For $0<t<1$ with $u_0(t)>0$ and $t\ne b$, set $E(t)=(u_0(t)-1)^2+w(t)u_0'(t)^2/k^2$. By \eqref{eq:tree-ode},
\begin{equation}\label{eq:tree-energy-identity}
 E'=2u_0'(u_0-1+wu_0''/k^2)=0,\qquad
 2u_0^2-3u_0=E-1-\frac{(wu_0u_0')'}{k^2}.
\end{equation}
Substituting \eqref{eq:tree-phi} gives
\[
 E(b-)=P^2,\qquad E(b+)=P^2(\cos^2\alpha+q^2\sin^2\alpha)
 =P^2+s^2P^2\sin^2\alpha .
\]
Suppose $h=0$ and set $\xi=\min\{t\in[b,1]:u_0(t)=0\}$. By Lemma~\ref{lem:tree-equation},
\[
 u=0\ \text{on }Y\setminus P_0,\qquad u_0=0\ \text{on }[\xi,1],\qquad
 u_0'(\xi-)=0,\qquad E(b+)=E(\xi-)=1 .
\]
Since $w(b-)u_0'(b-)=w(b+)u_0'(b+)$ and $u_0'(0)=u_0'(\xi-)=0$, integration of \eqref{eq:tree-energy-identity} over $(0,b)$ and $(b,\xi)$ gives
\[
 \begin{aligned}
 0=2B_{\rm len}(u)-3A_{\rm len}(u)&=b(E(b-)-1)+(\xi-b)(E(b+)-1)\\
 &=-bs^2P^2\sin^2\alpha<0,
 \end{aligned}
\]
since $P\rightarrow1$ and $\alpha\rightarrow\pi/2$ as $s\rightarrow0^+$. Thus $h>0$,
and Lemma~\ref{lem:tree-equation} gives $u_0>0$ on $[0,1]$.

Since $\phi(1)\rightarrow-1$ as $s\rightarrow0^+$ by \eqref{eq:tree-limit} and \eqref{eq:tree-phi}, evaluating $u_0=1+P\phi$ and $u_0'=P\phi'$ at $1$ gives
\begin{equation}\label{eq:tree-j}
 P=\frac{1-h}{-\phi(1)},\qquad
 j=kP(\cos\alpha\sin\beta+q\sin\alpha\cos\beta).
\end{equation}

Now $E(b+)=(1-h)^2+j^2/k^2$ and $(wu_0u_0')(1-)=-hj$. Integrating
\eqref{eq:tree-energy-identity} over $(0,b)$ and $(b,1)$, we obtain
\[
 \int_{P_0}(2u^2-3u)\,\mathrm dl
 =E(b+)-1-b\big(E(b+)-E(b-)\big)+\frac{hj}{k^2}.
\]
Since $2B_{\rm len}(u)=3A_{\rm len}(u)$, it follows that
\begin{equation}\label{eq:tree-balance}
 0=\frac{j^2}{k^2}-2h+h^2-bs^2P^2\sin^2\alpha
   +\frac{jh}{k^2}+\int_{Y\setminus P_0}(2u^2-3u)\,\mathrm dl .
\end{equation}

To estimate $\int_{Y\setminus P_0}(3u-2u^2)\,\mathrm dl$, we first show that $u(y)\le u(x)$ for $0\le y\le x\le d$ and $u|_{P_m}\le u(dr^m)$ for $m\ge1$. By \eqref{eq:tree-limit},
\[
 \sup_Iu\le\max\{h,\sup_{Y\setminus P_0}u\}\rightarrow0\quad\text{as }s\rightarrow0^+ .
\]
For $0<x\le d$, let $G$ be a component of $I\setminus\{x\}$ which
does not contain $d$. Since $\partial_Y G\subseteq\{x\}$ and $(u-u(x))_+$
vanishes at $x$, by \eqref{eq:tree-domain} we have
\[
 z:=\mathbf1_G(u-u(x))_+\in\FF,\qquad
 \operatorname{supp}z\subseteq I,\qquad
 z'=\mathbf1_{G\cap\{u>u(x)\}}u'\quad\text{a.e.}
\]
Hence
\[
 D(u,z)=D(z),\qquad 0\le z\le u,\qquad u-tz\ge0\quad\forall\,0\le t\le1 .
\]
Taking $\psi=-z$ in \eqref{eq:tree-vi} gives
\[
 D(z)+k^2\int_G(1-u)z\,\mathrm dl\le0 .
\]
Since $1-u>0$ on $I$ and $z\ge0$ is continuous, $z=0$. Choosing the component containing $y$ for $0\le y<x\le d$, and then the component in $P_m$ for $x=dr^m$, we obtain
\[
 u(y)\le u(x)\quad\forall\,0\le y\le x\le d,\qquad
 0\le u|_{P_m}\le u(dr^m)\quad\forall\,m\ge1.
\]
In particular, $u'(d-)\ge0$.

Since $d/r-d\rightarrow\infty$ as $s\rightarrow0^+$, we have
$(d,d+1]\cap\{dr^j:j\in\mathbb Z\}=\varnothing$ for small $s>0$.
If $u>0$ on $[d,d+1)$ along
a sequence with $s\rightarrow0^+$, then by \eqref{eq:tree-limit} and
\eqref{eq:tree-ode}, for all sufficiently small $s$ in this sequence,
\[
 \frac{d^2}{dx^2}\left(u(d+x)-\frac{\pi^2x^2}{16}\right)
 =\frac{k^2}4(1-u(d+x))-\frac{\pi^2}8\ge0\qquad\forall\,0<x<1 .
\]
By the convexity of $x\mapsto u(d+x)-\pi^2x^2/16$ on $[0,1]$, we obtain
\[
 \frac{\pi^2}{32}\le u(d)+u(d+1)-2u(d+1/2)
 \le h+\sup_{Y\setminus P_0}u\rightarrow0\quad\text{as }s\rightarrow0^+ .
\]

Thus, for all sufficiently small $s$, the first zero $d+\ell$ of $u$
to the right of $d$ satisfies $0<\ell<1$. By Lemma~\ref{lem:tree-equation},
$u'(d+\ell)=0$ and $u=0$ on $[d+\ell,\infty)\cup\bigcup_{m<0}P_m$.
Solving \eqref{eq:tree-ode} with $u(d+\ell)=u'(d+\ell)=0$ gives
\[
 u(d+x)=1-\cos(k(\ell-x)/2)\quad\forall\,0\le x\le\ell.
\]
Since $\cos z=1-u(d+\ell-2z/k)>0$ for $0\le z\le k\ell/2$,
we have $0<k\ell/2<\pi/2$ and hence $k\ell/2=\arccos(1-h)$,
which proves \eqref{eq:tree-outer}. Applying Lemma~\ref{lem:tree-equation}
at $d$ and using \eqref{eq:tree-outer}, we obtain
\[
 0=-4u'(d-)+4u'(d+)-u_0'(1-),\qquad
 u'(d+)=-\tfrac{k}{2}\sin(k\ell/2).
\]
Since $j=-u_0'(1-)$, we obtain
\begin{equation}\label{eq:tree-flux}
 j=2k\sqrt{2h-h^2}+4u'(d-)\ge2k\sqrt{2h-h^2}.
\end{equation}

By \eqref{eq:tree-outer}, $\ell=4k^{-1}\arcsin\sqrt{h/2}\le C\sqrt h$. Since $u\le h$ on $I$ and on $[d,d+\ell]$,
\[
 0\le\int_{Y\setminus P_0}(3u-2u^2)\,\mathrm dl
 \le3h\left(d+\frac r{1-r}+\ell\right)\le Ch(s+\sqrt h).
\]
Substituting $j^2/k^2\ge4(2h-h^2)$ from \eqref{eq:tree-flux} into \eqref{eq:tree-balance} and using $jh\ge0$, we obtain
\[
 3(2h-h^2)\le bs^2P^2\sin^2\alpha
 +\int_{Y\setminus P_0}(3u-2u^2)\,\mathrm dl
 \le Cs^2+Ch(s+\sqrt h).
\]
Since $h\rightarrow0$ as $s\rightarrow0^+$, $3(2-h)-C(s+\sqrt h)\ge1$ for small $s>0$, so $h\le Cs^2$. Returning to \eqref{eq:tree-balance} gives
\[
 0<j^2/k^2\le 2h+bs^2P^2\sin^2\alpha+Ch(s+\sqrt h)\le Cs^2 .
\]
Thus $0<j\le Cs$.

To estimate $|k-\pi|$, we regard $j$ in \eqref{eq:tree-j} as a function
of $(s,h,k)$. Since $\phi(1)=-1$ at $(s,k)=(0,\pi)$, by
\eqref{eq:tree-phi} we can fix $\delta\in(0,1/2)$ independently of $c$ and $u$ so that
\[
 |\phi(1)|\ge1/2\qquad\forall\,|s|\le\delta,\quad |k-\pi|\le\delta .
\]
Substituting $P=(1-h)/(-\phi(1))$ in \eqref{eq:tree-j} and using
$q=\sqrt{1+s^2}$, we see that $j$ is smooth and even in $s$. Hence
\[
 \partial_s j(0,h,k)=0,\qquad
 \sup_{\substack{|s|\le\delta,\ |h|\le\delta\\|k-\pi|\le\delta}}
 |\partial_s^2j(s,h,k)|<\infty .
\]
Since $q=1$ and $\alpha+\beta=k$ at $s=0$, Taylor's formula gives
\[
 j(0,h,k)=-(1-h)k\tan k,\qquad |j(s,h,k)+(1-h)k\tan k|\le Cs^2 .
\]
Since $k\rightarrow\pi$ as $s\rightarrow0^+$,
\[
 |k-\pi|\le|\tan k|\le\frac{j+Cs^2}{(1-h)k}\le Cs .
\]
This completes the proof.
\end{proof}

\subsection{Comparison of two extremal functions}

In this subsection, we compare two nonnegative extremal functions $u_1,u_2$ on $Y_{s,c}$ satisfying $\max_{P_0}u_i=\max_Y u_i$ and $2B_{\rm len}(u_i)=3A_{\rm len}(u_i)$ for $i=1,2$. For either function $u$, \eqref{eq:tree-phi}, \eqref{eq:tree-j} and \eqref{eq:tree-outer} determine $u$ on $Y\setminus I$ in terms of $h$ and $k$. Since $|I|=cs+r/(1-r)$ and $0\le u\le h\le Cs^2$ on $I$, we let $I_s$ be the tree obtained by dividing each edge length in $I$ by $s$ and set
\[
 Z(y)=s^{-2}u(sy),\qquad
 H=\frac h{s^2},\quad T=\sqrt{2H},\quad \kappa=\frac{\pi-k}s,\quad
 J=4Z'(c-)=\frac{4u'(d-)}s .
\]
Here $sy$ denotes the point of $I$ corresponding to $y\in I_s$.
By Lemma~\ref{lem:tree-junction}, $Z$ is nondecreasing on $[0,c]$
and there exists $M>0$ independent of $s,c,u$ such that
\[
 0\le Z\le Z(c)=H,\qquad 0<T\le M,\qquad |\kappa|\le M .
\]
Denote length on $I_s$ by $\mathrm dl_y$, so that $\mathrm dl=s\,\mathrm dl_y$
and $|I_s|=c+r/[s(1-r)]$. Set
\[
 D_y(f,g)=\int_{I_s}w(sy)f'g'\,\mathrm dl_y,\qquad D_y(f)=D_y(f,f).
\]
For fixed $c$, let $V\ge0$ be continuous on
$I_s$ and belong to $H^1$ on the spine and on each segment, with
$D_y(V)<\infty$ and $V(c)=H$. Set
\[
 \psi(sy)=s^2(V(y)-Z(y))\quad\forall\,y\in I_s,\qquad
 \psi=0\quad\text{on }Y\setminus I .
\]
Since $V(c)=Z(c)=H$, we have $\psi(d)=0$ and $\operatorname{supp}\psi\subset I$. Moreover,
\[
 D(\psi)=s^3D_y(V-Z)<\infty,\qquad
 B(\psi)=\frac{s^5}L\int_{I_s}|V-Z|^2\,\mathrm dl_y<\infty .
\]
Hence $\psi\in\FF$ by Lemma~\ref{lem:tree-space}. For $0\le t\le1$,
\[
 (u+t\psi)(sy)=s^2\big((1-t)Z(y)+tV(y)\big)\ge0 \qquad\forall\,y\in I_s.
\]
Changing variables in \eqref{eq:tree-vi} gives
\[
 D(u,\psi)=s^3 D_y(Z,V-Z),\qquad
 \int_Y(1-u)\psi\,\mathrm dl=s^3\int_{I_s}(1-s^2 Z)(V-Z)\,\mathrm dl_y .
\]
Dividing by $s^3$, we obtain
\begin{equation}\label{eq:tree-scaled-vi}
 D_y(Z,V-Z)+k^2\int_{I_s}(1-s^2Z)(V-Z)\,\mathrm dl_y\ge0 .
\end{equation}
Taking $V\equiv H$ in \eqref{eq:tree-scaled-vi} and using $0\le Z\le H$ and $|I_s|=c+s^3/(1-s^4)$, we have
\begin{equation}\label{eq:tree-scaled-bound}
 D_y(Z)\le k^2\int_{I_s}(1-s^2 Z)(H-Z)\,\mathrm dl_y\le k^2 H|I_s|\le C .
\end{equation}
On $[0,c]$, by \eqref{eq:tree-ode} we have
\begin{equation}\label{eq:tree-scaled-ode}
 4Z''(y)=k^2(1-s^2Z(y))\qquad
 \forall\,y\in(0,c)\setminus\{cr^m:m\ge1\}\ \text{with } Z(y)>0.
\end{equation}

For $i=1,2$, set
\[
 \begin{aligned}
 Z_i(y)&=s^{-2}u_i(sy),& H_i&=Z_i(c),& T_i&=\sqrt{2H_i},\\
 \kappa_i&=(\pi-k(u_i))/s,& J_i&=4Z_i'(c-).
 \end{aligned}
\]
Let $\Delta Z=Z_2-Z_1$, $\Delta H=H_2-H_1$, $\Delta T=T_2-T_1$,
$\Delta\kappa=\kappa_2-\kappa_1$ and $\Delta J=J_2-J_1$.
To compare $T_1$ and $T_2$, we need an upper bound for
$\|\Delta Z\|_{L^\infty(I_s)}$ and a lower bound for
$\Delta J=4(Z_2'(c-)-Z_1'(c-))$ when $H_2\ge H_1$.

\begin{lemma}\label{lem:tree-compare}
Fix $H_*>0$ and let $u_1,u_2$ be nonnegative extremal functions on $Y_{s,c}$ with $\max_{P_0}u_i=\max_Yu_i$ and $2B_{\rm len}(u_i)=3A_{\rm len}(u_i)$ for $i=1,2$. For all sufficiently small $s>0$, uniformly for $c\in[1/20,1/5]$,
\begin{align}
 \|\Delta Z\|_{L^\infty(I_s)}
 &\le|\Delta H|+C(s^2|\Delta H|+s|\Delta \kappa|),\label{eq:tree-comparison}\\
 \Delta J&\ge-C_{H_*}(s^2\Delta H+s|\Delta \kappa|)
 \quad\text{if }H_2\ge H_1\ge H_*>0,\label{eq:tree-onesided}
\end{align}
where $C$ is independent of $H_*$ and $C_{H_*}$ depends only on $H_*$.
\end{lemma}

\begin{proof}
For $z=(\Delta Z-|\Delta H|)_+$, on each edge we have
$z'=\mathbf1_{\{\Delta Z>|\Delta H|\}}(\Delta Z)'$ almost everywhere. Hence
\[
 D_y(\Delta Z,z)=D_y(z)\le D_y(\Delta Z)<\infty .
\]
Since $z(c)=0$ and $0\le z\le Z_2$,
\[
 Z_2-z\ge0,\qquad Z_1+z\ge0,\qquad (Z_2-z)(c)=H_2,\qquad (Z_1+z)(c)=H_1 .
\]
Using $\Delta Z=|\Delta H|+z$ on $\{z>0\}$ and adding
\eqref{eq:tree-scaled-vi}
for $(Z,V)=(Z_2,Z_2-z)$ and $(Z,V)=(Z_1,Z_1+z)$, we obtain
\[
 \begin{aligned}
 D_y(z)&\le\int_{I_s}
 \big(k(u_1)^2(1-s^2Z_1)-k(u_2)^2(1-s^2Z_2)\big)z\,\mathrm dl_y\\
 &\le C(s|\Delta \kappa|+s^2|\Delta H|)\int_{I_s}z\,\mathrm dl_y
      +k(u_2)^2s^2\int_{I_s}z^2\,\mathrm dl_y ,
 \end{aligned}
\]
since $k(u_1)-k(u_2)=s\Delta \kappa$. As $z(c)=0$ and $w\ge1$, the Cauchy--Schwarz inequality on the unique arc $[c,y]$ in $I_s$ gives
\[
 \begin{aligned}
 |z(y)|^2&\le |[c,y]|\int_{[c,y]}w(sx)|z'(x)|^2\,\mathrm dl_x
 \le |I_s|D_y(z)\qquad\forall\,y\in I_s,\\
 \int_{I_s}z^2\,\mathrm dl_y&\le |I_s|^2D_y(z).
 \end{aligned}
\]
Since $|\kappa_2|\le M$ and $c\le1/5$, for all sufficiently small $s>0$ we have
\[
 k(u_2)^2s^2|I_s|^2\le(\pi+Ms)^2s^2\left(\frac15+\frac{s^3}{1-s^4}\right)^2\le\frac12 .
\]
Hence
\[
 \frac{\|z\|_\infty^2}{2|I_s|}\le\frac12D_y(z)
 \le C(s|\Delta \kappa|+s^2|\Delta H|)|I_s|\|z\|_\infty .
\]
If $\|z\|_\infty>0$, division by $\|z\|_\infty$ gives $\|z\|_\infty\le C(s|\Delta \kappa|+s^2|\Delta H|)$, which also holds for $z=0$. Interchanging $Z_1$ and $Z_2$, we obtain
\[
 \|(\pm \Delta Z-|\Delta H|)_+\|_\infty\le C(s|\Delta \kappa|+s^2|\Delta H|)
\]
for both signs. This proves \eqref{eq:tree-comparison}.

Suppose $H_2\ge H_1\ge H_*>0$. By \eqref{eq:tree-scaled-bound}, fix $C_0\ge1$
independent of $s,c,u_1,u_2$ such that $D_y(Z_i)\le C_0$ for $i=1,2$.
Then $|Z_i(y)-H_i|^2\le C_0(c-y)$ for $0\le y\le c$.
Taking $\lambda=\min\{1/120,H_*^2/(4C_0)\}$ gives
\[
 Z_i(y)\ge H_i-\sqrt{C_0\lambda}\ge H_*/2\qquad\forall\,i\in\{1,2\},\ \forall\,c-\lambda\le y\le c.
\]
Since $cr^m\le cr<c-\lambda$ for every $m\ge1$, subtracting
\eqref{eq:tree-scaled-ode} for $Z_1$ from that for $Z_2$, we obtain
\[
 4(\Delta Z)''=(k(u_2)^2-k(u_1)^2)(1-s^2Z_1)-s^2k(u_2)^2\Delta Z
 \quad\text{on }(c-\lambda,c).
\]
Since $0\le s^2 Z_1\le1$, \eqref{eq:tree-comparison} yields
\[
 \sup_{c-\lambda<y<c}|4(\Delta Z)''(y)|
 \le |k(u_2)^2-k(u_1)^2|+s^2k(u_2)^2\|\Delta Z\|_\infty
 \le C(s|\Delta \kappa|+s^2\Delta H).
\]
By \eqref{eq:tree-comparison}, $\Delta H-\Delta Z(c-\lambda)\ge -C(s|\Delta \kappa|+s^2\Delta H)$. Since $\Delta Z(c)=\Delta H$ and $4(\Delta Z)'(c-)=\Delta J$, integration by parts gives
\[
 \begin{aligned}
 \frac{\lambda}4\Delta J
 &=\Delta H-\Delta Z(c-\lambda)+\int_{c-\lambda}^c(y-c+\lambda)(\Delta Z)''(y)\,dy\\
 &\ge \Delta H-\Delta Z(c-\lambda)-\frac{\lambda^2}2\sup_{c-\lambda<y<c}|(\Delta Z)''(y)|\\
 &\ge-C(s|\Delta \kappa|+s^2\Delta H).
 \end{aligned}
\]
Multiplying by $4/\lambda$ gives \eqref{eq:tree-onesided}. This completes the proof.
\end{proof}

To prove the uniqueness of $u\in\mathcal M_Y$ subject to $u\ge0$,
$\max_{P_0}u=\max_Yu$ and $2B_{\rm len}(u)=3A_{\rm len}(u)$, we use
\eqref{eq:tree-flux} and \eqref{eq:tree-balance} to compare
$T,\kappa$ and $J$ for two such functions.

\begin{lemma}\label{lem:tree-pair}
For all sufficiently small $s>0$, uniformly for $c\in[1/20,1/5]$,
every nonnegative $u\in\mathcal M_Y$ with $\max_{P_0}u=\max_Yu$ and
$2B_{\rm len}(u)=3A_{\rm len}(u)$ satisfies
\begin{equation}\label{eq:tree-pair}
 |\pi\kappa-2\pi T-J|+|\kappa^2-T^2-b|\le Cs .
\end{equation}
For any two such functions $u_1,u_2$ on $Y_{s,c}$,
\begin{equation}\label{eq:tree-remainders}
 \begin{aligned}
 |\pi\Delta\kappa-2\pi\Delta T-\Delta J|
 &\le Cs(|\Delta T|+|\Delta\kappa|),\\
 |(\kappa_1+\kappa_2)\Delta\kappa-(T_1+T_2)\Delta T|
 &\le Cs(|\Delta T|+|\Delta\kappa|).
 \end{aligned}
\end{equation}
\end{lemma}

\begin{proof}
Substituting $h=s^2T^2/2$ and $k=\pi-s\kappa$ into \eqref{eq:tree-phi}
and \eqref{eq:tree-j}, we consider
\[
 \widehat j(s,T,\kappa)=j(s,s^2T^2/2,\pi-s\kappa).
\]
Since $\phi(1)=-1$ at $s=0$, we may choose $s_0>0$ depending only on $M$ so that
$s_0 M<1$, $\pi-s_0M>0$ and $|\phi(1)|\ge1/2$ throughout
$[-s_0,s_0]\times[0,M]\times[-M,M]$. Thus $P$ and $\widehat j$ are
smooth on a neighborhood of this set. With $T,\kappa$ fixed, we have
$h'(0)=q'(0)=0$ and $k'(0)=-\kappa$. Since $j(0,h,k)=-(1-h)k\tan k$,
\[
 \widehat j(0,T,\kappa)=0,\qquad
 \partial_s\widehat j(0,T,\kappa)=-\kappa\left.\frac{d}{dk}(-k\tan k)\right|_{k=\pi}=\pi \kappa .
\]
Taylor's formula gives
\[
 \frac js-\pi \kappa
 =s\int_0^1(1-v)\partial_s^2\widehat j(vs,T,\kappa)\,dv .
\]
Thus $j/s$ extends smoothly to $s=0$ with value $\pi\kappa$. Since
$k=\pi$, $P=1$ and $\alpha=\pi/2$ at $s=0$, applying the mean value
theorem in $s$ before and after differentiation in $T$ and $\kappa$ gives
\begin{equation}\label{eq:tree-smooth}
 \begin{aligned}
 &\left\|\frac js-\pi\kappa\right\|_{C^1}
 +\left\|2kT\sqrt{1-s^2T^2/4}-2\pi T\right\|_{C^1}\\
 &\quad+\left\|\left(\frac j{sk}\right)^2-\kappa^2\right\|_{C^1}
 +\left\|P^2\sin^2\alpha-1\right\|_{C^1}\le C_M s ,
 \end{aligned}
\end{equation}
where the $C^1$ norms are taken on $[0,M]\times[-M,M]$ in the variables
$(T,\kappa)$ and $C_M$ depends only on $M$ and may be enlarged below. Dividing \eqref{eq:tree-flux} by $s$, we obtain
\[
 \pi\kappa-2\pi T-J
 =2kT\sqrt{1-s^2T^2/4}-2\pi T-\left(\frac js-\pi\kappa\right).
\]
By \eqref{eq:tree-smooth} and the mean value theorem on the segment
joining $(T_1,\kappa_1)$ and $(T_2,\kappa_2)$,
\[
 |\pi\kappa-2\pi T-J|\le Cs,\qquad
 |\pi\Delta\kappa-2\pi\Delta T-\Delta J|\le Cs(|\Delta T|+|\Delta\kappa|).
\]

Dividing \eqref{eq:tree-balance} by $s^2$ and using $u(sy)=s^2Z(y)$
on $I$ and \eqref{eq:tree-outer} on $[d,\infty)$, we obtain
\begin{equation}\label{eq:tree-balance-scaled}
 \begin{aligned}
 &\kappa^2-T^2-b+s\int_{I_s}(2s^2Z^2-3Z)\,\mathrm dl_y\\
 &=\kappa^2-\left(\frac j{sk}\right)^2+b(P^2\sin^2\alpha-1)
 -\frac{s^2T^4}4-\frac{jT^2}{2k^2}\\
 &\quad-\frac1{s^2}\int_0^\ell(2u(d+x)^2-3u(d+x))\,dx .
 \end{aligned}
\end{equation}
Since $0\le Z\le M^2/2$ and $|I_s|\le C$, we have
$s\int_{I_s}|2s^2Z^2-3Z|\,\mathrm dl_y\le Cs$. By \eqref{eq:tree-comparison} and
$|\Delta H|=(T_1+T_2)|\Delta T|/2\le M|\Delta T|$,
\begin{equation}\label{eq:tree-z-integral}
 \begin{aligned}
 s\left|\int_{I_s}\big(2s^2(Z_1+Z_2)-3\big)\Delta Z\,\mathrm dl_y\right|
 &\le Cs |I_s|\|\Delta Z\|_\infty\\
 &\le Cs(|\Delta T|+s|\Delta \kappa|).
 \end{aligned}
\end{equation}
By \eqref{eq:tree-outer}, taking $z=k(\ell-x)/2$ for $0\le x\le\ell$
and setting $\theta=k\ell/2=2\arcsin(sT/2)$, we obtain
\[
 \frac1{s^2}\int_0^\ell(2u(d+x)^2-3u(d+x))\,dx
 =\frac2{ks^2}\int_0^\theta
 \big(2(1-\cos z)^2-3(1-\cos z)\big)\,dz .
\]
Since $2(1-\cos z)^2-3(1-\cos z)=\cos(2z)-\cos z$ and $1-\cos\theta=h=s^2T^2/2$, we obtain
\begin{equation}\label{eq:tree-spine-integral}
 \begin{aligned}
 \frac1{s^2}\int_0^\ell(2u(d+x)^2-3u(d+x))\,dx
 &=\frac2{ks^2}\left(\frac{\sin(2\theta)}2-\sin\theta\right)\\
 &=-\frac{T^2}{k}\sin\theta
 =-\frac{sT^3}{k}\sqrt{1-\frac{s^2T^2}4}.
 \end{aligned}
\end{equation}
Since $k=\pi-s\kappa$ and $j/s$ extends smoothly to $s=0$, we have
\begin{equation}\label{eq:tree-extra-c1}
 \left\|\frac{s^2T^4}4+\frac{jT^2}{2k^2}
 -\frac{sT^3}{k}\sqrt{1-\frac{s^2T^2}4}\right\|_{C^1}\le C_M s .
\end{equation}
Substituting \eqref{eq:tree-spine-integral} into \eqref{eq:tree-balance-scaled}
and using \eqref{eq:tree-smooth} and \eqref{eq:tree-extra-c1}, we obtain
\[
 |\kappa^2-T^2-b|\le Cs+s|I_s|\big(2s^2\|Z\|_\infty^2+3\|Z\|_\infty\big)
 \le Cs ,
\]
which proves \eqref{eq:tree-pair}. For fixed $s$, subtracting
\eqref{eq:tree-balance-scaled} for $u_1$ from that for $u_2$ and using
\eqref{eq:tree-spine-integral}, we obtain by \eqref{eq:tree-smooth}, \eqref{eq:tree-extra-c1}
and the mean value theorem in $(T,\kappa)$
\[
 \begin{aligned}
 &\left|(\kappa_1+\kappa_2)\Delta\kappa-(T_1+T_2)\Delta T
 +s\int_{I_s}\big(2s^2(Z_1+Z_2)-3\big)\Delta Z\,\mathrm dl_y\right|\\
 &\le Cs(|\Delta T|+|\Delta\kappa|).
 \end{aligned}
\]
Hence, by the triangle inequality and \eqref{eq:tree-z-integral}, we obtain
\[
 |(\kappa_1+\kappa_2)\Delta\kappa-(T_1+T_2)\Delta T|
 \le Cs(|\Delta T|+|\Delta\kappa|),
\]
which proves \eqref{eq:tree-remainders}.
This completes the proof.
\end{proof}

\subsection{The extremal function with maximum on \texorpdfstring{$P_0$}{P0} and the choice of \texorpdfstring{$c$}{c}}

In this subsection, we first prove that, for all sufficiently small $s>0$
and every $c\in[1/20,1/5]$, there is a unique nonnegative
$u\in\mathcal M_Y$ with $\max_{P_0}u=\max_Yu$ and
$2B_{\rm len}(u)=3A_{\rm len}(u)$. For this purpose, we prove that
$H=T^2/2\ge b/120$ and apply \eqref{eq:tree-onesided} of
Lemma~\ref{lem:tree-compare} with $H_*=b/120$.
We then use $Z(0)>0$ for $c=1/20$ and $Z=0$ on $[0,cr]$ for $c=1/5$ to choose
$c$ so that $u(0)=0$ and $u(x)>0$ for $0<x\le d$ on the spine.

\begin{lemma}\label{lem:tree-ends}
For all sufficiently small $s>0$, uniformly for $c\in[1/20,1/5]$, every nonnegative $u\in\mathcal M_Y$
with $\max_{P_0}u=\max_Yu$ and $2B_{\rm len}(u)=3A_{\rm len}(u)$ satisfies
\[
 \kappa>T\ge\frac12\sqrt{\frac b{15}} .
\]
Moreover, $Z(0)>0$ for $c=1/20$, whereas $Z=0$ on $[0,cr]$ for $c=1/5$.
\end{lemma}

\begin{proof}
Since $0<T\le M$ and $|\kappa|\le M$, by \eqref{eq:tree-pair} in
Lemma~\ref{lem:tree-pair} we have $0\le J=4Z'(c-)\le\pi|\kappa|+Cs\le C$.
Along any sequence with $s\rightarrow0^+$ we may therefore pass to a
subsequence such that
\[
 c\rightarrow c_0,\qquad T\rightarrow T_0,\qquad \kappa\rightarrow \kappa_0,\qquad J\rightarrow J_0
 \qquad\text{as }s\rightarrow0^+ .
\]
Letting $s\rightarrow0^+$ along this subsequence in \eqref{eq:tree-pair}, we obtain
\begin{equation}\label{eq:tree-limits}
 \pi \kappa_0=2\pi T_0+J_0,\qquad \kappa_0^2=T_0^2+b .
\end{equation}
Since $(P_m/s)\cap[0,c]=\{cr^m\}\subset[0,cr]$ for $m\ge1$, we set
\[
 G_s=[0,cr]\cup\bigcup_{m\ge1}(P_m/s),\qquad
 |G_s|=cr+\frac r{s(1-r)}\le Cs^3 .
\]
Passing to a further subsequence, we distinguish two cases.

Suppose first that $Z(cr)>0$. Since $Z$ is nondecreasing on $[0,c]$, \eqref{eq:tree-scaled-ode} holds on $(cr,c)$. Set
\[
 \psi(y)=
 \begin{cases}
 1,&\text{if }y\in G_s,\\
 (c-y)/[c(1-r)],&\text{if }cr<y\le c .
 \end{cases}
\]
As $\psi(c)=0$ and $\psi\ge0$, we may take $V=Z+\psi$ in \eqref{eq:tree-scaled-vi}. Integrating by parts on $[cr,c]$ gives
\[
 0\le -4Z'(cr+)+k^2\int_{G_s}(1-s^2 Z)\,\mathrm dl_y .
\]
Thus $0\le4Z'(cr+)\le k^2|G_s|\le Cs^3$.
By \eqref{eq:tree-size} and \eqref{eq:tree-scaled-ode}, $|4Z''-\pi^2|\le Cs$ on $(cr,c)$. Integrating once and twice, respectively, yields
\[
 \begin{aligned}
 J&=4Z'(cr+)+\int_{cr}^c4Z''(y)\,dy,\\
 H&=Z(cr)+c(1-r)Z'(cr+)+\int_{cr}^c(c-y)Z''(y)\,dy .
 \end{aligned}
\]
Since $r=s^4$ and $|Z(cr)-Z(0)|\le\sqrt{cr\,D_y(Z)}\le Cs^2$ by \eqref{eq:tree-scaled-bound}, we obtain
\begin{equation}\label{eq:tree-end-positive}
 |J-\pi^2c|\le Cs,\qquad
 \left|H-Z(0)-\frac{\pi^2c^2}8\right|\le Cs .
\end{equation}
Since $H=T^2/2$ and $Z(0)\ge0$, passage to the limit gives $J_0=\pi^2c_0$ and $T_0^2/2\ge\pi^2c_0^2/8$. Thus $T_0\ge\pi c_0/2$, and \eqref{eq:tree-limits} gives
\[
 \kappa_0=2T_0+\pi c_0\le4T_0,\qquad
 b=(T_0+\pi c_0)(3T_0+\pi c_0)\ge\frac{15\pi^2c_0^2}4 .
\]
Hence $c_0\le c_*:=2\sqrt{b/15}/\pi$. If $Z(0)=0$ along the
subsequence, then $T_0=\pi c_0/2$ and $c_0=c_*$.

Suppose now that $Z(cr)=0$ and set $z_s=\max\{y\in[cr,c]:Z(y)=0\}$. Since $H>0$, we have $z_s<c$, and Lemma~\ref{lem:tree-equation} gives $Z'(z_s+)=0$ even if $z_s=cr$. By \eqref{eq:tree-scaled-ode},
\[
 J=\int_{z_s}^c4Z''(y)\,dy,\qquad
 H=\int_{z_s}^c(c-y)Z''(y)\,dy .
\]
Using $|4Z''-\pi^2|\le Cs$ on $(z_s,c)$, we obtain
\begin{equation}\label{eq:tree-end-zero}
 |J-\pi^2(c-z_s)|\le Cs,\qquad
 \left|H-\frac{\pi^2(c-z_s)^2}8\right|\le Cs .
\end{equation}
It follows that $c-z_s\rightarrow J_0/\pi^2$ as $s\rightarrow0^+$. Since $H=T^2/2$ and $0\le c-z_s\le c$,
\[
 \frac{T_0^2}2=\frac{J_0^2}{8\pi^2},\qquad
 J_0=2\pi T_0,\qquad 2T_0\le\pi c_0 .
\]
Substituting into \eqref{eq:tree-limits} gives
\[
 \kappa_0=4T_0,\qquad T_0=\sqrt{b/15},\qquad c_0\ge c_* .
\]

In both cases, $0\le \kappa_0\le4T_0$ and $\kappa_0^2=T_0^2+b$. Hence
\[
 b\le15T_0^2,\qquad \kappa_0>T_0\ge\sqrt{b/15}.
\]
If $\kappa\le T$ or $T<\tfrac12\sqrt{b/15}$ along a sequence with $s\rightarrow0^+$,
a subsequence would give $\kappa_0\le T_0$ or $T_0\le\tfrac12\sqrt{b/15}$,
contrary to $\kappa_0>T_0\ge\sqrt{b/15}$.

Finally, $1/20<c_*=2/(\pi\sqrt{30})<1/5$. If $c=1/20$ and $Z(0)=0$
along a sequence with $s\rightarrow0^+$, we may pass to a subsequence
on which either $Z(cr)=0$ or $Z(cr)>0$ for every index. Combining
\eqref{eq:tree-limits} with \eqref{eq:tree-end-zero} when $Z(cr)=0$
and with \eqref{eq:tree-end-positive} when $Z(cr)>0$, we obtain
\[
 Z(cr)=0\ \Longrightarrow\ 1/20=c_0\ge c_*,\qquad
 Z(cr)>0\ \Longrightarrow\ 1/20=c_0=c_*,
\]
a contradiction in either case. If $c=1/5$ and $Z(cr)>0$ along a sequence
with $s\rightarrow0^+$, then \eqref{eq:tree-limits} and
\eqref{eq:tree-end-positive} give $1/5=c_0\le c_*$, again a contradiction.
Thus for all sufficiently small $s>0$, $Z(0)>0$ when $c=1/20$, whereas
$0\le Z(y)\le Z(cr)=0$ for $0\le y\le cr$ when $c=1/5$.
This completes the proof.
\end{proof}

\pagebreak[3]
By Lemma~\ref{lem:tree-ends}, $H=T^2/2\ge b/120$.
We may therefore apply \eqref{eq:tree-onesided} with $H_*=b/120$
to prove that $T_1=T_2$ and $\kappa_1=\kappa_2$ for fixed $s,c$.

\begin{lemma}\label{lem:tree-unique}
For all sufficiently small $s>0$, uniformly for $c\in[1/20,1/5]$, there is a unique nonnegative
extremal function $U_{s,c}$ with maximum on $P_0$ and
$2B_{\rm len}(U_{s,c})=3A_{\rm len}(U_{s,c})$. Moreover,
\begin{equation}\label{eq:tree-all}
 \mathcal M_Y=\{t\,U_{s,c}\circ R^m:
                t\in\mathbb R\setminus\{0\},\ m\in\mathbb Z\}.
\end{equation}
\end{lemma}

\begin{proof}
The existence of such a function $U_{s,c}$ follows from Theorem~\ref{thm:attain} and Lemma~\ref{lem:tree-max}.
Let $u_1,u_2$ be two nonnegative extremal functions satisfying
$\max_{P_0}u_i=\max_Yu_i$ and $2B_{\rm len}(u_i)=3A_{\rm len}(u_i)$.
Interchanging the indices if necessary, assume $\Delta T\ge0$. By
\eqref{eq:tree-remainders} and $\kappa_i>T_i>0$ from Lemma~\ref{lem:tree-ends},
we obtain
\[
 (\kappa_1+\kappa_2-Cs)|\Delta \kappa|\le(T_1+T_2+Cs)\Delta T .
\]
By Lemma~\ref{lem:tree-ends}, $\kappa_i>T_i\ge\sqrt{b/15}/2$. For small $s>0$ we have $\kappa_1+\kappa_2-Cs\ge\sqrt{b/15}/2$, so
\[
 \frac{T_1+T_2+Cs}{\kappa_1+\kappa_2-Cs}
 \le1+\frac{2Cs}{\kappa_1+\kappa_2-Cs}\le1+Cs .
\]
Consequently,
\[
 |\Delta\kappa|\le(1+Cs)\Delta T .
\]
Since $H_2\ge H_1\ge b/120$ and $\Delta H=(T_1+T_2)\Delta T/2\le M\Delta T$, \eqref{eq:tree-onesided} gives
\[
 \Delta J\ge-C_{b/120}(s^2\Delta H+s|\Delta \kappa|)\ge-Cs\Delta T .
\]
Using \eqref{eq:tree-remainders} and $|\Delta\kappa|\le(1+Cs)\Delta T$,
we obtain
\[
 (2\pi-Cs)\Delta T\le\pi\Delta\kappa\le\pi(1+Cs)\Delta T .
\]
It follows that $\pi\Delta T\le C_0s\Delta T$ for some $C_0>0$ independent
of $s,c,u_1,u_2$. Choose $s_0\in(0,\pi/C_0)$ sufficiently small. Then
\[
0\le(\pi-C_0s)\Delta T\le0\qquad\forall\,0<s<s_0.
\]
Hence $\Delta T=\Delta\kappa=0$, so
$u_1(d)=s^2T_1^2/2=s^2T_2^2/2=u_2(d)$ and $k(u_1)=k(u_2)$.
By \eqref{eq:tree-comparison},
\eqref{eq:tree-phi}, \eqref{eq:tree-j} and \eqref{eq:tree-outer},
we obtain
\[
 \|\Delta Z\|_\infty=0,\qquad u_1|_{P_0}=u_2|_{P_0},\qquad
 \ell_1=\ell_2,\quad u_1=u_2\ \text{on }Y\setminus(I\cup P_0).
\]
Since $\Delta Z=0$ also gives $u_1|_I=u_2|_I$, we have $u_1=u_2$ on $Y$.

For $f\in\mathcal M_Y$, by Theorem~\ref{thm:attain} and
Lemma~\ref{lem:tree-max}, there exist $t\ne0$ and $m\in\mathbb Z$ such that
\[
 t f\circ R^m=U_{s,c},\qquad f=t^{-1}U_{s,c}\circ R^{-m}.
\]
Conversely, by \eqref{eq:tree-scale},
\[
 Q(tU_{s,c}\circ R^m)=Q(U_{s,c})=C^*(Y)
 \quad\forall\,t\ne0,\quad\forall\,m\in\mathbb Z,
\]
which proves \eqref{eq:tree-all}.
This completes the proof.
\end{proof}

Fix $s>0$ sufficiently small. We first prove that $U_{s,c}$ depends continuously on $c$ after identifying the trees. In particular, if $U_{s,c}(0)>0$, then $U_{s,c'}(0)>0$ for $c'$ close to $c$. To show that
\[
 U_{s,c}=0\ \text{on }[0,x]\ \text{for some }0<x<d
\]
also persists under small changes of $c$, we need a lower bound for $Z(y)$ when $Z>0$ on $(0,y]$.

\begin{lemma}\label{lem:tree-contact}
For every sufficiently small $s>0$ there exists $c\in(1/20,1/5)$ such that on the spine
\[
 U_{s,c}(0)=0,\qquad U_{s,c}(x)>0\quad\forall\,0<x\le d.
\]
\end{lemma}

\begin{proof}
Fix $s>0$ sufficiently small and let $c^{(i)}\rightarrow c$ in
$[1/20,1/5]$ as $i\rightarrow\infty$. For $\tau_i=c^{(i)}/c$, define
$\Phi_i:Y_{s,c}\to Y_{s,c^{(i)}}$ by
\[
 \Phi_i(x)=\tau_i x\quad\text{on the spine},\qquad
 t(\Phi_i(x))=t(x)\quad\text{for }x\in P_m,\quad m\in\mathbb Z,
\]
where each segment is mapped onto the segment with the same index.
At $t=r^m$ we have $\tau_i csr^m=c^{(i)}sr^m$. By Lemma~\ref{lem:tree-space},
$f\mapsto f_i=f\circ\Phi_i^{-1}$ maps $\mathcal U_{Y_{s,c}}$ bijectively
onto $\mathcal U_{Y_{s,c^{(i)}}}$, with inverse given by composition
with $\Phi_i$. Changing variables on the spine, we obtain
\[
 \begin{aligned}
 A_{\rm len}(f_i)-A_{\rm len}(f)&=(\tau_i-1)\int_0^\infty|f|\,dx,\\
 B_{\rm len}(f_i)-B_{\rm len}(f)&=(\tau_i-1)\int_0^\infty f^2\,dx,\\
 D(f_i)-D(f)&=4(\tau_i^{-1}-1)\int_0^\infty|f'|^2\,dx .
 \end{aligned}
\]
Set $\gamma_i=\max\{\tau_i,\tau_i^{-1}\}$. Since $L=1+(1-s^4)^{-1}$ is independent of $c$,
\[
 \left\{\frac{A_{\rm len}(f_i)}{A_{\rm len}(f)},\frac{B_{\rm len}(f_i)}{B_{\rm len}(f)},\frac{D(f_i)}{D(f)}\right\}
 \subset[\gamma_i^{-1},\gamma_i].
\]
Consequently, \eqref{eq:tree-scale} yields
\begin{equation}\label{eq:tree-q-change}
 \gamma_i^{-8}\le\frac{Q(f_i)}{Q(f)}
 =\left(\frac{B_{\rm len}(f_i)}{B_{\rm len}(f)}\right)^3\frac{D(f)}{D(f_i)}
 \left(\frac{A_{\rm len}(f)}{A_{\rm len}(f_i)}\right)^4\le\gamma_i^{3+1+4}=\gamma_i^8 .
\end{equation}
Multiplying by $Q(f)>0$ and using the bijectivity of $f\mapsto f_i$, we obtain
\[
 \gamma_i^{-8}C^*(Y_{s,c})\le
 \sup_{f\in\mathcal U_{Y_{s,c}}}Q(f_i)
 =C^*(Y_{s,c^{(i)}})\le\gamma_i^8 C^*(Y_{s,c}).
\]
Since $\gamma_i\to1$, it follows that $C^*(Y_{s,c^{(i)}})\to C^*(Y_{s,c})$
as $i\to\infty$.

Set $v_i=U_{s,c^{(i)}}\circ\Phi_i$. Denoting by $\ell_i$ the length in
\eqref{eq:tree-outer} for $U_{s,c^{(i)}}$, we have
$\tau_i^{-1}(c^{(i)}s+\ell_i)=d+\tau_i^{-1}\ell_i\le d+4$.
Thus \eqref{eq:tree-limit} and \eqref{eq:tree-outer} give
\[
 1\le\max_Y v_i\le3,\qquad
 \operatorname{supp}v_i\subset[0,d+4]\cup\bigcup_{m\ge0}P_m .
\]

The set $[0,d+4]\cup\bigcup_{m\ge0}P_m$ is compact since $(1+d)r^m\rightarrow0$ as $m\rightarrow\infty$. By Lemma~\ref{lem:stop-cells}, we may choose $n$ depending on $s,c$ but independent of $i$ so that this set lies in the interior of $T_n$. Using $\gamma_i\le4$ and \eqref{eq:tree-limit}, we obtain
\begin{align*}
 A(v_i)&\le3\mu(T_n),\\
 D(v_i)&\le4D(U_{s,c^{(i)}})=\tfrac43 k(U_{s,c^{(i)}})^2 B_{\rm len}(U_{s,c^{(i)}})\\
 &\le\tfrac{16}3 k(U_{s,c^{(i)}})^2 B_{\rm len}(v_i)\le48k(U_{s,c^{(i)}})^2L\mu(T_n).
\end{align*}
Since $k(U_{s,c^{(i)}})\le\pi+Cs$ uniformly in $i$ by \eqref{eq:tree-size},
applying Lemma~\ref{lem:patch-compact} on $T_n\in\mathcal Q_{q_n}$
gives, along a subsequence,
\[
 v_i\rightarrow v\quad\text{in }C(T_n)\quad\text{as }i\rightarrow\infty,
 \qquad D_{T_n}(v)\le\liminf_{i\rightarrow\infty}D(v_i).
\]
Since $v\ge0$ and $v|_{Z_{T_n}}=0$, the zero extension satisfies
$v\in\FF$ and $D(v)=D_{T_n}(v)$ by Lemma~\ref{lem:patch-zero}.
For $p=1,2$, the change of length on the spine gives
\[
 \left|\int_Y v_i^p\,\mathrm dl-\int_{Y_{s,c^{(i)}}}U_{s,c^{(i)}}^p\,\mathrm dl\right|
 \le |1-\tau_i|\int_0^{d+4}v_i^p\,dx\rightarrow0
 \qquad\text{as }i\rightarrow\infty .
\]

Since $\mu(T_n)<\infty$ and $v_i\rightarrow v$ uniformly on $T_n$ as
$i\rightarrow\infty$, we obtain
\[
 2B_{\rm len}(v)-3A_{\rm len}(v)
 =\lim_{i\rightarrow\infty}\big(2B_{\rm len}(U_{s,c^{(i)}})
 -3A_{\rm len}(U_{s,c^{(i)}})\big)=0 .
\]
Moreover, by Lemma~\ref{lem:tree-equation},
\[
 v(p_0)=\lim_{i\rightarrow\infty}v_i(p_0)=\lim_{i\rightarrow\infty}\max_Yv_i=\max_Yv\ge1.
\]
Since $v\ne0$, Theorem~\ref{thm:nash} gives $D(v)>0$.
Taking $f=v_i$ and $f_i=U_{s,c^{(i)}}$ in \eqref{eq:tree-q-change}
and using $\gamma_i\to1$ as $i\to\infty$, we obtain
\[
 \gamma_i^{-8}C^*(Y_{s,c^{(i)}})\le Q(v_i)\le C^*(Y_{s,c}),\qquad
 \lim_{i\to\infty}Q(v_i)=C^*(Y_{s,c}).
\]
Hence, by $D(v)\le\liminf_{i\to\infty}D(v_i)$, we have
\[
 C^*(Y_{s,c})\ge Q(v)\ge\limsup_{i\rightarrow\infty}Q(v_i)=C^*(Y_{s,c}).
\]
Thus $v=U_{s,c}$ by Lemma~\ref{lem:tree-unique}. Every subsequence of $(v_i)$ has a further subsequence converging uniformly on $T_n$ to $U_{s,c}$. Since $v_i=U_{s,c}=0$ on $Y\setminus T_n$, we obtain
\begin{equation}\label{eq:tree-continuity}
 \|U_{s,c^{(i)}}\circ\Phi_i-U_{s,c}\|_\infty\rightarrow0
 \qquad\text{as }i\rightarrow\infty .
\end{equation}

Let $Z(y)=s^{-2}U_{s,c}(sy)$ for $y\in I_s$. On the spine we claim that
\begin{equation}\label{eq:tree-positive}
 0<y\le c,\quad Z>0\ \text{on }(0,y]
 \quad\Longrightarrow\quad Z(y)\ge\frac{\pi^2y^2}{64}.
\end{equation}
Fix $0<y\le c$ such that $Z>0$ on $(0,y]$. Since
$cr^m\rightarrow0$ as $m\rightarrow\infty$, we have
$\#\{m\ge1:y/2\le cr^m\le y\}<\infty$. Since $|\kappa|\le M$ and $0\le Z\le M^2/2$,
by Lemma~\ref{lem:tree-junction} and \eqref{eq:tree-scaled-ode}, we have
\[
 Z'(t)\ge0,\qquad 4Z''(t)\ge(\pi-Ms)^2(1-s^2M^2/2)\ge\pi^2/2
\]
for every $t\in(y/2,y)\setminus\{cr^m:m\ge1\}$, provided $sM\le1/2$.

For $x=cr^m\in(y/2,y)$, take a segment $e\subset P_m/s$ starting
at $x$ with $w(sz)=1$ for $z\in e^\circ$. By Lemma~\ref{lem:tree-junction}, $Z|_e\le Z(x)$.
With $t$ denoting the distance from $x$ along $e$, Lemma~\ref{lem:tree-equation} gives
\[
 \partial_e Z(x)=\lim_{t\rightarrow0^+}\frac{Z|_e(t)-Z(x)}{t}\le0,\qquad
 4(Z'(x+)-Z'(x-))=-\partial_e Z(x)\ge0.
\]
Hence, for $t\in(y/2,y)\setminus\{cr^m:m\ge1\}$,
\[
 \begin{aligned}
 Z'(t)&=Z'(y/2+)+\int_{y/2}^t Z''(z)\,dz
 +\sum_{\substack{m\ge1\\y/2<cr^m<t}}\big(Z'(cr^m+)-Z'(cr^m-)\big)\\
 &\ge\frac{\pi^2}8(t-y/2).
 \end{aligned}
\]
Integrating in $t$ from $y/2$ to $y$, we obtain
\[
 Z(y)\ge Z(y/2)+\frac{\pi^2}8\int_{y/2}^y(t-y/2)\,dt
 \ge\frac{\pi^2y^2}{64} .
\]

Set
\[
 \begin{aligned}
 \mathcal A&=\{c\in[1/20,1/5]: U_{s,c}(0)>0\},\\
 \mathcal B&=\{c\in[1/20,1/5]: U_{s,c}=0\ \text{on }[0,sx_0]\ \text{for some }x_0\in(0,c)\}.
 \end{aligned}
\]
Since $\Phi_i(0)=0$, \eqref{eq:tree-continuity} gives
$U_{s,c^{(i)}}(0)\rightarrow U_{s,c}(0)$ as $i\rightarrow\infty$, so
$\mathcal A$ is relatively open. For $c\in\mathcal B$, choose $0<y<x_0<c$
with $U_{s,c}=0$ on $[0,sx_0]$ and set
$Z_i(z)=s^{-2}U_{s,c^{(i)}}(sz)$ on $[0,c^{(i)}]$.
Since $s$ is fixed, by \eqref{eq:tree-continuity},
\[
 \lim_{i\rightarrow\infty}Z_i(\tau_i y)
 =s^{-2}U_{s,c}(sy)=0<\frac{\pi^2y^2}{64}
 =\lim_{i\rightarrow\infty}\frac{\pi^2(\tau_i y)^2}{64}.
\]
Thus $Z_i(\tau_i y)<\pi^2(\tau_i y)^2/64$ for all sufficiently large $i$.
Applying \eqref{eq:tree-positive} with $c^{(i)}$ and $\tau_i y$ in place of
$c$ and $y$, we obtain $Z_i(z_i)=0$ for some $0<z_i\le\tau_i y<c^{(i)}$.
By Lemma~\ref{lem:tree-junction},
\[
 0\le Z_i(z)\le Z_i(z_i)=0\qquad\forall\,0\le z\le z_i.
\]
Thus $c^{(i)}\in\mathcal B$ for all large $i$, so $\mathcal B$ is relatively open.

By Lemma~\ref{lem:tree-ends}, $1/20\in\mathcal A$ and $1/5\in\mathcal B$.
Since $\mathcal A$ and $\mathcal B$ are disjoint and relatively open,
connectedness of $[1/20,1/5]$ gives
\[
 (1/20,1/5)\setminus(\mathcal A\cup\mathcal B)\ne\varnothing .
\]
For $c\in(1/20,1/5)\setminus(\mathcal A\cup\mathcal B)$ we have
$U_{s,c}(0)=0$ since $c\notin\mathcal A$. If $U_{s,c}(x)=0$ for some
$0<x\le d$, then $U_{s,c}=0$ on $[0,x]$ by Lemma~\ref{lem:tree-junction},
contrary to $c\notin\mathcal B$. This completes the proof.
\end{proof}

\pagebreak[3]
We are now in a position to prove Theorem~\ref{thm:instability}.\par\nopagebreak
\begin{proof}[Proof of Theorem~\ref{thm:instability}]
Fix $s,c$ as in Lemma~\ref{lem:tree-contact} and set $U=U_{s,c}$.
Identify the vertices $d$ in two copies of $Y=Y_{s,c}$, keeping
both measures and forms unchanged. By Lemma~\ref{lem:tree-space},
the resulting space $X$ belongs to $\WW$ and $d_s=1$.

Taking $c_1=c_2=k_1=k_2=1$ in \eqref{eq:joined-best}, we obtain
$C^*(X)=C^*(Y)$, and \eqref{eq:one-copy} gives
\[
 v\in\mathcal M_X\quad\Longrightarrow\quad
 v=(f,0)\ \text{or}\ v=(0,f)
 \quad\text{for some }f\in\mathcal M_Y\text{ with }f(d)=0 .
\]
Conversely, if $f\in\mathcal M_Y$ and $f(d)=0$, then $(f,0),(0,f)\in\FF$
and $Q_X((f,0))=Q_X((0,f))=C^*(X)$.

Since $d+\ell<d/r$, Lemmas~\ref{lem:tree-junction} and~\ref{lem:tree-contact} give
\[
 U(dr^m)=0\quad\forall\,m<0,\qquad U(dr^m)>0\quad\forall\,m\ge0.
\]
For every $m\in\mathbb Z$,
\[
(U\circ R^{-m})(d)=U(dr^{-m})=0\quad\Longleftrightarrow\quad -m<0\quad\Longleftrightarrow\quad m\ge1.
\]
By \eqref{eq:tree-all},
\begin{equation}\label{eq:tree-joined}
 \mathcal M_X=\big\{(t\,U\circ R^{-m},0),(0,t\,U\circ R^{-m}):
             t\in\mathbb R\setminus\{0\},\ m=1,2,\ldots\big\}.
\end{equation}
For $m\ge1$, by $r(d+\ell)<d$ and $R^{-m}P_j=P_{j-m}$, we have
\[
 \begin{aligned}
 \operatorname{supp}(U\circ R^{-m})\cap[0,\infty)
 &\subseteq[0,r^m(d+\ell)]\subset[0,d),\\
 (U\circ R^{-m})|_{P_j}&=0\qquad\forall\,j<m .
 \end{aligned}
\]
Hence $\operatorname{supp}(U\circ R^{-m})\subseteq
I=[0,d]\cup\bigcup_{j\ge1}P_j$.

For $n\ge1$, take $f_n=U\circ R^n\in\mathcal M_Y$ and set
\[
 \eta_n=f_n(d)=U(dr^n),\quad W_n=(U-\eta_n)_+,\quad
 u_n=((f_n-\eta_n)_+,0)=(W_n\circ R^n,0).
\]
By Lemmas~\ref{lem:tree-equation}, \ref{lem:tree-junction} and~\ref{lem:tree-contact},
\[
 0<\eta_n\le U(d)<\max_YU,\qquad \eta_n\rightarrow U(0)=0\quad\text{as }n\rightarrow\infty .
\]
Since $R^nP_j=P_{n+j}$, Lemma~\ref{lem:tree-junction} gives
\[
 \begin{aligned}
 U(R^n x)&\le U(dr^n)=\eta_n &&\forall\,x\in[0,d],\\
 U(R^n x)&\le U(dr^{n+j})\le\eta_n &&\forall\,j\ge1,\ \forall\,x\in P_j.
 \end{aligned}
\]

Thus $(W_n\circ R^n)|_I=0$ and in particular $(W_n\circ R^n)(d)=0$.
By Lemma~\ref{lem:tree-space} and \eqref{eq:tree-scale},
\[
 0\le W_n\le U,\qquad D_Y(W_n)\le D_Y(U),\qquad
 A_X(u_n)=r^{-n}A_Y(W_n)<\infty .
\]
Since $\eta_n<\max_Y U$, we have $0\ne u_n\in\FF\cap L^1(X,\mu)$.

For $v=(v_1,v_2)\in\mathcal M_X$, \eqref{eq:tree-joined} gives
$\operatorname{supp}v_1\subset I$, so $u_n|_{\operatorname{supp}v}=0$.
On the edges of $Y$ we have
\[
 (W_n\circ R^n)'=0\ \text{a.e. on }I,\qquad v_1'=0\ \text{a.e. on }Y\setminus I .
\]
By \eqref{eq:tree-form},
\[
 D_X(u_n,v)=\int_Y w(W_n\circ R^n)'v_1'\,\mathrm dl=0,\qquad
 D_X(u_n-v)=D_X(u_n)+D_X(v).
\]
For fixed $v\in\mathcal M_X$ we have $tv\in\mathcal M_X$ for all
$t>0$ and $D_X(tv)=t^2D_X(v)\rightarrow0$ as $t\rightarrow0^+$. It follows that
\[
 d_X(u_n)^2=1+\frac{\inf_{v\in\mathcal M_X}D_X(v)}{D_X(u_n)}=1
 \qquad\forall\,n\ge1.
\]
Since $0\le W_n\le U$ and $W_n\rightarrow U$ pointwise on $Y$ as
$n\rightarrow\infty$, by Lebesgue's dominated convergence theorem
we have
\[
 A_Y(W_n)\rightarrow A_Y(U),\qquad B_Y(W_n)\rightarrow B_Y(U)
 \qquad\text{as }n\rightarrow\infty .
\]
By $0<D_Y(W_n)\le D_Y(U)$, \eqref{eq:nash-q} and \eqref{eq:tree-scale},
we obtain
\[
 \frac{B_Y(W_n)^3}{D_Y(U)A_Y(W_n)^4}
 \le Q_Y(W_n)=Q_X(u_n)\le C^*(X)=Q_Y(U).
\]
Hence $\delta_X(u_n)=1-Q_X(u_n)/C^*(X)\rightarrow0$ as
$n\rightarrow\infty$, whereas $d_X(u_n)=1$ for every $n\ge1$.

Suppose that $\delta_X(u)\ge\omega(d_X(u))$ for all $u\in\mathcal U_X$. Since $d_X(u_n)=1$,
\[
0\le\omega(1)\le\delta_X(u_n)\rightarrow0\qquad\text{as }n\rightarrow\infty .
\]
Hence $\omega(1)=0$, which excludes $\omega(t)=ct^\alpha$ for $c,\alpha>0$.
This completes the proof.
\end{proof}

\section{Applications to unbounded fractals}\label{sec:examples}

In this section, we apply Theorems~\ref{thm:nash}--\ref{thm:stability}
to the two-sided infinite Sierpi\'nski gasket $X_G$ and the unbounded
Vicsek set $X_V$. To this end, we first verify
\eqref{ass:cells}--\eqref{ass:periods} and then identify the measures
and Dirichlet forms on $X_G$ and $X_V$.

For the two-sided gasket, let $p_3=0$ and
$F_G^{(0)}=\{p_1,p_2,p_3\}$ with $|p_i-p_j|=1$ for $i\ne j$.
Since $K_G\cap(-K_G)=\{0\}$, we take
\[
 K_0=K_G\cup(-K_G),\qquad F_0^{(0)}=F_G^{(0)}\cup(-F_G^{(0)}),\qquad F_G^{(0)}\cap(-F_G^{(0)})=\{0\}.
\]
To decompose $K_0$, we use $x\mapsto x/2$ on $K_0$ and
$x\mapsto\pm(x+p_i)/2$ on $K_G$ for $i=1,2$, while on $K_G$
itself we use $\phi_i(x)=(x+p_i)/2$ for $1\le i\le3$.
Given $z:F_G^{(0)}\to\mathbb R$, set $z_i=z(p_i)$ and
\[
 \EE_G^{(0)}(z)=\sum_{1\le i<j\le3}(z_i-z_j)^2 .
\]
Defining $\EE_{-G}^{(0)}$ on $-F_G^{(0)}$ by reflection, we set
\[
 \EE_0^{(0)}(z)=\EE_G^{(0)}(z|_{F_G^{(0)}})+\EE_{-G}^{(0)}(z|_{-F_G^{(0)}}).
\]

To verify \eqref{ass:forms} on $K_G$, let $v:F_G^{(1)}\to\mathbb R$
with $v|_{F_G^{(0)}}=z$ and set
\[
 v_{ij}=v_{ji}=v\left(\frac{p_i+p_j}{2}\right),\qquad
 v_{ii}=v(p_i)=z_i\qquad\forall\,1\le i,j\le3 .
\]
Since $v(\phi_\nu(p_i))=v_{\nu i}$, we have
\[
 \sum_{\nu=1}^3\EE_G^{(0)}\big((v\circ\phi_\nu)|_{F_G^{(0)}}\big)
 =\sum_{\nu=1}^3\sum_{1\le i<j\le3}(v_{\nu i}-v_{\nu j})^2 .
\]
For $\{i,j,k\}=\{1,2,3\}$, let $v_{ii}^*=z_i$ and $v_{ij}^*=(2z_i+2z_j+z_k)/5$. Then
\[
4v_{ij}^*=z_i+z_j+v_{ik}^*+v_{jk}^*,\qquad
 \sum_{\nu=1}^3z_\nu\sum_{j\ne\nu}(z_\nu-v_{\nu j}^*)
 =\frac35\EE_G^{(0)}(z).
\]
By expanding the squares and using the Cauchy--Schwarz inequality,
\[
 \begin{aligned}
 \sum_{\nu=1}^3\sum_{i<j}(v_{\nu i}-v_{\nu j})^2
 &=\frac35\EE_G^{(0)}(z)+5\sum_{i<j}(v_{ij}-v_{ij}^*)^2
 -\left(\sum_{i<j}(v_{ij}-v_{ij}^*)\right)^2\\
 &\ge\frac35\EE_G^{(0)}(z)+2\sum_{i<j}(v_{ij}-v_{ij}^*)^2 .
 \end{aligned}
\]
Hence the minimum is $\frac35\EE_G^{(0)}(z)$, attained precisely when
$v_{ij}=v_{ij}^*$ for $1\le i<j\le3$.
On $K_0$, let $v:F_0^{(1)}\to\mathbb R$ satisfy $v|_{F_0^{(0)}}=z$. Since $K_G\cap(-K_G)=\{0\}$
and $v(0)=z(0)$, minimizing separately on $K_G$ and $-K_G$ gives
\[
 \begin{aligned}
 \min_{v|_{F_0^{(0)}}=z}
 \sum_{t\in\{0,G\}}\sum_{e\in E_{0t}}\EE_t^{(0)}\big((v\circ\phi_e)|_{F_t^{(0)}}\big)
 &=\frac35\EE_G^{(0)}(z|_{F_G^{(0)}})
 +\frac35\EE_{-G}^{(0)}(z|_{-F_G^{(0)}})\\
 &=\frac35\EE_0^{(0)}(z).
 \end{aligned}
\]
Take
\[
 \rho_e=5/3,\qquad S=\frac{\log3}{\log(5/3)},\qquad m_0=1,\qquad m_G=1/2 .
\]
Since $(5/3)^{-S}=1/3$, the identities
\[
 \frac13\left(1+4\cdot\frac12\right)=1,\qquad
 3\cdot\frac13\cdot\frac12=\frac12
\]
give \eqref{ass:forms} for the masses of $K_0$ and $K_G$, respectively.

For the Vicsek set, take $K_0=K_V$ with the geodesic distance $d$ of
\cite[Section~2.2]{bc} and denote its center and four corners by $o=0$
and $v_1,\ldots,v_4$, respectively. With $d(o,v_i)=1$ for each $i$, set
\[
 F_0^{(0)}=F_V^{(0)}=\{o,v_1,v_2,v_3,v_4\},\qquad
 \EE_0^{(0)}(z)=\EE_V^{(0)}(z)=\sum_{i=1}^4(z_{v_i}-z_o)^2 .
\]
For $p\in F_V^{(0)}$, let $\phi_p(x)=p+(x-p)/3$, so that
$K_V=\bigcup_{p\in F_V^{(0)}}\phi_p(K_V)$.
To prove that $(K_V,d)$ is compact, fix $x\in K_V$ and choose
$a_1,a_2,\ldots\in F_V^{(0)}$ such that
$x\in K_{a_1\cdots a_j}$ for every $j\ge1$. Set $z_j=\phi_{a_1\cdots a_j}(o)$
and join $z_j$ to $z_{j+1}$ along a diagonal. Since the part of this path
starting at $z_k$ lies in $K_{a_1\cdots a_k}$ and the Euclidean diameters
of these cells tend to zero, the path extends continuously to $x$. Hence
\[
 d(z_k,x)\le\sum_{j=k}^\infty |z_j-z_{j+1}|
 \le\sum_{j=k}^{\infty}2\cdot3^{-j-1}=3^{-k}.
\]
Let $x_n,x\in K_V$ with $|x_n-x|\rightarrow0$ as $n\rightarrow\infty$.
For fixed $k$, since $\bigcup_{|w|=k,\,x\notin K_w}K_w$ is closed in the
Euclidean metric and does not contain $x$, we have
$x_n\notin\bigcup_{|w|=k,\,x\notin K_w}K_w$ for all sufficiently large $n$.
Thus any word $w_n$ of length $k$ with $x_n\in K_{w_n}$ also satisfies
$x\in K_{w_n}$. Choosing addresses of $x_n$ and $x$ starting with $w_n$, we obtain
\[
 d(x_n,x)\le d(x_n,\phi_{w_n}(o))+d(\phi_{w_n}(o),x)\le 2\cdot3^{-k}.
\]
Thus $\limsup_{n\to\infty}d(x_n,x)\le2\cdot3^{-k}$ for every $k\ge1$.
Letting $k\to\infty$, we obtain $d(x_n,x)\to0$ as $n\to\infty$.
Hence the Euclidean compactness of $K_V$ implies that $(K_V,d)$ is compact.
The paths from $z_k$ to $x$ also show that each $k$-cell is
connected. Since $(X_V,d)$ is a metric tree
\cite[Section~2.2]{bc}, the unique arc $[x,y]$ between $x,y\in K_V$
lies in $K_V$. The image $\phi_p([x,y])$ is the unique arc joining
$\phi_p(x)$ and $\phi_p(y)$. Taking lengths gives
\[
 d(\phi_p(x),\phi_p(y))=\tfrac13 d(x,y)
 \qquad\forall\,x,y\in K_V,\quad p\in F_V^{(0)}.
\]

To verify \eqref{ass:forms} on $K_V$, let $z:F_0^{(1)}\to\mathbb R$
and fix $z|_{F_V^{(0)}}$. Since
$\phi_o(v_i)=v_i/3=\phi_{v_i}(-v_i)$ and $\phi_{v_i}(o)=2v_i/3$,
the differences along $[o,v_i]$ are
\[
 h_{i,j}=z_{jv_i/3}-z_{(j-1)v_i/3}\qquad\forall\,1\le j\le3 .
\]
For $p\in F_V^{(0)}\setminus\{o,v_i,-v_i\}$, taking
$z_{\phi_{v_i}(p)}=z_{2v_i/3}$ gives
$3(z_{\phi_{v_i}(p)}-z_{2v_i/3})^2=0$.
Since $\sum_{j=1}^3 h_{i,j}=z_{v_i}-z_o$, the Cauchy--Schwarz
inequality gives
\[
 \min_{\sum_{j=1}^3 h_{i,j}=z_{v_i}-z_o}
 3\sum_{j=1}^3 h_{i,j}^2=(z_{v_i}-z_o)^2
\]
with equality when $h_{i,j}=(z_{v_i}-z_o)/3$ for $1\le j\le3$. Summing over $1\le i\le4$ gives \eqref{ass:forms} with
\[
 \rho_e=3,\qquad S=\frac{\log5}{\log3},\qquad m_V=m_0=1,\qquad 5\cdot3^{-S}=1 .
\]

To verify \eqref{ass:cells}, observe that on $K_G$ and $K_V$, respectively,
the nonempty intersections of distinct $1$-cells are given by
\[
 \phi_i(K_G)\cap\phi_j(K_G)=\{(p_i+p_j)/2\}\quad(i\ne j),\qquad
 \phi_o(K_V)\cap\phi_{v_i}(K_V)=\{v_i/3\}\quad(1\le i\le4).
\]
On $K_G\cup(-K_G)$, the $1$-cell $(K_G\cup(-K_G))/2$ contains $0$,
and $K_G\cap(-K_G)=\{0\}$. Thus the intersections on $-K_G$ are
the reflections of those on $K_G$, and each of the other four
$1$-cells meets $(K_G\cup(-K_G))/2$ at $p_i/2$ or $-p_i/2$ for $i=1,2$.
Taking $(r_0,\rho)=(2,5/3)$ on $X_G$ and $(r_0,\rho)=(3,3)$ on $X_V$,
we obtain
\[
 \max_{|w|=k}\diam K_w\le r_0^{-k}\max_t\diam K_t\rightarrow0
 \qquad\text{as }k\rightarrow\infty .
\]
For each $p\in F_t^{(0)}$, there is exactly one $e\in E_t^1$ with
$p\in K_e$. Indeed, on $X_G$, the pairs $(t,p)$ and
$(j,\phi_e^{-1}p)$ for $e\in E_{tj}$ in \eqref{ass:cells} are given by
\[
 (0,0)\longmapsto(0,0),\qquad
 (0,\pm p_i)\longmapsto(G,p_i)\quad(i=1,2),\qquad
 (G,p_i)\longmapsto(G,p_i)\quad(i=1,2,3).
\]
On $X_V$ we have $\phi_p^{-1}(p)=p$ for all $p\in F_V^{(0)}$.
This proves \eqref{ass:cells}. Since every cycle in \eqref{ass:periods}
has length one, $\rho_\sigma=\rho$ and we may take $L_z=\rho$ and
$k_{z,\sigma}=1$.

Choosing $\phi_{e_n}(x)=x/r_0$ at every step, we obtain
$T_n=r_0^nT_0$ and $q_n=\rho^{-n}$, where $T_0=K_G\cup(-K_G)$ on $X_G$
and $T_0=K_V$ on $X_V$. The $1$-cells of $T_1$ other than $T_0$ form a finite
union of compact sets disjoint from the origin. For the distance inherited from $\mathbb R^2$ on
$X_G$ and the geodesic distance on $X_V$,
$\operatorname{dist}(0,r_0^jx)=r_0^j\operatorname{dist}(0,x)$ for $x\in X$ and $j\ge0$.
Let $b>0$ be half the distance from the origin to this union. For $x\in X\setminus T_n$,
let $j>n$ be the least integer with $x\in T_j$. Then
\[
 r_0^{1-j}x\in T_1\setminus T_0,\qquad
 \operatorname{dist}(0,x)>br_0^{j-1}\ge br_0^n .
\]
Denoting by $B_X(0,r)$ the open ball of radius $r$ about the origin, we obtain
\[
 B_X(0,br_0^n)\subset T_n,\qquad
 O=\bigcup_{n\ge0}\big(O\cap B_X(0,br_0^n)\big)\quad\forall\,O\subset X.
\]
If $O\cap T_n$ is relatively open in $T_n$ for every $n$, then
$O\cap B_X(0,br_0^n)$ is relatively open in $B_X(0,br_0^n)$ and hence open in $X$.
Thus $O$ is open in $X$. The converse follows by restriction to each $T_n$.

On $X_G$, since $K_G=K_G/2\cup\bigcup_{i=1}^2(K_G+p_i)/2$ and
$\mu_0(\{x\})=0$ for every $x\in K_0$, by \eqref{eq:cell-mass},
\[
 \mu_0(K_G)=\tfrac13\mu_0(K_G)+\tfrac23m_G,\qquad
 \mu_0(K_G)=m_G=1/2 .
\]
Let $\mathcal H^{d_h}$ denote Hausdorff measure with
$\mathcal H^{d_h}(T_0)=1$, where $d_h=\log(\rho^S)/\log r_0$
(see \cite[Section~2]{lq} and \cite[Section~2.2]{bc} for the respective
measures). By reflection the two halves of $K_0$ on $X_G$ have equal
Hausdorff measure. For $F=J_nK_w$ of type $t$ with $|w|=k$, the
map $g_F:K_t\to F$ is a similarity of ratio $r_0^{n-k}$. By the
scaling property of $\mathcal H^{d_h}$ and \eqref{eq:cell-mass},
\[
 \mathcal H^{d_h}(F)=r_0^{(n-k)d_h}m_t=\rho^{(n-k)S}m_t=\mu(F).
\]
For fixed $n$ and a relatively open set $O\subseteq T_n$, since
$\max_{|w|=k}\diam J_nK_w\rightarrow0$ as $k\rightarrow\infty$, we have
\[
 O_k:=\bigcup_{\substack{|w|=k\\J_nK_w\subseteq O}}J_nK_w
 \subseteq O_{k+1},\qquad O=\bigcup_{k\ge0}O_k .
\]
By \eqref{eq:incomparable-cells}, for $|v|=|w|=k$ and $v\ne w$,
\[
 J_nK_v\cap J_nK_w=J_n(V_{K_v}\cap V_{K_w}),\qquad
 \mu(J_nK_v\cap J_nK_w)=\mathcal H^{d_h}(J_nK_v\cap J_nK_w)=0 .
\]
Hence
\[
 \mu(O)=\lim_{k\rightarrow\infty}\mu(O_k)
 =\lim_{k\rightarrow\infty}\mathcal H^{d_h}(O_k)
 =\mathcal H^{d_h}(O).
\]
Since $\mu|_{T_n}$ and $\mathcal H^{d_h}|_{T_n}$ are finite Borel
measures on $T_n$, they coincide on $T_n$ and hence on
$X=\bigcup_n T_n$. On $X_G$, both $\mu$ and the measure in
\cite[Section~2]{lq} are constant multiples of Hausdorff measure of
dimension $\log 3/\log 2$. Since $\mu(K_G)=1/2$ and the measure in
\cite[Section~2]{lq} assigns mass one to $K_G$, the latter equals $2\mu$.

Replacing $\mu$ and $D$ by $\lambda\mu$ and $\theta D$, respectively,
with $\lambda,\theta>0$, leaves $\FF$ and $\mathcal U_X$ unchanged and
multiplies both $A(u)$ and $B(u)$ by $\lambda$. By \eqref{eq:nash-q}, both
$Q(u)$ and $C^*(X)$ are multiplied by $\lambda^{1-a}/\theta$. Hence
$\mathcal M_X$, $\delta_X(u)$ and $d_X(u)$ remain unchanged.

For $X_G$ and $X_V$, by \eqref{eq:compact-level} and \eqref{eq:finite-form},
$D_{T_n,k}(u)$ is a sum over edges. Let $\mathcal L_{n,k}$
consist of the unordered edges after $k$ subdivisions of $T_n$, taking
the three sides of each triangle on $X_G$ and the four edges from the
center to the corners of each cell on $X_V$. On $X_G$ each cell of type $0$ contributes the
sides of both of its triangles. Thus
\begin{equation}\label{eq:examples-edges}
 D_{T_n,k}(u)=\rho^{k-n}\sum_{\{x,y\}\in\mathcal L_{n,k}}|u(y)-u(x)|^2 .
\end{equation}
On $X_G$ let $\mathcal T_n$ denote the set of unit gaskets obtained after $n$ subdivisions of $T_n$, counting the central cell $K_G\cup(-K_G)$ as two unit gaskets.
For each $F\in\mathcal T_n$, choose an isometry $\iota_F:K_G\to F$
preserving the triangular subdivisions. On $K_G$, two distinct vertices $x,y\in F_G^{(m)}$ are adjacent at
level $m$ if and only if they are vertices of the same $m$-cell,
that is, $x,y\in\phi_w(F_G^{(0)})$ for some $w\in E_G^m$
(see \cite[Section~2]{lis}). For $u\in C(X_G)\cap L^2(X_G,\mu)$, set
\[
 D_{F,m}(u)=\EE_G^{(m)}\big((u\circ\iota_F)|_{F_G^{(m)}}\big),
 \qquad D_F(u)=\lim_{m\rightarrow\infty}D_{F,m}(u).
\]
Taking $\iota_{K_G}(x)=x$ and $\iota_{-K_G}(x)=-x$, by
\eqref{eq:examples-edges} we obtain for $m,n\ge0$,
\[
 D_{T_0,m}(u)=D_{K_G,m}(u)+D_{-K_G,m}(u),\qquad
 D_{T_n,n+m}(u)=\sum_{F\in\mathcal T_n}D_{F,m}(u).
\]
Letting $m\rightarrow\infty$ for fixed $n$ and then $n\rightarrow\infty$, we obtain by
$\mathcal T_n\subseteq\mathcal T_{n+1}$ and monotone convergence
\begin{equation}\label{eq:gasket-sum}
 D(u)=\sum_{F\in\bigcup_n\mathcal T_n}D_F(u).
\end{equation}
For $u,v\in\FF$, set $D_F(u,v)=(D_F(u+v)-D_F(u-v))/4$.
By the Cauchy--Schwarz inequality and polarization of
\eqref{eq:gasket-sum}, we obtain
\[
 \sum_{F\in\bigcup_n\mathcal T_n}|D_F(u,v)|\le \sqrt{D(u)D(v)},
 \qquad D(u,v)=\sum_{F\in\bigcup_n\mathcal T_n}D_F(u,v).
\]

On $X_V$, let $\mathcal S_m$ be the union of the edges of length $3^{-m}$
in the cable system of \cite[Section~2.1]{bc}, and let $\mathcal L_m$ be
its set of unordered edges. Denote by $\nu$ the length measure on
$\mathcal S_V=\bigcup_{m\ge0}\mathcal S_m$. In the notation of
\cite[Section~2.1]{bc}, since $\phi_o(x)=x/3$, we have
$\overline W_k/3\subseteq\overline W_{k+1}$. Hence
\[
 \bigcup_{n\ge0}3^n\overline W_{n+m}
 =\bigcup_{k\ge1}3^{k-m}\overline W_k=\mathcal S_m
 \qquad\forall\,m\ge0 .
\]
Taking the edges of length $3^{-m}$ gives
$\mathcal L_{n,n+m}\subseteq\mathcal L_{n+1,n+1+m}$ and
$\bigcup_{n\ge0}\mathcal L_{n,n+m}=\mathcal L_m$.
By \eqref{eq:examples-edges}, $D_{T_n,n+m}(u)\le D_{T_{n+1},n+1+m}(u)$
for each fixed $m$. Since $D_{T_n,k}(u)$ is nondecreasing in $k$, setting
$k=n+m$ gives, for $u\in C(X_V)\cap L^2(X_V,\mu)$,
\begin{equation}\label{eq:vicsek-sup}
 \begin{aligned}
 D(u)&=\sup_{n\ge0}\sup_{k\ge n}D_{T_n,k}(u)
       =\sup_{m\ge0}\sup_{n\ge0}D_{T_n,n+m}(u)\\
     &=\sup_{m\ge0}\lim_{n\rightarrow\infty}D_{T_n,n+m}(u)\\
     &=\sup_{m\ge0}3^m\sum_{\{x,y\}\in\mathcal L_m}|u(y)-u(x)|^2 .
 \end{aligned}
\end{equation}

Suppose that $D(u)<\infty$. Orient the edges of $\mathcal S_m$ away
from the origin and set
\[
 g_m(z)=\begin{cases}
 3^m(u(y)-u(x)),&\text{if }z\in(x,y)\text{ for an oriented edge }[x,y]\text{ of }\mathcal S_m,\\
 0,&\text{otherwise on }\mathcal S_V.
 \end{cases}
\]
By \eqref{eq:vicsek-sup},
\[
 \|g_m\|_{L^2(\mathcal S_V,\nu)}^2
 =3^m\sum_{\{x,y\}\in\mathcal L_m}|u(y)-u(x)|^2\le D(u).
\]
Along a subsequence, $g_{m_j}\rightharpoonup g$ in $L^2(\mathcal S_V,\nu)$
as $j\rightarrow\infty$. Fix an oriented edge $e=[x,y]$ of $\mathcal S_\ell$.
For $m_j\ge\ell$, let $x=x_0,\ldots,x_N=y$ be the successive vertices
of $\mathcal S_{m_j}$ on $e$, where $N=3^{m_j-\ell}$.
Since $d(x_{i-1},x_i)=3^{-m_j}$, by testing the weak convergence of
$g_{m_j}$ against $\mathbf1_e\in L^2(\mathcal S_V,\nu)$, we obtain
\[
 \int_e g\,d\nu=\lim_{j\to\infty}\int_e g_{m_j}\,d\nu
 =\lim_{j\to\infty}\sum_{i=1}^N\big(u(x_i)-u(x_{i-1})\big)=u(y)-u(x).
\]
Moreover, $\int_e|g|\,d\nu\le3^{-\ell/2}\|g\|_{L^2(\mathcal S_V,\nu)}<\infty$
for every such edge. Thus $g\in L^1_{\rm loc}(\mathcal S_V,\nu)$ in the
sense of \cite[Section~2.3]{bc}, and \cite[Definitions~2.1 and~2.3]{bc}
give $u\in W^{1,2}(X_V)$ and $\partial u=g$.

Conversely, let $u\in W^{1,2}(X_V)$. Since $\nu([x,y])=3^{-m}$ for
$\{x,y\}\in\mathcal L_m$, by \cite[Definitions~2.1 and~2.3]{bc} and
the Cauchy--Schwarz inequality, we have, for every $m\ge0$,
\[
 \begin{aligned}
 3^m\sum_{\{x,y\}\in\mathcal L_m}|u(y)-u(x)|^2
 &=3^m\sum_{\{x,y\}\in\mathcal L_m}
 \left|\int_{[x,y]}\partial u\,d\nu\right|^2\\
 &\le\sum_{\{x,y\}\in\mathcal L_m}\int_{[x,y]}|\partial u|^2\,d\nu
 \le\int_{\mathcal S_V}|\partial u|^2\,d\nu .
 \end{aligned}
\]
It follows from \eqref{eq:vicsek-sup} that $D(u)<\infty$ and hence
$g_{m_j}\rightharpoonup\partial u$ in $L^2(\mathcal S_V,\nu)$ along
a subsequence. By the weak lower semicontinuity of the $L^2(\mathcal S_V,\nu)$ norm,
we obtain
\[
 \int_{\mathcal S_V}|\partial u|^2\,d\nu
 \le\liminf_{j\to\infty}\|g_{m_j}\|_{L^2(\mathcal S_V,\nu)}^2
 \le D(u)\le\int_{\mathcal S_V}|\partial u|^2\,d\nu .
\]
Hence $\FF=W^{1,2}(X_V)$ and $D(u)=\int_{\mathcal S_V}|\partial u|^2\,d\nu$
(see also \cite[Theorem~3.1]{bc}).

Since $X_G$ and $X_V$ are single blow-ups satisfying
\eqref{ass:cells}--\eqref{ass:periods}, it follows from
Theorems~\ref{thm:nash} and~\ref{thm:attain} that the best constant in
\eqref{eq:nash} is positive, finite and attained on both fractals.
Moreover, for $X\in\{X_G,X_V\}$ and every sequence $(u_j)$ in
$\mathcal U_X$, Theorem~\ref{thm:stability} gives
\[
 \delta_X(u_j)\rightarrow0\quad\Longrightarrow\quad d_X(u_j)\rightarrow0
 \qquad\text{as }j\rightarrow\infty .
\]
More precisely, for every maximizing sequence $(u_j)$ on either fractal, there exist $v_j\in\mathcal M_X$ with $\|v_j\|_1=\|u_j\|_1$ satisfying \eqref{eq:simultaneous}.\\
\medskip

\noindent
\textbf{Conflict of interest.}
On behalf of all authors, the corresponding author states that there is no conflict of interest.

\medskip

\noindent
\textbf{Ethics approval.}
 Not applicable.

\medskip

\noindent
\textbf{Data Availability Statements.}
Data sharing not applicable to this article as no datasets were generated or analysed during the current study.

\medskip

\noindent
\textbf{AI Usage Statement.}

ChatGPT (GPT-6) was used only to improve the English and the clarity of the exposition in the preparation of this manuscript. All suggestions were independently reviewed and verified by the authors, who take full responsibility for the content of the paper.

\medskip

\noindent
\textbf{Acknowledgements.}
C. Ji is supported by the National Natural Science Foundation of China (No.~12571117).

\end{document}